\documentclass[11pt]{amsart}
\usepackage[T1]{fontenc}
\usepackage[utf8]{inputenc}
\usepackage{lmodern}
\usepackage{amsmath,amssymb,amsthm,mathtools,mathrsfs}
\usepackage{enumitem}
\usepackage[margin=1.1in]{geometry}
\usepackage[numbers,square,sort]{natbib}
\usepackage[dvipsnames]{xcolor}
\usepackage[colorlinks=true,allcolors=MidnightBlue]{hyperref}
\usepackage{xurl}
\usepackage{comment}
\usepackage[nameinlink,capitalize,noabbrev]{cleveref}
\theoremstyle{plain}
\newtheorem{theorem}{Theorem}[section]
\newtheorem{lemma}[theorem]{Lemma}
\newtheorem{proposition}[theorem]{Proposition}

\newtheorem{introthm}{Theorem}

\theoremstyle{definition}
\newtheorem{definition}[theorem]{Definition}
\newtheorem{example}[theorem]{Example}
\theoremstyle{remark}\newtheorem{remark}[theorem]{Remark} 
\crefname{remark}{Remark}{Remarks}

\newcommand{\RR}{\mathbb R}
\newcommand{\CC}{\mathbb C}
\newcommand{\NN}{\mathbb N}
\newcommand{\calL}{\mathcal L}
\newcommand{\calM}{\mathcal M}
\newcommand{\calV}{\mathcal V}
\newcommand{\calS}{\mathcal S}
\newcommand{\calT}{\mathcal T}
\newcommand{\bff}{\mathbf f}
\newcommand{\bfg}{\mathbf g}

\newcommand{\norm}[1]{\left\lVert#1\right\rVert}
\newcommand{\abs}[1]{\left\lvert#1\right\rvert}
\newcommand{\restr}[2]{\left.#1\right|_{#2}}
\DeclareMathOperator{\rank}{rank}

\DeclareMathOperator{\dist}{dist}
\DeclareMathOperator*{\essinf}{ess\,inf}

\crefname{section}{Section}{Sections}
\crefname{subsection}{Section}{Sections}
\crefname{theorem}{Theorem}{Theorems}
\crefname{lemma}{Lemma}{Lemmas}
\crefname{example}{Example}{Examples}
\crefname{proposition}{Proposition}{Propositions}
\crefname{definition}{Definition}{Definitions}
\crefname{corollary}{Corollary}{Corollaries}
\crefname{introthm}{Theorem}{Theorems}
\setlist[enumerate]{label=\textup{(\roman*)},leftmargin=*,itemsep=2pt}

\title[Inverse problems with a single random experiment]{Inverse problems with a single random experiment}
\author{Giovanni S.~Alberti}
\address{DIMA, Department of Mathematics, University of Genoa, Via Dodecaneso 35, 16146 Genova, Italy}
\email{giovanni.alberti@unige.it}
\author{Simone Sanna}
\address{Department of Mathematics and Statistics, University of Helsinki, Pietari Kalmin katu 5, 00560 Helsinki, Finland}
\email{simone.s.sanna@helsinki.fi}
\author{Matteo Santacesaria}
\address{DIMA, Department of Mathematics, University of Genoa, Via Dodecaneso 35, 16146 Genova, Italy}
\email{matteo.santacesaria@unige.it}
\hypersetup{pdftitle={Inverse problems with a single random experiment},pdfauthor={Giovanni S. Alberti, Simone Sanna, Matteo Santacesaria}}

\begin{document}
\raggedbottom

\begin{abstract}
We study uniqueness and stability for inverse problems with a finite-dimensional prior from a single random experiment. Our main application is the Calder\'on problem in dimension $n\ge3$: we show that, almost surely, one random boundary current determines simultaneously every conductivity in a $d$-dimensional class of
$W^{2,\infty}$ conductivities, and that $2d+1$ random scalar measurements of the resulting voltage already suffice. If the class is a $C^2$ manifold, the identification is Lipschitz stable on compact subsets. The same holds for a Calder\'on-type   problem
for the semilinear equation $\Delta u+qu^p=0$, with one small positive random boundary datum,
and for heat conduction, with one random heat flux applied to a body at rest. All these results follow from a rank criterion. If two unknowns that give the
same response to an input can be told apart by $r$ independent small changes of that input, then $m$ random experiments identify every unknown in a
$d$-dimensional class almost surely as soon as $mr>2d$. In all the problems above $r$ is infinite, hence one experiment suffices.
\end{abstract}

\maketitle

\section{Introduction}\label{sec:introduction}

Many imaging modalities are based on the same procedure: a medium is excited and its response
is recorded \cite{Isakov2017-bh,Kirsch2021-dj}. A current is injected at the boundary of a body and the resulting voltage is
measured, a heat flux is applied and the temperature is monitored. The quantity of interest,
such as a conductivity, is then recovered from the responses. The mathematical theory of
inverse problems typically assumes that every possible excitation can be applied and that
every response is known exactly. Real devices, on the other hand, run few experiments and
record few numbers per experiment, and each experiment has a cost in time, energy or
exposure. One is thus led to ask how much of the ideal data is really needed and, in the
most extreme form, whether a single experiment can determine the unknown. Without further
information, this is too much to hope for in general, but the situation changes when the
unknown is known to lie in a finite-dimensional class. In this paper we consider inverse
problems with finite data and finite-dimensional priors, and we show that, for several
classical problems, one random excitation is enough.

\subsection{Main results}\label{sec:intro-results}

Our main application concerns the Calder\'on problem. The following informal statement summarizes the main results; see \cref{thm:calderon,thm:calderon-stability} for the precise description of the setting and of the assumptions.

\begin{introthm}\label{thm:intro-calderon}
Let $\Omega\subset\RR^n$, $n\ge3$, be a bounded domain with $C^{1,1}$ boundary, and let $\calM$
be a $d$-dimensional class of positive conductivities in $W^{2,\infty}(\Omega)$ bounded away from zero. Draw one random
boundary current $f$ and $2d+1$ random test functions $g_1,\dots,g_{2d+1}$. Almost surely,
every $\sigma\in\calM$ is determined by the single voltage $u|_{\partial\Omega}$ given by
\[
    \nabla\cdot(\sigma\nabla u)=0\text{ in }\Omega,\qquad\sigma\partial_\nu u=f\text{ on }\partial\Omega,\qquad\int_{\partial\Omega}\restr{u}{\partial\Omega}=0,
\]
and also by
the $2d+1$ scalars $\langle u|_{\partial\Omega},g_j\rangle$. If $\calM$ is a $C^2$
manifold, the identification is Lipschitz stable on compact subsets of $\calM$.
\end{introthm}

Here, a $d$-dimensional class is a $C^1$ model class of dimension at most $d$
(\cref{def:model-class}). This includes, for instance, manifolds, sparse vectors with respect to a basis, and
ranges of neural networks with $d$ latent variables, see \cref{ex:manifold,ex:sparse,ex:generative}. The current and the test functions are drawn
from nondegenerate Gaussian measures, and the same random current works for every element of
the class at once.

The same holds beyond the Calder\'on problem. For a semilinear elliptic equation, we obtain the
following result, see \cref{thm:sl-uniqueness,thm:sl-stability}.

\begin{introthm}\label{thm:intro-semilinear}
Let $\Omega\subset\RR^n$, $n\ge3$, be a bounded domain with $C^\infty$ boundary, let $p\ge2$ be an
integer, and let $\calM$ be a $d$-dimensional class of uniformly bounded potentials. Draw one
small and positive random Dirichlet datum $f$ and $2d+1$ random test functions
$g_1,\dots,g_{2d+1}$. Almost surely, every $q\in\calM$ is determined by the Neumann data
$\partial_\nu u|_{\partial\Omega}$ of the solution of 
\[
    \Delta u+qu^p=0\text{ in }\Omega,\qquad u=f\text{ on }\partial\Omega,
\]
and
also by the $2d+1$ scalars $\langle \partial_\nu u|_{\partial\Omega},g_j\rangle$. If $\calM$ is a $C^2$
manifold, the identification is Lipschitz stable on compact subsets of $\calM$.
\end{introthm}

For time-dependent problems, we show that one random input suffices as soon as the forward
map commutes with time delays and the full data determine the unknown, see \cref{thm:dyn-uniqueness,thm:dyn-stability}. For heat conduction (\cref{thm:heat-uniqueness,thm:heat-stability}), this gives the following
result.

\begin{introthm}\label{thm:intro-heat}
Let $\Omega\subset\RR^n$, $n\ge3$, be a bounded domain with $C^{1,1}$ boundary, let $T>0$, and
let $\calM$ be a $d$-dimensional class of positive thermal conductivities in $W^{2,\infty}(\Omega)$ bounded away from zero. Draw one random heat flux $f$ and $2d+1$ random test functions $g_1,\dots,g_{2d+1}$ on $\partial\Omega\times(0,T)$. Almost surely, every $\sigma\in\calM$ is determined by the boundary temperature $\restr{u}{\partial\Omega\times(0,T)}$, where $u$ solves
\[
   \partial_tu-\nabla\cdot(\sigma\nabla u)=0\text{ in }\Omega\times(0,T),\qquad \sigma\partial_\nu u=f\text{ on }\partial\Omega\times(0,T),\qquad u(\cdot,0)=0\text{ in }\Omega,
\]
and also by the $2d+1$ scalars
$\langle u,g_j\rangle_{L^2(\partial\Omega\times(0,T))}$. If $\calM$ is a $C^2$ manifold, the
identification is Lipschitz stable on compact subsets of $\calM$.
\end{introthm}

To our knowledge, uniqueness from one or two experiments for the Calder\'on problem was
previously available only for inclusions of special shapes
\cite{friedmanIsakov1989,barceloFabesSeo1994,alessandriniIsakovPowell1995,alessandriniIsakov1996,seo1995uniqueness,kang1999inverse,hanke2024lipschitz},
and finite-dimensional classes of conductivities were determined by finitely many
measurements taken from many experiments
\cite{alberti2019calderon,alberti2022calderon,alberti2022infinite,alberti2022inverse,harrach2019uniqueness}. While this paper was being finalized, Harrach~\cite{harrach2026piecewise} showed that a single current on an open part
of the boundary, drawn from a nondegenerate Gaussian measure, almost surely determines every piecewise polynomial conductivity on a polyhedral subdivision, with no bound on the number of cells or on the polynomial degrees, in every dimension $n\ge2$. For semilinear
equations, prior finite-experiment results concern special inclusions under
admissibility assumptions \cite{diaoFeiLiuWang2025}. For the heat
equation, a single input determines the coefficients in one dimension
\cite{pierce1979,ramm2001inverse,kravarisSeinfeld1986}, and in higher dimensions when the input is
specially designed \cite{avdonin1995,chengYamamoto2002,kian2021single,helin2020single} or when
the state at some time is known and nonzero
\cite{bukhgeimKlibanov1981,klibanov1992,imanuvilovYamamoto1998}. Finally, the stability
results persist when only finitely many input and output channels are available, as in real
devices, for every absolutely continuous law of the inputs and the test functions
(\cref{sec:fin-dim-sampling}).

\subsection{Main idea}\label{sec:intro-contributions}

All these results follow from one principle. Each experiment produces a response, from which
finitely many random scalar measurements are extracted. Two different unknowns may produce the
same response to a given input, but a small change of the input may still tell them apart; the
number of independent ways in which this happens is the rank $r$ of the difference of their
responses, linearized with respect to the input. Our abstract results,
\cref{thm:main,thm:stability}, show that $m$ random $k$-dimensional experiments identify every element of a $d$-dimensional model class almost surely as
soon as
\[
 mr>2d\qquad\text{and}\qquad mk>2d.
\]
In particular, if the rank $r$ is infinite, a single experiment
($m=1$) with $k=2d+1$ scalar measurements suffices.

In \cref{thm:intro-calderon,thm:intro-semilinear,thm:intro-heat}, these abstract results are
combined with properties of the underlying equations that guarantee infinite rank, so that a
single input suffices.

For \cref{thm:intro-calderon,thm:intro-semilinear}, infinite rank is a consequence of the
following rigidity property of the Schr\"odinger equation $-\Delta u+qu=0$.
\begin{introthm}\label{thm:intro-schrodinger}
 Let $\Omega\subset\RR^n$, $n\ge3$, be a bounded Lipschitz domain. Let
 $q_1,q_2,q\in L^\infty(\Omega)$, and suppose that zero is not a Dirichlet eigenvalue of
 $-\Delta+q_1$, $-\Delta+q_2$ or $-\Delta+q$. Denote by
 $\Lambda^{\rm DN}_{q_1},\Lambda^{\rm DN}_{q_2},\Lambda^{\rm DN}_q$ the corresponding Dirichlet-to-Neumann
 maps, and by $d\Lambda^{\rm DN}_q[w]$ the derivative of $q\mapsto\Lambda^{\rm DN}_q$ in the
 direction $w$.
 \begin{enumerate}
  \item If $q_1\ne q_2$, then $\Lambda^{\rm DN}_{q_1}-\Lambda^{\rm DN}_{q_2}$ has infinite
  rank.
  \item If $0\ne w\in L^\infty(\Omega)$, then $d\Lambda^{\rm DN}_q[w]$ has infinite rank.
 \end{enumerate}
\end{introthm}
This result is closely related to property~C with finitely many linear
constraints introduced in the works \cite{ramm1993propertyc,ramm1997multidimensional}; in dimension three, both
assertions follow directly from \cite[Theorem~1.1]{ramm1997multidimensional}. We prove it
for all $n\ge3$ under the above hypotheses in \cref{prop:schrodinger-rigidity}.
\Cref{sec:calderon,sec:semilinear} explain how \cref{thm:intro-calderon,thm:intro-semilinear}
follow from this property. In a nutshell, for the Calder\'on problem, our result follows from boundary determination (\cref{prop:boundary-trace}) and the Liouville
transform, see \cref{prop:conductivity-rank}, while for the semilinear equation, because its linearization at a positive solution is a Schr\"odinger equation, see \cref{lem:sl-derivative}.

For \cref{thm:intro-heat}, infinite rank comes instead from the invariance of the problem
under time shifts. Since the thermal conductivity does not depend on time and the body is at
rest at $t=0$, delaying the heat flux delays the boundary temperature by the same amount:
the forward operator commutes with time delays, and so do the differences and derivatives
that enter the rank conditions. An elementary argument shows that a nonzero operator that
commutes with all time delays has infinite rank (\cref{prop:infinite-rank}). The
infinite-rank condition thus reduces to the injectivity of the full-data forward map and,
for stability, of its derivative. For the heat equation, this follows from uniqueness and
linearized uniqueness for the Calder\'on problem; see \cref{sec:dynamical} for the details.

Our approach extends \cite{alberti2026modelclass}, which corresponds to the case $r=1$ for
analytic model classes and analytic forward maps (\cref{rem:scalar-count}). Here, a single
experiment suffices whenever the rank is infinite, the model classes and the forward maps are
only required to be $C^1$ and not analytic, and \cref{thm:stability} adds Lipschitz stability.

\subsection{Related work}\label{sec:intro-related}

Monotonicity and localized potentials also yield infinite-rank conclusions
under local ordering assumptions: suitable coefficient differences  give infinitely many boundary-map eigenvalues of one sign
\cite{harrachPohjolaSalo2019}. For piecewise polynomial conductivities, these tools are used in \cite{harrach2026piecewise} to show that differences of local
Neumann-to-Dirichlet maps, and their derivatives, have infinite rank.
The elliptic arguments used here impose no ordering assumption.

The count $2d+1$ originates in Whitney's embedding theorem \cite{whitney1936}: pairs of points
of a $d$-dimensional set form a $2d$-dimensional set, which a generic map into
$\RR^{2d+1}$ separates. This argument has many descendants, from delay and prevalent embeddings \cite{sauer1991embedology}
to random embeddings of manifolds \cite{baraniuk2009random,dirksen2016dimensionality}, but
there the observables can be chosen freely, whereas in inverse problems they are dictated by
the forward map. In parameter identification, it has been proved that $2d+1$ generic experiments
identify a system that depends analytically on $d$ parameters \cite{aeyels1981generic,sontag2002experiments}. A zero-one
law for identification from one random input was recently proved in \cite{boulle2026zero,boulle2026one}
for analytic systems that depend linearly on their coefficients.

Concerning stability, deterministic constructions give Lipschitz estimates from finitely many
measurements, possibly exponentially many in $d$ \cite{alberti2022infinite,alberti2022inverse,harrach2019uniqueness},
and, for analytic finite-dimensional problems, exact uniqueness implies H\"older stability
with finitely many measurements, which are however not explicit \cite{carstea2026h}. Finally,
random sampling is central to compressed sensing \cite{Foucart2013-od,bora2017compressed} and
to data selection for PDE-based inverse problems through randomized linear algebra
\cite{hellmuth2026data}. These works give high-probability guarantees for linear or
linearized problems, while we prove almost-sure identifiability for the nonlinear problem.

\subsection{Open questions}\label{sec:intro-open}

Our stability results are qualitative: the Lipschitz constants are random, and we give no bound on their
law. For random embeddings of
manifolds, bounds of this kind follow from the geometry of the normalized secants
\cite{baraniuk2009random,dirksen2016dimensionality}. In our setting, the natural counterpart
is a quantitative form of infinite rank, expressed for instance through the singular values of
the normalized secants and unit tangents of the linearized responses, from which bounds in
probability could be derived. For the Calder\'on problem, the exponential instability
\cite{mandache2001exponential} indicates that such constants may be very large.

A second limitation concerns regularity and dimension. Our proof of infinite rank for the Calderón problem requires
$n\ge3$ and $\sigma\in W^{2,\infty}(\Omega)$, which leaves out the plane
\cite{nachman1996global,astala2006calderon}, Lipschitz conductivities
\cite{haberman2013uniqueness,caro2016global} and piecewise constant conductivities on a known
partition, a classical finite-dimensional class with Lipschitz stability
\cite{alessandrini2005lipschitz,beretta2011lipschitz}. 

In all our applications the rank is infinite, so the trade-off between experiments and scalar
measurements in \cref{thm:main,thm:stability} is never exercised. Problems with finite rank
arise, for instance, in the complete electrode model with finitely many electrodes
\cite{somersaloCheneyIsaacson1992}. There, lower bounds on the rank of the differences of the
electrode maps would translate, through \cref{thm:main}, into the number of current patterns
needed for a given number of electrodes.

\subsection{Outline}\label{sec:intro-outline}

In \cref{sec:framework} we introduce the framework and state the abstract results, which are
applied in \cref{sec:calderon,sec:semilinear,sec:dynamical} to the Calder\'on problem, to a
Calder\'on-type problem for semilinear equations and to time-invariant problems. The proofs
are collected in
\cref{sec:proofs}, and \cref{sec:fin-dim-sampling} deals with finitely many input and output
channels.

\section*{Use of AI tools}
The problems studied in this paper were formulated by the authors. Claude (Anthropic) and ChatGPT (OpenAI) were used to assist in drafting the
manuscript and the proofs. Access to Claude was provided through Anthropic's Claude Team plan for scientists, and to ChatGPT through  ChatGPT for Academic Researchers. All results were verified by the authors, who take full responsibility for the content of the paper.

\section{Abstract framework and main abstract results}\label{sec:framework}

In this section we
introduce the framework and the class of unknowns, and we state the two main abstract results:
uniqueness and Lipschitz stability from randomly chosen inputs and test functions.

\subsection{Setting}

All vector spaces, functions and operators in this paper are real, unless stated otherwise.
Throughout the paper, the dimension $d$ of the model classes and manifolds below is a positive
integer.
Let $H_1,H_2$ be separable real Hilbert spaces, let $\calV\subset H_1$ be nonempty
and open (the set of inputs), let $A$ be a set (of unknowns), and let
\[
 R\colon A\times\calV\to H_2 
\]
denote the measurement map.
Whenever these objects are defined, we use the following notation. We denote by $D_fR(a,f)\in\calL(H_1,H_2)$ the derivative at $f\in\calV$, that is, the response linearized with respect to the input. We denote by $D_aR(a,f)[v]\in H_2$ the derivative of $a\mapsto R(a,f)$ at $a\in\calM$ in the direction $v$, and by $D_f\bigl(D_aR(a,f)[v]\bigr)\in\calL(H_1,H_2)$ the derivative of $f\mapsto D_aR(a,f)[v]$, which describes how the linearized response changes when the unknown moves in the direction $v$.

The main example to keep in mind is that of responses that are linear in the input, namely
\[
 R(a,f)=F(a)f,\qquad F\colon A\to\calL(H_1,H_2),
\]
with $\calV=H_1$. In this case
\[
 D_fR(a,f)=F(a),\qquad D_f\bigl(D_aR(a,f)[v]\bigr)=dF_a[v],
\]
where $dF_a[v]\in\calL(H_1,H_2)$ denotes the derivative of $a\mapsto F(a)$ at $a$ in the
direction $v$; in particular, neither operator depends on the input $f$. For instance, in the
Calder\'on problem (\cref{sec:calderon}) the unknown is the conductivity $a=\sigma$ and
$F(\sigma)=\Lambda^{\rm ND}_\sigma\colon L^2_\diamond(\partial\Omega)\to L^2_\diamond(\partial\Omega)$
is the Neumann-to-Dirichlet map, so that $R(\sigma,f)=\Lambda^{\rm ND}_\sigma f$ is the boundary
voltage generated by the current $f$. The time-invariant problems of \cref{sec:dynamical} are
of this form as well, while the general setting, with $R$ nonlinear in $f$, is needed for the
semilinear problem of \cref{sec:semilinear}.\smallskip

An experiment applies an input $f\in\calV$ and records the response $R(a,f)$ of the
unknown $a\in A$. In practice, a response is observed through finitely many scalar
measurements $\langle R(a,f),g\rangle_{H_2}$, where the test function $g\in H_2$ models a
sensor. We perform $m$ experiments, with inputs $f_1,\dots,f_m$, and we measure each
response $R(a,f_i)$ along $k$ test functions $g_{i,1},\dots,g_{i,k}\in H_2$. This
gives the $mk$ scalar data
\[
 \langle R(a,f_i),g_{i,j}\rangle_{H_2},\qquad i=1,\dots,m,\quad j=1,\dots,k .
\]
When $m=1$, we write $g_j=g_{1,j}$.

In the following, the inputs $f$ and the test functions $g$ will be sampled at random, following suitable distributions. A Gaussian measure $\gamma$ on a separable Hilbert space is nondegenerate if its covariance operator is injective; then $\gamma$ charges every nonempty open set $\mathcal U$, and we write $\gamma(\cdot\mid\mathcal U)=\gamma(\,\cdot\cap\mathcal U)/\gamma(\mathcal U)$ for the conditioned law \cite{bogachev1998,da2006introduction}.

Let us now discuss the classes of unknowns we consider. The unknown is not assumed to lie in a vector space or on a manifold. What matters is that it
is described by at most $d$ real parameters, up to countably many pieces, and that the
response depends on these parameters in a $C^1$ way.

\begin{definition}\label[definition]{def:model-class}
Let $H_1,H_2$ be separable real Hilbert spaces, $\calV\subset H_1$ be nonempty and open, $A$ be a set, $R\colon A\times\calV\to H_2$ and $d\ge1$ be an integer. A set $\calM\subset A$ is a \emph{$C^1$ model class of dimension at most $d$} for $R$ if
\[
 \calM=\bigcup_{\ell\ge1}\Psi_\ell(S_\ell),\qquad S_\ell\subset U_\ell\subset\RR^{n_\ell},\qquad n_\ell\le d,
\]
where $U_\ell$ is open, $S_\ell$ is a set, $\Psi_\ell\colon S_\ell\to A$, and there are jointly $C^1$ maps $R_\ell\colon U_\ell\times\calV\to H_2$ with
\[
    R_\ell(t,f)=R(\Psi_\ell(t),f),\quad t\in S_\ell,\ f\in\calV.
\]
\end{definition}

The maps $\Psi_\ell$ are not required to be injective or regular, and their images may
overlap: regularity is imposed only on the responses, through the $C^1$ extensions $R_\ell$
of $(t,f)\mapsto R(\Psi_\ell(t),f)$ from $S_\ell\times\calV$ to the open set
$U_\ell\times\calV$. Accordingly, the results below identify the elements of $\calM$, and
not the parameters that describe them.

In the following, we discuss some examples of model classes. In these examples, $A$ is an open subset of a real Banach space $X$, and $R$ is jointly $C^1$ on $A\times\calV$.

\begin{example}[$C^1$ manifolds]\label[example]{ex:manifold}
Let $\calM\subset X$ be an embedded second-countable $C^1$ manifold of dimension $d$.
By second countability, $\calM$ has a countable atlas of charts
$\varphi_\ell\colon O_\ell\subset\RR^d\to\calM$, and the choice
\[
 U_\ell=S_\ell=\varphi_\ell^{-1}(A),\qquad\Psi_\ell=\restr{\varphi_\ell}{U_\ell},\qquad
 R_\ell(t,f)=R(\varphi_\ell(t),f),
\]
shows that $A\cap\calM$ is a $C^1$ model class of dimension at most $d$. So is every
countable union of such manifolds of dimension at most $d$, which in general is not a
manifold. Compact subsets of $C^2$ manifolds are the setting of \cref{thm:stability} below.
\end{example}

\begin{example}[Sparse parameters]\label[example]{ex:sparse}
Let $(e_n)_{n\ge1}$ be a sequence in $X$, for instance a basis, and let $s\ge1$. The
$s$-sparse elements form the set
\[
 \calM_s=\bigcup_{I\subset\NN,\ \abs I=s}\operatorname{span}\{e_n\colon n\in I\},
\]
a countable union of subspaces of dimension at most $s$. It is not a manifold, since
subspaces with different supports intersect along lower-dimensional subspaces. For each $I$, put
$L_It=\sum_{n\in I}t_ne_n$ for $t\in\RR^I$. The choice
\[
 U_I=S_I=L_I^{-1}(A),\qquad\Psi_I=\restr{L_I}{U_I},\qquad R_I(t,f)=R(L_It,f),
\]
shows that $A\cap\calM_s$ is a $C^1$ model class of dimension at most $s$. Hence, in
\cref{thm:main}, the number of experiments $m$ and the number of scalar measurements $mk$ are governed by the
sparsity $s$,
and not by the ambient dimension, as in compressed sensing \cite{Foucart2013-od}.
\end{example}

\begin{example}[Ranges of generative models]\label[example]{ex:generative}
When the prior is learned from data, the unknowns are modeled as the range of a generator
$G=B\circ\Phi\colon\RR^d\to X$, where $\Phi\colon\RR^d\to\RR^n$ is a trained feed-forward neural
network with $d$ latent variables and $B\colon\RR^n\to X$ is a linear decoder, for instance
$By=\sum_{i=1}^ny_i\phi_i$ for a finite element basis $\phi_1,\dots,\phi_n$
\cite{bora2017compressed,angella2026infinite}. If the activation function of $\Phi$ is $C^1$, such as $\tanh$ or the
sigmoid, then $G$ is $C^1$, and the parametrization
\[
 U_1=S_1=G^{-1}(A),\qquad\Psi_1=\restr{G}{U_1},\qquad R_1(t,f)=R(G(t),f),
\]
shows that $A\cap G(\RR^d)$ is a $C^1$ model class of dimension at most $d$, even if $G$ is
not injective. 

The ReLU activation $y\mapsto\max\{y,0\}$ is not $C^1$, but it is covered by
\cref{def:model-class} as well: $\RR^d$ is the union of finitely many polyhedra
$P_1,\dots,P_L$, on each of which $G$ coincides with an affine map $G_\ell$
\cite{montufar2014number}, and one takes
\[
 U_\ell=G_\ell^{-1}(A),\qquad S_\ell=P_\ell\cap U_\ell,\qquad\Psi_\ell=\restr{G}{S_\ell},\qquad
 R_\ell(t,f)=R(G_\ell(t),f).
\]

In both cases, the numbers of experiments and scalar measurements are governed by the
number $d$ of
latent variables, and not by $n$ or by the dimension of $X$.
\end{example}

\subsection{Uniqueness}

The first main result shows that a $C^1$ model class of dimension $d$ is identified by
finitely many random experiments, provided that two distinct unknowns that produce the same
response can be distinguished by perturbing the input. 

\begin{theorem}[Uniqueness]\label[theorem]{thm:main}
Let $H_1,H_2$ be separable real Hilbert spaces, $\calV\subset H_1$ be nonempty and open, $A$ be a set, $R\colon A\times\calV\to H_2$ and $r\ge1$ be an integer. Let $\calM\subset A$ be a $C^1$ model class of dimension at most $d$ for $R$. Assume that for every $a_1,a_2\in\calM$, $a_1\neq a_2$, and $f\in\calV$, we have
\begin{equation}\label{eq:collision-rank}
   R(a_1,f)=R(a_2,f)\quad\implies\quad \rank\bigl(D_fR(a_1,f)-D_fR(a_2,f)\bigr)\ge r.
\end{equation}
Let $m$ be a positive integer with \begin{equation}\label{eq:mr}
mr>2d,
\end{equation}
let $\gamma_1$ be a nondegenerate Gaussian
measure on $H_1$, and draw independently $f_1,\dots,f_m\sim\gamma_1(\cdot\mid\calV)$.
\begin{enumerate}
\item\label{it:main-full} Almost surely, for every $a_1,a_2\in\calM$,
\[
 \text{if }R(a_1,f_i)=R(a_2,f_i),\text{ for }i=1,\dots,m,\text{ then } a_1=a_2 .
\]
\item\label{it:main-scalar} Let $k$ be a positive integer with \begin{equation}\label{eq:mk}
    mk>2d,
\end{equation} let $\gamma_2$ be a
nondegenerate Gaussian measure on $H_2$, and draw $g_{i,j}\sim\gamma_2$, for $i=1,\dots,m$
and $j=1,\dots,k$, independently of each other and of $f_1,\dots,f_m$. Then almost surely, for
every $a_1,a_2\in\calM$,
\[
 \text{if }\langle R(a_1,f_i),g_{i,j}\rangle_{H_2}=\langle R(a_2,f_i),g_{i,j}\rangle_{H_2},
 \text{ for }i=1,\dots,m,\ j=1,\dots,k,\text{ then } a_1=a_2 .
\]
\end{enumerate}
\end{theorem}

Let us comment the rank condition \eqref{eq:collision-rank}: if two responses for the input $f$ coincide, namely, $R(a_1,f)=R(a_2,f)$, then the derivatives of the two responses with respect to the input differ by an operator of rank at least $r$. The
assumptions on $m$ and $k$, see \eqref{eq:mr} and \eqref{eq:mk}, come from a dimension count. Indeed, pairs of unknowns $(a_1,a_2)$ form a set of
dimension $2d$. For a fixed pair such that $R(a_1,f)=R(a_2,f)$, by \eqref{eq:collision-rank} the random input $f$ belongs to
a set of codimension at least $r$, and, when the two responses differ, each scalar measurement confines
the random test function to a hyperplane. Almost surely, no pair survives if the total
codimension exceeds $2d$.

\begin{remark}\label[remark]{rem:scalar-count}
In \cref{thm:main}\ref{it:main-scalar}, each response is tested against its own test
functions, so that the data consist of $mk$ real numbers, and the assumptions $mr>2d$ and
$mk>2d$ amount to $m\min\{r,k\}>2d$. In particular, one scalar measurement per response suffices if
there are enough experiments: if \eqref{eq:collision-rank} holds with $r=1$, then $m=2d+1$
experiments, each with the single scalar measurement $\langle R(a,f_i),g_{i,1}\rangle_{H_2}$, almost
surely determine $a\in\calM$.

If $R(a,f)=F(a)f$ with $F\colon A\to\calL(H_1,H_2)$, then
$D_fR(a_1,f)-D_fR(a_2,f)=F(a_1)-F(a_2)$, so \eqref{eq:collision-rank} holds with $r=1$ as soon as $F$ is injective on $\calM$. In this case, $m=2d+1$ and $k=1$ give the uniqueness
result of \cite{alberti2026modelclass} for the Gaussian bilinear measurements
$\langle F(a)f_i,g_{i,1}\rangle_{H_2}$, $i=1,\dots,2d+1$, which is proved there for analytic
model classes and analytic $F$. 

The test functions may also be shared by all responses, that is, $g_{i,j}=g_j$ for
$i=1,\dots,m$, namely, the same sensors record every experiment. Then the conclusion of
\cref{thm:main}\ref{it:main-scalar} holds if $mr>2d$ and $k>2d$; see \cref{rem:shared-test-functions}.
\end{remark}

The proof of \Cref{thm:main} is in \Cref{sec:proof-main}. Since this is the key abstract result of the paper, we provide a brief sketch of the proof for part \ref{it:main-full} to describe the main conceptual mechanism behind this result.

\begin{proof}[Sketch of the proof of \Cref{thm:main}, part \ref{it:main-full}]
For simplicity, consider the case in \cref{def:model-class} with only one map $\psi$ and with $S=U$. We need to show that the set of inputs
\begin{equation*}
    \{\bff=(f_1,\dots,f_m)\in\mathcal{V}^m:\text{there are $a_1\neq a_2$ such that $R(a_1,f_i)=R(a_2,f_i)$ for all $i=1,\dots,m$}\}
\end{equation*}
has $\gamma_1^{\otimes m}$-measure zero. By \eqref{eq:collision-rank}, this set can be rewritten as
\begin{multline*}
    \{\bff\in\mathcal{V}^m:\text{there are $a_1\neq a_2$ such that $R(a_1,f_i)=R(a_2,f_i)$} \\  \text{and $\rank\bigl(D_fR(a_1,f_i)-D_fR(a_2,f_i)\bigr)\ge r$ for all $i$}\}
\end{multline*}
Write $a_1=\psi(t_1)$ and $a_2=\psi(t_2)$ with $t_1,t_2\in U$, and set
\(
\Phi(t,f)=R(\psi(t_1),f)-R(\psi(t_2),f),
\)
with $t=(t_1,t_2)$.
It is then enough to show that the set
\begin{equation}\label{eq:measure-zero}
\{\bff\in\mathcal{V}^m:\text{there is $t\in U^2$ such that  $\Phi(t,f_i)=0$ and $\rank\bigl(D_f\Phi(t,f_i)\bigr)\ge r$ for all $i$}\}
\end{equation}
has measure zero. 

To see why the set in \eqref{eq:measure-zero} has measure zero, fix
$(t^0,\bff^0)$ satisfying the conditions in that display. For each
$i=1,\ldots,m$, the rank bound
\(
 \rank D_f\Phi(t^0,f_i^0)\ge r
\)
allows us to solve locally for $r$ of the independent Gaussian
coordinates of $f_i$ by the implicit function theorem. Denote these
coordinates by $z_i\in\RR^r$ and the remaining ones by $w_i$. Thus,
locally,
\[
 \Phi(t,f_i)=0 \quad\Longrightarrow\quad z_i=G_i(t,w_i),
 \qquad i=1,\ldots,m.
\]
Now fix the remaining coordinates $w=(w_1,\ldots,w_m)$ and let
$t=(t_1,t_2)$ vary in a neighborhood $T\subset U^2$ of $t^0$.
For all $m$ responses to agree, we must have
\[
 (z_1,\ldots,z_m)\in
 \bigl\{(G_1(t,w_1),\ldots,G_m(t,w_m)):t\in T\bigr\}
 =:A_w\subset\RR^{mr}.
\]
Since the same parameter pair $t$ occurs in all $m$ components and $G_i$ are $C^1$,
\[
 \dim_H A_w\le \dim T\le 2d<mr
\]
by \eqref{eq:mr}. Thus $A_w$ has zero volume in $\RR^{mr}$.
The vector $(z_1,\ldots,z_m)$ has a Gaussian density and is independent
of the remaining coordinates, so it belongs to $A_w$ with probability
zero for each fixed $w$. Averaging over $w$ gives the claim locally.
A covering argument allows us to conclude that \eqref{eq:measure-zero} has measure zero.
\end{proof}

    \subsection{Stability}

Uniqueness alone gives no control on the reconstruction error. On compact subsets of $C^2$
manifolds, it is possible to prove Lipschitz stability, under a second rank condition.

\begin{theorem}[Stability]\label[theorem]{thm:stability}
Let $H_1,H_2$ be separable real Hilbert spaces, $\calV\subset H_1$ be nonempty and open, $X$ be a real Banach space, $\calM\subset X$ be an embedded second-countable $C^2$
manifold of dimension $d$, $K\subset\calM$ be compact, 
$R\colon\calM\times\calV\to H_2$ be jointly $C^2$ and $r_s,r_t\ge1$ be integers. Assume
that, for every $a_1,a_2\in K$, $a_1\neq a_2$ and $f\in\calV$, we have
\begin{equation}\label{eq:rank-stability-1}
 R(a_1,f)=R(a_2,f)\quad\implies\quad\rank D_f\bigl(R(a_1,f)-R(a_2,f)\bigr)\ge r_s,
\end{equation}
and, for every $a\in K$, $0\ne v\in T_a\calM$ and $f\in\calV$, we have
\begin{equation}\label{eq:rank-stability-2}
 D_aR(a,f)[v]=0\quad\implies\quad\rank D_f\bigl(D_aR(a,f)[v]\bigr)\ge r_t.
\end{equation}
Let $m$ be a positive integer with 
\[
mr_s>2d,\qquad mr_t>2d-1.
\]
Let $\gamma_1$ be a
nondegenerate Gaussian measure on $H_1$, and draw independently
$f_1,\dots,f_m\sim\gamma_1(\cdot\mid\calV)$.
\begin{enumerate}
\item\label{it:stab-full} Almost surely, there is $C_1>0$ such that, for every
$a_1,a_2\in K$,
\begin{equation}\label{eq:lipschitz-full}
 \norm{a_1-a_2}_X\le C_1\Bigl(\sum_{i=1}^m\norm{R(a_1,f_i)-R(a_2,f_i)}_{H_2}^2\Bigr)^{1/2} .
\end{equation}
\item\label{it:stab-scalar} Let $k$ be a positive integer with $mk>2d$, let $\gamma_2$ be a
nondegenerate Gaussian measure on $H_2$, and draw $g_{i,j}\sim\gamma_2$, for $i=1,\dots,m$
and $j=1,\dots,k$, independently of each other and of $f_1,\dots,f_m$. Then almost surely,
there is $C_2>0$ such that, for every $a_1,a_2\in K$,
\begin{equation}\label{eq:lipschitz-scalar}
 \norm{a_1-a_2}_X\le C_2\Bigl(\sum_{i=1}^m\sum_{j=1}^k\bigl|\langle R(a_1,f_i)-R(a_2,f_i),g_{i,j}\rangle_{H_2}\bigr|^2\Bigr)^{1/2} .
\end{equation}
\end{enumerate}
\end{theorem}
Condition \eqref{eq:rank-stability-2} is the infinitesimal analogue of
\eqref{eq:rank-stability-1}: it concerns the tangent directions $v$ that are invisible at the
input $f$, that is, $D_aR(a,f)[v]=0$, and requires that they become visible after perturbing
the input. Unit tangent vectors form a set of dimension $2d-1$, which explains the count
$mr_t>2d-1$.

\Cref{thm:main,thm:stability} draw the inputs and the test functions from Gaussian measures on
$H_1$ and $H_2$, which are typically infinite dimensional. In practice, only finitely many
components of the inputs can be prescribed and only finitely many components of the responses
can be measured. We model this by finite-rank operators $P_N^1,P_N^2$ converging strongly to
the identity, and we sample in the finite-dimensional spaces $P_N^1H_1$ and $P_N^2H_2$. Under
suitable rank conditions, the conclusions of \cref{thm:stability}, and
hence uniqueness and stability on compact sets, remain valid for $N$ large enough, and for every absolutely
continuous law of the inputs and the test functions. We refer to \cref{thm:devices} in the
appendix for the precise statement.

\section{The Calder\'on problem}\label{sec:calderon}
We first apply the results of \cref{sec:framework} to the Calder\'on problem \cite{calderon1980inverse,borcea2002electrical}. 
Let $\Omega\subset\RR^n$ be a bounded Lipschitz domain, and put
\[
 L^\infty_+(\Omega)=\{\sigma\in L^\infty(\Omega):\essinf_\Omega\sigma>0\},\qquad
 L^2_\diamond(\partial\Omega)=\Bigl\{h\in L^2(\partial\Omega):\int_{\partial\Omega}h=0\Bigr\}.
\]
For $\sigma\in L^\infty_+(\Omega)$ and a boundary current $f\in L^2_\diamond(\partial\Omega)$,
let $u_{\sigma,f}\in H^1(\Omega)$ be the weak solution of
\begin{equation}
 \nabla\cdot(\sigma\nabla u)=0\ \text{in }\Omega,\qquad
 \sigma\partial_\nu u=f\ \text{on }\partial\Omega,\qquad
 \int_{\partial\Omega}\restr{u}{\partial\Omega}=0 .
\end{equation}
The experiments are modeled via the Neumann-to-Dirichlet map
\[
 \Lambda^{\rm ND}_\sigma\colon L^2_\diamond(\partial\Omega)\to L^2_\diamond(\partial\Omega),\qquad
 \Lambda^{\rm ND}_\sigma f=\restr{u_{\sigma,f}}{\partial\Omega},
\]
and the Calder\'on problem consists of the reconstruction of $\sigma$ given the knowledge of $\Lambda^{\rm ND}_\sigma$.

Uniqueness from the full map holds under suitable regularity assumptions for dimensions $n\ge3$ \cite{sylvester1987global,nachman1988reconstructions,haberman2013uniqueness,haberman2015uniqueness,caro2016global,chen2026determining} and for positive bounded conductivities in the plane \cite{nachman1996global, astala2006calderon}. In three dimensions, a counterexample for merely bounded scalar conductivities in a bounded Lipschitz domain was recently proposed by OpenAI in \cite{OAI:Nonuniqueness-for-Bounded-Measurable-Scalar-Conductivities-in-Three-Dimensions-September-23-2026}. The problem is known to be only logarithmically stable \cite{alessandrini1988stable, mandache2001exponential}, whereas finite-dimensional priors yield Lipschitz stability, see e.g.\ \cite{alessandrini2005lipschitz, bacchelli2006lipschitz, beretta2011lipschitz}.
\begin{comment}
Due to the severe ill-posedness of the problem, deterministic finite-measurement approaches
use a number of measurements that grows with the Lipschitz stability constant
\cite[Example~4]{alberti2022infinite}, which may grow exponentially with the dimension of the
unknown \cite{rondi2006remark}. Recently, random measurements were shown to
improve the sample complexity: $2d+1$ scalar measurements, each from its own random input
current, yield almost sure identifiability on a $d$-dimensional model class
\cite{alberti2026modelclass}. We show that a single input current is already sufficient.
\end{comment}

We now explain why one random current and $k>2d$ random scalar measurements of the
resulting voltage suffice. The key point is that the Neumann-to-Dirichlet maps of two different conductivities differ
by an operator of infinite rank, and that the derivative of
$\sigma\mapsto\Lambda^{\rm ND}_\sigma$ in every nonzero direction has infinite rank as well
(\cref{prop:conductivity-rank}). Since the response
$\Lambda^{\rm ND}_\sigma f$ is linear in $f$, these are precisely the operators that enter
the rank conditions of \cref{sec:framework}. The conditions therefore hold for every $r$,
and the abstract results apply with $m=1$. To prove that these ranks are infinite, we will argue
by contradiction. A finite-rank difference is compact, so it cannot detect boundary data
whose solutions concentrate at a boundary point, and this forces the two conductivities to
agree on $\partial\Omega$ \cite{brown2001recovering}. The Liouville transform
$q_\sigma=\Delta\sqrt\sigma/\sqrt\sigma$ then reduces the problem to a finite-rank difference
of Schr\"odinger Dirichlet-to-Neumann maps, and the complex geometrical optics solutions of
\cite{sylvester1987global} force the potentials, and hence the conductivities, to coincide.
The same argument applies to the derivatives. This is where we need $n\ge3$ and
$\sigma\in W^{2,\infty}(\Omega)$.

Applied to this setting, \cref{thm:main} gives our first result: the voltage generated by one single
random current identifies all the conductivities of a $d$-dimensional $C^1$ model class, and $2d+1$ random scalar measurements of this voltage are enough too.

\begin{theorem}[Uniqueness]\label[theorem]{thm:calderon}
Let $\Omega\subset\RR^n$, $n\ge3$, be a bounded domain with $C^{1,1}$ boundary,
and let $\calM\subset L^\infty_+(\Omega)\cap W^{2,\infty}(\Omega)$ be a $C^1$ model class
of dimension at most $d$ for 
\[
    \begin{aligned}
        \mathllap{\bigl(L^\infty_+(\Omega)\cap W^{2,\infty}(\Omega)\bigr)\times L^2_\diamond(\partial\Omega)} &\mathrlap{{}\to L^2_\diamond(\partial\Omega),}\\
        (\sigma,f) &\mapsto \Lambda^{\rm ND}_\sigma f.
    \end{aligned}
\]
Let $\gamma_1$ be a
nondegenerate Gaussian measure on $L^2_\diamond(\partial\Omega)$, and draw $f\sim\gamma_1$.
\begin{enumerate}
\item\label{it:cal-full} Almost surely, for every $\sigma_1,\sigma_2\in\calM$,
\[
 \text{if }\Lambda^{\rm ND}_{\sigma_1}f=\Lambda^{\rm ND}_{\sigma_2}f,\text{ then }\sigma_1=\sigma_2 .
\]
\item\label{it:cal-scalar} Let $k$ be a positive integer with $k>2d$, let $\gamma_2$ be a nondegenerate Gaussian measure on
$L^2_\diamond(\partial\Omega)$, and draw $g_1,\dots,g_k\sim\gamma_2$ independently of each
other and of $f$. Then almost surely, for every $\sigma_1,\sigma_2\in\calM$,
\[
 \text{if }\langle\Lambda^{\rm ND}_{\sigma_1}f,g_j\rangle_{L^2(\partial\Omega)}=\langle\Lambda^{\rm ND}_{\sigma_2}f,g_j\rangle_{L^2(\partial\Omega)},\text{ for }j=1,\dots,k,\text{ then }\sigma_1=\sigma_2 .
\]
\end{enumerate}
\end{theorem}

If the model is a $C^2$ manifold of conductivities, the infinite rank of the derivatives
gives the tangent condition \eqref{eq:rank-stability-2} as well. Then, \cref{thm:stability} yields a Lipschitz stability estimate on every compact subset of the model, with the same single current
and the same scalar measurements.

\begin{theorem}[Stability]\label[theorem]{thm:calderon-stability}
Let $\Omega\subset\RR^n$, $n\ge3$, be a bounded domain with $C^{1,1}$ boundary, let
$\calM\subset L^\infty_+(\Omega)\cap W^{2,\infty}(\Omega)$ be an embedded second-countable $C^2$ manifold of dimension $d$ in $W^{2,\infty}(\Omega)$, and let $K\subset\calM$ be compact. Let $\gamma_1$ be a
nondegenerate Gaussian measure on $L^2_\diamond(\partial\Omega)$, and draw $f\sim\gamma_1$.
\begin{enumerate}
\item\label{it:cal-stab-full} Almost surely, there is $C_1>0$ such that, for every
$\sigma_1,\sigma_2\in K$,
\[
 \norm{\sigma_1-\sigma_2}_{W^{2,\infty}(\Omega)}\le C_1\norm{\Lambda^{\rm ND}_{\sigma_1}f-\Lambda^{\rm ND}_{\sigma_2}f}_{L^2(\partial\Omega)} .
\]
\item\label{it:cal-stab-scalar} Let $k$ be a positive integer with $k>2d$, let $\gamma_2$ be a nondegenerate Gaussian measure on
$L^2_\diamond(\partial\Omega)$, and draw $g_1,\dots,g_k\sim\gamma_2$ independently of each
other and of $f$. Then almost surely, there is $C_2>0$ such that, for every
$\sigma_1,\sigma_2\in K$,
\[
 \norm{\sigma_1-\sigma_2}_{W^{2,\infty}(\Omega)}\le C_2\Bigl(\sum_{j=1}^k\bigl|\langle(\Lambda^{\rm ND}_{\sigma_1}-\Lambda^{\rm ND}_{\sigma_2})f,g_j\rangle_{L^2(\partial\Omega)}\bigr|^2\Bigr)^{1/2} .
\]
\end{enumerate}
\end{theorem}
The proofs of these results are in \cref{sec:proof-calderon}. The finite-dimensional sampling case is stated in \cref{thm:calderon-finite}.

\section{A Calder\'on-type problem for semilinear equations}\label{sec:semilinear}
We now discuss the application of the abstract results in \cref{sec:framework} to an inverse problem whose physics is described through a semilinear partial differential equation. In this case the input-output map modeling the measurements is nonlinear.

Let $\Omega\subset\RR^n$, $n\ge3$, be a bounded domain with $C^\infty$ boundary, let $p\ge2$ be an integer and let $q\in L^\infty(\Omega)$. We consider the following semilinear partial differential equation with a power-type nonlinearity \cite{lassas2021power,nurminen2023unbounded}
\begin{equation}\label{eq:sl-pde}
    \Delta u+qu^p=0\ \text{in }\Omega.
\end{equation}
The inverse problem is to recover $q$ from boundary input-output pairs $(f,\restr{\partial_\nu u_{q,f}}{\partial\Omega})$, where $u_{q,f}$ solves \eqref{eq:sl-pde} with boundary trace $f$.

For a fixed potential, the forward problem is known to be well posed for small boundary data
\cite[Theorem~2.1]{nurminen2023unbounded}. We record a version in which the smallness of the data is
uniform over bounded sets of potentials and the solution depends smoothly on $(q,f)$. This
defines the nonlinear Dirichlet-to-Neumann map and shows that the forward map is smooth.

For $M>0$ we consider the open set
\begin{equation}\label{eq:AM}
    A_M=\{q\in L^\infty(\Omega): \|q\|_{L^\infty(\Omega)}<M\}.
\end{equation}

\begin{proposition}\label[proposition]{prop:sl-technical}
Let $\Omega\subset\RR^n$, $n\ge3$, be a bounded domain with $C^\infty$ boundary. Let $\alpha>(n+3)/2$, $M>0$ and $A_M$ as in \eqref{eq:AM}. There exist $\delta>0$ and $\rho>0$ such that, for every $q\in A_M$ and $f\in\calV$, where
\begin{equation}\label{eq:calV}
    \calV=\{f\in H^{\alpha}(\partial\Omega):\|f\|_{H^{\alpha}(\partial\Omega)}<\delta,\ f>0\text{ on }\partial\Omega\},
\end{equation}
there exists a unique solution $u_{q,f}\in H^1(\Omega)\cap L^\infty(\Omega)$ to \eqref{eq:sl-pde} with $u_{q,f}=f$ on $\partial\Omega$ and $\|u_{q,f}\|_{L^\infty(\Omega)}<\rho$. Moreover, $u_{q,f}>0$ on $\overline{\Omega}$.

Moreover, the nonlinear Dirichlet-to-Neumann map 
\[
\Lambda^{\rm NL}_q\colon\calV\to L^2(\partial\Omega),\quad f\mapsto\restr{\partial_\nu u_{q,f}}{\partial\Omega},
\]
is well defined, and the forward map 
\begin{equation}\label{eq:forward-sl}
    R\colon A_M\times\calV\to L^2(\partial\Omega),\quad (q,f)\mapsto\Lambda^{\rm NL}_qf
\end{equation}
is $C^\infty$.
\end{proposition}
The proof is in \cref{sec:proof_sl}.

There is a wide literature on inverse boundary value problems for semilinear elliptic equations. First-order linearization for these problems goes back to
\cite{isakovSylvester1994,isakovNachman1995}. Higher-order linearization gives full-data
uniqueness for $n\ge2$ \cite{feizmohammadi2020semilinear,lassas2021power}, including
unbounded potentials \cite{nurminen2023unbounded}, and recovery is also possible from the
map measured at a single boundary point \cite{saloTzou2023,nurminen2023unbounded}.
Linearization near a fixed solution determines general nonlinearities locally, up to a
gauge \cite{johanssonNurminenSalo2023}. All these results use infinitely many inputs.

Let us now discuss the application of \cref{thm:main} to this inverse problem. The rank
condition concerns the derivative of the response with respect to the input, which we obtain
by linearizing \eqref{eq:sl-pde} around the solution $u_{q,f}$. The linearized equation is a
Schr\"odinger equation: $D_fR(q,f)$ coincides on its domain with the Dirichlet-to-Neumann map
$\Lambda^{\rm DN}_{V_{q,f}}$ of $(-\Delta+V_{q,f})v=0$ (see \cref{sec:proof-calderon}),
with the potential
\begin{equation}\label{eq:Vqf}
    V_{q,f}=-p\,q\,u_{q,f}^{p-1}\in L^\infty(\Omega),
\end{equation}
see \cref{lem:sl-derivative}. For zero boundary data, the solution of \eqref{eq:sl-pde} is $u=0$ for every $q$, so the
corresponding potential in \eqref{eq:Vqf} vanishes and the linearization at zero carries no information on $q$. This is why the experiments use
positive boundary data away from zero, in the set $\calV$.

For $f\in\calV$, instead, the potential $V_{q,f}$ depends on $q$, and the rank condition
follows from the Schr\"odinger case (\cref{prop:schrodinger-rigidity}). Hence $D_fR(q_1,f)-D_fR(q_2,f)$ has infinite rank
for every $f\in\calV$ and distinct $q_1,q_2\in A_M$ (\cref{prop:sl-rank}), so
\eqref{eq:collision-rank} holds with every $r$ and a single input suffices in
\cref{thm:main}.

\begin{theorem}[Uniqueness]\label[theorem]{thm:sl-uniqueness}
Let $\Omega\subset\RR^n$, $n\ge3$, be a bounded domain with $C^\infty$ boundary. Let $\alpha>(n+3)/2$, $M>0$, $A_M$ as in \eqref{eq:AM} and $\calV$ as in \eqref{eq:calV}. Let $\calM\subset A_M$ be a $C^1$ model class of dimension at most $d$ for
\eqref{eq:forward-sl}. Let $\gamma_1$ be a nondegenerate Gaussian measure on $H^\alpha(\partial\Omega)$, and draw
$f\sim\gamma_1(\cdot\mid\calV)$.
\begin{enumerate}
\item\label{it:sl-full} Almost surely, for every $q_1,q_2\in\calM$,
\[
 \text{if } \Lambda^{\rm NL}_{q_1}f=\Lambda^{\rm NL}_{q_2}f,\text{ then } q_1=q_2 .
\]
\item\label{it:sl-scalar} Let $k$ be a positive integer with $k>2d$, let $\gamma_2$ be a nondegenerate Gaussian measure on
$L^2(\partial\Omega)$, and draw $g_1,\dots,g_k\sim\gamma_2$ independently of each other and of $f$. Then
almost surely, for every $q_1,q_2\in\calM$,
\[
 \text{if } \langle\Lambda^{\rm NL}_{q_1}f,g_j\rangle_{L^2(\partial\Omega)}=\langle\Lambda^{\rm NL}_{q_2}f,g_j\rangle_{L^2(\partial\Omega)},\text{ for } j=1,\dots,k,\text{ then } q_1=q_2.
\]
\end{enumerate}
\end{theorem}

For stability, \cref{thm:stability} also needs the tangent rank condition, which concerns the
operator $D_f\bigl(D_qR(q,f)[h]\bigr)$, that is, the change of the linearized map
$D_fR(q,f)$ when $q$ moves in a direction $h\ne0$. Since $D_fR(q,f)$ is given by the
Dirichlet-to-Neumann map of the Schr\"odinger equation with potential $V_{q,f}$, this change
is the derivative $d\Lambda^{\rm DN}_{V_{q,f}}[\dot V]$ of $V\mapsto\Lambda^{\rm DN}_V$ at
$V_{q,f}$, in the direction $\dot V$ of the corresponding variation of the potential
\eqref{eq:Vqf}, which accounts for the change of both $q$ and $u_{q,f}$
(\cref{lem:sl-derivative}). \cref{prop:schrodinger-rigidity}\ref{it:schrodinger-tangent} shows that such a derivative has infinite rank unless
$\dot V=0$, and $\dot V=0$ forces $h=0$. Hence $D_f\bigl(D_qR(q,f)[h]\bigr)$ has infinite
rank for every $f\in\calV$, $q\in A_M$ and $h\ne0$ (\cref{prop:sl-rank}). Together with the
infinite rank of the differences $D_fR(q_1,f)-D_fR(q_2,f)$ discussed above, this gives \eqref{eq:rank-stability-1} and
\eqref{eq:rank-stability-2} with every $r_s$ and $r_t$, so a single input suffices in
\cref{thm:stability} as well.

\begin{theorem}[Stability]\label[theorem]{thm:sl-stability}
Let $\Omega\subset\RR^n$, $n\ge3$, be a bounded domain with $C^\infty$ boundary. Let $\alpha>(n+3)/2$, $M>0$, $A_M$ as in \eqref{eq:AM} and $\calV$ as in \eqref{eq:calV}. Let $\calM\subset A_M$ be an embedded second-countable $C^2$ manifold of dimension $d$
in $L^\infty(\Omega)$, and let $K\subset\calM$ be compact. Let $\gamma_1$ be a nondegenerate Gaussian
measure on $H^\alpha(\partial\Omega)$, and draw $f\sim\gamma_1(\cdot\mid\calV)$.
\begin{enumerate}
\item\label{it:sl-stab-full} Almost surely, there is $C_1>0$ such that, for every
$q_1,q_2\in K$,
\[
 \norm{q_1-q_2}_{L^\infty(\Omega)}\le C_1\norm{\Lambda^{\rm NL}_{q_1}f-\Lambda^{\rm NL}_{q_2}f}_{L^2(\partial\Omega)} .
\]
\item\label{it:sl-stab-scalar} Let $k$ be a positive integer with $k>2d$, let $\gamma_2$ be a nondegenerate Gaussian measure on
$L^2(\partial\Omega)$, and draw $g_1,\dots,g_k\sim\gamma_2$ independently of each other and of $f$. Then
almost surely, there is $C_2>0$ such that, for every $q_1,q_2\in K$,
\[
 \norm{q_1-q_2}_{L^\infty(\Omega)}\le C_2\Bigl(\sum_{j=1}^k\bigl|\langle(\Lambda^{\rm NL}_{q_1}-\Lambda^{\rm NL}_{q_2})f,g_j\rangle_{L^2(\partial\Omega)}\bigr|^2\Bigr)^{1/2} .
\]
\end{enumerate}
\end{theorem}

The proofs are in \cref{sec:proof_sl}. The finite-dimensional sampling theorem is stated in \cref{thm:sl-finite}.

\section{Dynamical problems}\label{sec:dynamical}
In the inverse problems considered in the previous sections, the infinite rank property follows from properties of elliptic equations, such as complex geometrical optics solutions and, for conductivities, boundary determination, see \cref{sec:proof-calderon,sec:proof_sl}. For time-dependent problems, the situation is different. In this case, infinite rank directly follows from a single structural property of the forward map: its invariance under time translations.

Let $T>0$ and $X_1,X_2$ be separable real Hilbert spaces. Inputs and outputs are functions of time with values in $X_1,X_2$ respectively. We set 
\begin{equation}\label{eq:Hj}
   H_j=L^2((0,T);X_j),\quad j=1,2. 
\end{equation}
Let $A$ be a set of admissible parameters, and consider the forward map
\[
    F\colon A\to \calL(H_1,H_2),
\]
so that $F(a)f\in H_2$ is the output of the unknown $a\in A$ to the input $f\in H_1$.

For $0\le s<T$, we consider the right shift operator $S_s\colon H_j\to H_j$ defined by 
\[
 (S_sh)(t)=\begin{cases}0,&0<t\le s,\\ h(t-s),&s<t<T;\end{cases}
\]
we use the same symbol on $H_1$ and $H_2$. The key assumption of this section is that $F$ is time invariant, namely
\begin{equation}\label{eq:shift-commutation}
 F(a)S_s=S_sF(a),\qquad a\in A,\ 0\le s<T.
\end{equation}
In words, delaying the input delays the response by the same amount. This holds, for instance, when $F(a)$ is a causal convolution in time,
$F(a)f(t)=\int_0^tK_a(t-r)f(r)\,dr$, as for linear systems at rest at $t=0$, with $K_a$ the impulse response.

The idea that a single well-chosen experiment can suffice is classical in
finite-dimensional systems theory. A linear time-invariant system is uniquely
determined by its response to one input, provided the input is persistently
exciting, that is, rich enough to excite all the modes of the
system~\cite{ljung1999}. For nonlinear systems depending analytically on
finitely many parameters, Sussmann showed that a single generic input is as
informative as all inputs together: any pair of parameters that can be told
apart by some input are already told apart by this
one~\cite{sussmann1979single}.
\Cref{thm:dyn-uniqueness,thm:dyn-stability} below give an analogue of
\cite{sussmann1979single} for linear time-invariant systems with infinite-dimensional
state, with genericity in the sense of measure, $2d+1$ scalar observations and Lipschitz
stability.

Infinite rank follows from the next proposition: a nonzero time-invariant operator cannot have finite rank.
\begin{proposition}\label[proposition]{prop:infinite-rank}
Let $T>0$, $X_1,X_2$ be real Hilbert spaces and $H_1,H_2$ be as in \eqref{eq:Hj}. Let $Q\in\calL(H_1,H_2)$ satisfy $QS_s=S_sQ$ for every $0\le s<T$. If $Q\ne0$, then $Q$
has infinite rank.
\end{proposition}

Time invariance passes to differences and to derivatives. Hence, under \eqref{eq:shift-commutation}, the abstract results of \cref{sec:framework}
apply with a single input, provided that $F$ is injective on the model class $\calM$ and,
for stability, $dF_a$ is injective on $T_a\calM$.

\begin{theorem}[Uniqueness]\label[theorem]{thm:dyn-uniqueness}
Let $T>0$, $X_1,X_2$ be separable real Hilbert spaces, $H_1,H_2$ be as in \eqref{eq:Hj} and $A$ be a
set. Let $F\colon A\to\calL(H_1,H_2)$ satisfy \eqref{eq:shift-commutation}, let
$\calM\subset A$ be a $C^1$ model class of dimension at most $d$ for $(a,f)\mapsto F(a)f$,
and assume that $F$ is injective on $\calM$. Let $\gamma_1$ be a nondegenerate Gaussian
measure on $H_1$, and draw $f\sim\gamma_1$.
\begin{enumerate}
\item\label{it:dyn-full} Almost surely, for every $a_1,a_2\in\calM$,
\[
 \text{if }F(a_1)f=F(a_2)f,\text{ then }a_1=a_2.
\]
\item\label{it:dyn-scalar} Let $k$ be a positive integer with $k>2d$, let $\gamma_2$ be a
nondegenerate Gaussian measure on $H_2$, and draw $g_1,\dots,g_k\sim\gamma_2$ independently of
each other and of $f$. Then, almost surely, for every $a_1,a_2\in\calM$,
\[
 \text{if }\langle F(a_1)f,g_j\rangle_{H_2}=\langle F(a_2)f,g_j\rangle_{H_2},\text{ for } j=1,\dots,k,\text{ then } a_1=a_2.
\]
\end{enumerate}
\end{theorem}

If the model is a $C^2$ manifold on which $F$ is $C^2$ and the linearized map $dF_a$ is
injective, then \cref{thm:stability} yields a Lipschitz stability estimate on every
compact subset of the model, with the same single input and the same scalar measurements.

\begin{theorem}[Stability]\label[theorem]{thm:dyn-stability}
Let $T>0$, $X_1,X_2$ be separable real Hilbert spaces, $H_1,H_2$ be as in \eqref{eq:Hj}, $A$ be a
set, and let $F\colon A\to\calL(H_1,H_2)$ satisfy \eqref{eq:shift-commutation}. Let $X$ be a
real Banach space, $\calM\subset A\cap X$ an embedded second-countable $C^2$ manifold of
dimension $d$ in $X$ and $K\subset\calM$ compact. Assume that $F|_\calM$ is $C^2$ in operator
norm and injective on $K$, and that $dF_a$ is injective on $T_a\calM$ for $a\in K$. Let
$\gamma_1$ be a nondegenerate Gaussian measure on $H_1$, and draw $f\sim\gamma_1$.
\begin{enumerate}
\item\label{it:dyn-stab-full} Almost surely, there is $C_1>0$ such that, for every
$a_1,a_2\in K$,
\[
 \norm{a_1-a_2}_X\le C_1\norm{F(a_1)f-F(a_2)f}_{H_2} .
\]
\item\label{it:dyn-stab-scalar} Let $k$ be a positive integer with $k>2d$, let $\gamma_2$ be a
nondegenerate Gaussian measure on $H_2$, and draw $g_1,\dots,g_k\sim\gamma_2$ independently of
each other and of $f$. Then, almost surely, there is $C_2>0$ such that, for every
$a_1,a_2\in K$,
\[
 \norm{a_1-a_2}_X\le C_2\Bigl(\sum_{j=1}^k\bigl|\langle (F(a_1)-F(a_2))f,g_j\rangle_{H_2}\bigr|^2\Bigr)^{1/2} .
\]
\end{enumerate}
\end{theorem}

The proofs of these results are in \cref{sec:proof-dynamic}. We discuss the finite-dimensional sampling case in \cref{thm:dyn-finite}.

\subsection{Inverse boundary value problem for the heat equation}\label{sec:heat-conduction}
Let $\Omega\subset\RR^n$ be a bounded Lipschitz domain and $\Sigma_T=\partial\Omega\times(0,T)$.
For a thermal conductivity $\sigma\in L^\infty_+(\Omega)$ and a boundary heat flux
$f\in L^2(\Sigma_T)$, let $u$ be the weak solution of
\[
 \partial_tu-\nabla\cdot(\sigma\nabla u)=0\ \text{in }\Omega\times(0,T),\qquad
 \sigma\partial_\nu u=f\ \text{on }\Sigma_T,\qquad u(\cdot,0)=0\ \text{in }\Omega,
\]
and let
\begin{equation}\label{eq:heat-forward}
 F(\sigma)\colon L^2(\Sigma_T)\to L^2(\Sigma_T),\qquad F(\sigma)f=\restr{u}{\Sigma_T}.
\end{equation}
By standard parabolic theory, $F(\sigma)$ is bounded \cite{lions1961}, and, since $\sigma$
enters the variational formulation affinely, $\sigma\mapsto F(\sigma)$ is analytic from
$L^\infty_+(\Omega)$ into $\calL(L^2(\Sigma_T))$. This is the framework above with
$X_1=X_2=L^2(\partial\Omega)$, so that $H_1=H_2=L^2(\Sigma_T)$. We consider the inverse
problem of recovering $\sigma$ from the operator $F(\sigma)$.

Each $F(\sigma)$ commutes with the delays, that is, \eqref{eq:shift-commutation} holds,
because the thermal conductivity does not depend on time and the body is at rest when the
experiment starts. Indeed, if $u$ is the temperature produced by the flux $f$ and $0<s<T$, the
function equal to $0$ for $t\le s$ and to $u(\cdot,t-s)$ for $t>s$ has no jump at $t=s$,
since $u(\cdot,0)=0$, and is therefore the temperature produced by the delayed flux $S_sf$.
Thus, \cref{thm:dyn-uniqueness,thm:dyn-stability} give uniqueness and stability from a single
heat flux under injectivity of the forward map and of its derivative. Moreover, the
heat-to-stationary continuation mechanism of \cite[Section~5.1]{kklm2004}, adapted to Neumann
inputs and to the regularity used here, reduces these injectivities to those of the classical
Calder\'on problem of \cref{sec:calderon}, see \cref{lem:heat-stationary}. By
\cref{prop:conductivity-rank}, both hold on
$L^\infty_+(\Omega)\cap W^{2,\infty}(\Omega)$ when $n\ge3$ and $\partial\Omega$ is of class
$C^{1,1}$; with $X=W^{2,\infty}(\Omega)$ in \cref{thm:heat-stability}, this gives
\cref{thm:intro-heat}. More generally, we obtain the following results.

\begin{theorem}[Uniqueness]\label[theorem]{thm:heat-uniqueness}
Let $\Omega\subset\RR^n$, $n\ge2$, be a bounded Lipschitz domain, and let $T>0$. Let
$\calM\subset L^\infty_+(\Omega)$ be a $C^1$ model class of dimension at most $d$ for
\[
    \begin{aligned}
        \mathllap{L^\infty_+(\Omega)\times L^2(\Sigma_T)} &\mathrlap{{}\to L^2(\Sigma_T),}\\
        (\sigma,f) &\mapsto F(\sigma)f,
    \end{aligned}
\]
and assume that $\sigma\mapsto\Lambda^{\rm ND}_\sigma$ is injective on $\calM$. Let $\gamma_1$ be
a nondegenerate Gaussian measure on $L^2(\Sigma_T)$, and draw $f\sim\gamma_1$.
\begin{enumerate}
\item Almost surely, for every $\sigma_1,\sigma_2\in\calM$,
\[
 \text{if }F(\sigma_1)f=F(\sigma_2)f,\text{ then }\sigma_1=\sigma_2 .
\]
\item Let $k$ be a positive integer with $k>2d$, let $\gamma_2$ be a nondegenerate Gaussian
measure on $L^2(\Sigma_T)$, and draw $g_1,\dots,g_k\sim\gamma_2$ independently of each other and
of $f$. Then almost surely, for every $\sigma_1,\sigma_2\in\calM$,
\[
 \text{if }\langle F(\sigma_1)f,g_j\rangle_{L^2(\Sigma_T)}=\langle F(\sigma_2)f,g_j\rangle_{L^2(\Sigma_T)},\text{ for }j=1,\dots,k,\text{ then }\sigma_1=\sigma_2 .
\]
\end{enumerate}
\end{theorem}

\begin{theorem}[Stability]\label[theorem]{thm:heat-stability}
Let $\Omega\subset\RR^n$, $n\ge2$, be a bounded Lipschitz domain, and let $T>0$. Let $X$ be a
real Banach space continuously embedded in $L^\infty(\Omega)$, let
$\calM\subset L^\infty_+(\Omega)\cap X$ be an embedded second-countable $C^2$ manifold of
dimension $d$ in $X$, and let $K\subset\calM$ be compact. Assume that
$\sigma\mapsto\Lambda^{\rm ND}_\sigma$ is injective on $K$ and that $d\Lambda^{\rm ND}_\sigma$ is
injective on $T_\sigma\calM$ for every $\sigma\in K$. Let $\gamma_1$ be a nondegenerate Gaussian
measure on $L^2(\Sigma_T)$, and draw $f\sim\gamma_1$.
\begin{enumerate}
\item Almost surely, there is $C_1>0$ such that, for every $\sigma_1,\sigma_2\in K$,
\[
 \norm{\sigma_1-\sigma_2}_{X}\le C_1\norm{F(\sigma_1)f-F(\sigma_2)f}_{L^2(\Sigma_T)} .
\]
\item Let $k$ be a positive integer with $k>2d$, let $\gamma_2$ be a nondegenerate Gaussian
measure on $L^2(\Sigma_T)$, and draw $g_1,\dots,g_k\sim\gamma_2$ independently of each other and
of $f$. Then almost surely, there is $C_2>0$ such that, for every $\sigma_1,\sigma_2\in K$,
\[
 \norm{\sigma_1-\sigma_2}_{X}\le C_2\Bigl(\sum_{j=1}^k\bigl|\langle(F(\sigma_1)-F(\sigma_2))f,g_j\rangle_{L^2(\Sigma_T)}\bigr|^2\Bigr)^{1/2} .
\]
\end{enumerate}
\end{theorem}

\section{Proofs}\label{sec:proofs}

\subsection{Proofs of the abstract results}\label{sec:proof-main}

Throughout this section, $\bff=(f_1,\dots,f_m)\in\calV^m$ denotes the inputs and
$\bfg=(g_{i,j})_{i\le m,\,j\le k}\in H_2^{mk}$ the test functions, so that $(\bff,\bfg)$ has
law $\gamma_1(\cdot\mid\calV)^{\otimes m}\otimes\gamma_2^{\otimes mk}$. A subset of
$\calV^m\times H_2^{mk}$ is null for this law as soon as it is null for
$\gamma_1^{\otimes m}\otimes\gamma_2^{\otimes mk}$. The Hausdorff dimension, denoted by $\dim_H$, of a subset of
a finite-dimensional manifold is the supremum of the Hausdorff dimensions of its images
under the charts of an atlas; it does not depend on the atlas, since transition maps are
locally Lipschitz.

The fact that \eqref{eq:measure-zero} has measure zero will follow from the following lemma (with $I=\{1,\dots,m\}$ and $J=\emptyset$). Note that the part with $\bfg$ and $J$ is needed only for case \ref{it:main-scalar}.

\begin{lemma}\label[lemma]{lem:avoidance}
Let $H_1, H_2$ be separable real Hilbert spaces and let $\mathcal V\subset H_1$ be open. Let $P$ be a finite-dimensional second-countable $C^1$ manifold, let $Q\subset P$ be
compact, and let $\Phi\colon P\times\calV\to H_2$ be jointly $C^1$. Let $m,k,r\ge1$ be
integers and let $I,J\subset\{1,\dots,m\}$ be disjoint. If
$\dim_HQ<\abs{I}r+\abs{J}k$, then the set
\begin{equation}\label{eq:bad-inputs}
\begin{split}
 \mathcal B_Q=\{(\bff,\bfg)\in\calV^m\times H_2^{mk}\colon{}&\text{there is }p\in Q\text{ with}\\
 &\Phi(p,f_i)=0\text{ and }\rank D_f\Phi(p,f_i)\ge r\text{ for }i\in I,\\
 &\Phi(p,f_i)\ne0\text{ and }\langle\Phi(p,f_i),g_{i,j}\rangle_{H_2}=0
 \text{ for }i\in J,\ j=1,\dots,k\}
\end{split}
\end{equation}
is Borel and has $\gamma_1^{\otimes m}\otimes\gamma_2^{\otimes mk}$ measure zero, for every
nondegenerate Gaussian measure $\gamma_1$ on $H_1$ and $\gamma_2$ on $H_2$.
\end{lemma}

\begin{proof}
The assertion is immediate if $Q=\varnothing$. Assume $Q\ne\varnothing$. 

\textit{Step I: $\mathcal B_Q$ is Borel.}
The set
\[
 O=\{(p,\bff)\in P\times\calV^m\colon\rank D_f\Phi(p,f_i)\ge r\text{ for }i\in I,\
 \Phi(p,f_i)\ne0\text{ for }i\in J\}
\]
is open: $\rank D_f\Phi(p,f)\ge r$ means that
$\det[\ell_\alpha(D_f\Phi(p,f)x_\beta)]_{\alpha,\beta=1}^r\ne0$ for some $x_\beta\in H_1$
and $\ell_\alpha\in H_2^*$, and this determinant is continuous in $(p,f)$. Since
$P\times\calV^m$ is metrizable,
\[
 O=\bigcup_{s\ge1}F_s,
\]
with $F_s$ closed in $P\times\calV^m$ and $F_s\subset F_{s+1}$ for every $s$. Let
\[
\begin{split}
    \mathcal B_{Q,s}=\{(\bff,\bfg)\in\calV^m\times H_2^{mk}\colon{}&\text{there is }p\in Q\text{ with }(p,\bff)\in F_s,\\
    &\Phi(p,f_i)=0\text{ and }\rank D_f\Phi(p,f_i)\ge r\text{ for }i\in I,\\
    &\Phi(p,f_i)\ne0\text{ and }\langle\Phi(p,f_i),g_{i,j}\rangle_{H_2}=0
    \text{ for }i\in J,\ j=1,\dots,k\}.
\end{split}
\]
Then $\mathcal B_Q=\bigcup_{s\ge1}\mathcal B_{Q,s}$.

To prove that $\mathcal B_Q$ is Borel, we prove that $\mathcal B_{Q,s}$ is closed in
$\calV^m\times H_2^{mk}$ for every $s$. Let $(\bff^{(\nu)},\bfg^{(\nu)})\in\mathcal B_{Q,s}$
converge to $(\bff,\bfg)\in\calV^m\times H_2^{mk}$ and choose $p_\nu\in Q$ corresponding to $(\bff^{(\nu)},\bfg^{(\nu)})$. After
passing to a subsequence, $p_\nu\to p\in Q$. Continuity of $\Phi$ and of the inner product
gives $\Phi(p,f_i)=0$ for $i\in I$ and $\langle\Phi(p,f_i),g_{i,j}\rangle_{H_2}=0$ for
$i\in J$ and every $j$, and $(p,\bff)\in F_s$ since $F_s$ is closed. Thus
$(\bff,\bfg)\in\mathcal B_{Q,s}$.

\textit{Step II: $\mathcal B_Q$ has measure zero.}
We now prove that $\mathcal B_Q$ is null. Samples from $\gamma_1$ and $\gamma_2$ admit the
covariance expansions
\begin{equation}\label{eq:gaussian-expansion}
 f=\mu+\sum_{n=1}^\infty\sqrt{\lambda_n}\,\xi_ne_n,\qquad
 g=\tilde\mu+\sum_{n=1}^\infty\sqrt{\tilde\lambda_n}\,\tilde\xi_n\tilde e_n,
\end{equation}
where $\mu\in H_1$ and $\tilde\mu\in H_2$ are the means, $(e_n)_{n\ge1}$ and
$(\tilde e_n)_{n\ge1}$ are orthonormal bases of $H_1$ and $H_2$ consisting of eigenvectors
of the covariance operators of $\gamma_1$ and $\gamma_2$, with eigenvalues
$\lambda_n,\tilde\lambda_n>0$, and the $\xi_n$, $\tilde\xi_n$ are independent standard real
Gaussians. The series converge almost surely and in mean square, see \cite{bogachev1998,da2006introduction}. The above sums become finite in case the corresponding Hilbert space is finite dimensional.

Let $\Sigma$ be the set of $(p,\bff,\bfg)\in Q\times\calV^m\times H_2^{mk}$ satisfying the
conditions in \eqref{eq:bad-inputs}. In particular, $\mathcal B_Q=\pi(\Sigma)$, where $\pi$ is the projection onto $\calV^m\times H_2^{mk}$. 

Fix $(p_0,\bff^0,\bfg^0)\in\Sigma$. For $i\in I$, the rank bound in \eqref{eq:bad-inputs} and the density of the span of $(e_n)_{n\ge1}$ imply that
some $r$ vectors $v_{i,\beta}=D_f\Phi(p_0,f_i^0)e_{n_{i,\beta}}$, $\beta=1,\dots,r$, are
linearly independent. The coordinate functionals of these vectors on their span, composed
with the orthogonal projection onto this span, give $\ell_{i,1},\dots,\ell_{i,r}\in H_2^*$
with 
\begin{equation}\label{eq:ell-i-alpha}
    \ell_{i,\alpha}(v_{i,\beta})=\delta_{\alpha\beta}.
\end{equation}

For $i\in J$, we have $\Phi(p_0,f_i^0)\ne0$, and the density of the span of
$(\tilde e_n)_{n\ge1}$ gives an index $n_i$ with
\begin{equation}\label{eq:c-i}
    c_i=\langle\Phi(p_0,f_i^0),\tilde e_{n_i}\rangle_{H_2}\ne0.
\end{equation}

By \eqref{eq:gaussian-expansion}, write
\begin{equation}
\begin{aligned}\label{eq:expansion-fi-gij}
 f_i&=\mu+\sum_{\beta=1}^rz_{i,\beta}\,e_{n_{i,\beta}}+w_i,
 &z_{i,\beta}&=\sqrt{\lambda_{n_{i,\beta}}}\,\xi_{i,n_{i,\beta}},&&i\in I,\\
 g_{i,j}&=\tilde\mu+\zeta_{i,j}\,\tilde e_{n_i}+w_{i,j},
 &\zeta_{i,j}&=\sqrt{\tilde\lambda_{n_i}}\,\tilde\xi_{i,j,n_i},&&i\in J,\ j=1,\dots,k,
\end{aligned}
\end{equation}
where $w_i$ is orthogonal to $e_{n_{i,1}},\dots,e_{n_{i,r}}$ and $w_{i,j}$ is orthogonal to
$\tilde e_{n_i}$, and both contain the remaining centered Gaussian coordinates. Put
$\rho=\abs{I}r+\abs{J}k$. The vector
\[
 \mathbf z=\bigl((z_{i,\beta})_{i\in I,\,\beta\le r},(\zeta_{i,j})_{i\in J,\,j\le k}\bigr)
 \in\RR^\rho
\]
has a nondegenerate Gaussian law $\nu_z$ with a Lebesgue density. It is independent of
the tuple $\mathbf w$ formed by the $w_i$, $i\in I$, the $w_{i,j}$, $i\in J$, the inputs
$f_i$, $i\notin I$, and the test functions $g_{i,j}$, $i\notin J$. We denote by $\nu_w$ the law of $\mathbf w$ and by $W$ the closed subspace of $H_1^m\times H_2^{mk}$ in which $\mathbf w$ takes values, namely the product of the orthogonal complements of $\operatorname{span}\{e_{n_{i,1}},\dots,e_{n_{i,r}}\}$ in $H_1$, $i\in I$, and of $\tilde e_{n_i}$ in $H_2$, $i\in J$, with the copies of $H_1$ and $H_2$ containing the remaining inputs and test functions. The equations in \eqref{eq:expansion-fi-gij} define an affine homeomorphism
\[
 \Psi\colon\RR^\rho\times W\to H_1^m\times H_2^{mk},\qquad
 (\mathbf z,\mathbf w)\mapsto(\bff,\bfg),
\]
which maps $\nu_z\otimes\nu_w$ to $\gamma_1^{\otimes m}\otimes\gamma_2^{\otimes mk}$.

Let $(\mathbf z^0,\mathbf w^0)=\Psi^{-1}(\bff^0,\bfg^0)$. For $p\in P$ and
$(\mathbf z,\mathbf w)$ with $(\bff,\bfg)=\Psi(\mathbf z,\mathbf w)\in\calV^m\times H_2^{mk}$, put
\begin{equation*}
 \Gamma(p,\mathbf z,\mathbf w)=\Bigl(\bigl(\ell_{i,\alpha}(\Phi(p,f_i))\bigr)_{i\in I,\,\alpha\le r},
 \bigl(\langle\Phi(p,f_i),g_{i,j}\rangle_{H_2}\bigr)_{i\in J,\,j\le k}\Bigr)\in\RR^\rho.
\end{equation*}
If $(p,\bff,\bfg)\in\Sigma$ and $(\mathbf z,\mathbf w)=\Psi^{-1}(\bff,\bfg)$, then
$\Gamma(p,\mathbf z,\mathbf w)=0$. The map $\Gamma$ is $C^1$ near
$(p_0,\mathbf z^0,\mathbf w^0)$. For $i\in I$, the components
$\ell_{i,\alpha}(\Phi(p,f_i))$ depend on $\mathbf z$ only through $z_{i,1},\dots,z_{i,r}$.
For $i\in J$, the input $f_i$ is a component of $\mathbf w$, because $I$ and $J$ are
disjoint, so the component $\langle\Phi(p,f_i),g_{i,j}\rangle_{H_2}$ depends on $\mathbf z$
only through $\zeta_{i,j}$. Hence the derivative of $\Gamma$ with respect to $\mathbf z$ at
$(p_0,\mathbf z^0,\mathbf w^0)$ is block diagonal, with identity blocks
$[\ell_{i,\alpha}(v_{i,\beta})]_{\alpha,\beta=1}^r$ for $i\in I$ and nonzero scalar blocks
$c_i$ for $i\in J$ and $j=1,\dots,k$, and it is invertible by \eqref{eq:ell-i-alpha} and \eqref{eq:c-i}. By the implicit function
theorem, there are a coordinate neighborhood $\mathcal P$ of $p_0$, open neighborhoods
$\mathcal Z$ of $\mathbf z^0$ and $\mathcal W$ of $\mathbf w^0$ with
$\Psi(\mathcal Z\times\mathcal W)\subset\calV^m\times H_2^{mk}$, and a $C^1$ map
$G\colon\mathcal P\times\mathcal W\to\mathcal Z$ such that, for
$(p,\mathbf z,\mathbf w)\in\mathcal P\times\mathcal Z\times\mathcal W$,
\begin{equation}\label{eq:Gamma-iff-G}
 \Gamma(p,\mathbf z,\mathbf w)=0\quad\text{if and only if}\quad\mathbf z=G(p,\mathbf w).
\end{equation}

We now use this local description of $\Sigma$ to show that $\mathcal B_Q$ is null. Let
\[
 \mathcal U=\mathcal P\times\Psi(\mathcal Z\times\mathcal W),
\]
which is an open neighborhood of $(p_0,\bff^0,\bfg^0)$ in $P\times H_1^m\times H_2^{mk}$.
The sets $\mathcal P,\mathcal Z,\mathcal W$ and the maps $\Psi,\Gamma,G$ depend on the point
$(p_0,\bff^0,\bfg^0)$.

The point $(p_0,\bff^0,\bfg^0)\in\Sigma$ was
arbitrary, so every point of $\Sigma$ has a neighborhood $\mathcal U$ as above. Every open
cover of a subset of the separable metric space $P\times H_1^m\times H_2^{mk}$ has a countable
subcover, so $\Sigma$ is covered by countably many of these neighborhoods $\mathcal U$. Consequently,
$\mathcal B_Q=\pi(\Sigma)$ is contained in the union of the corresponding countably many
sets $\pi(\Sigma\cap\mathcal U)$. It therefore suffices to show that, for each such
$\mathcal U$, the set $\pi(\Sigma\cap\mathcal U)$ is contained in a null set.

The set $Q\cap\mathcal P$ is
relatively open in $Q$, hence it is a countable union of compact sets $L_h$, $h\ge1$. For
every $h$, let
\[
 \mathcal Q_h=\bigl\{(\mathbf z,\mathbf w)\in\RR^{\rho}\times\mathcal W\colon
 \text{ there is } p\in L_h \text{ with }\mathbf z=G(p,\mathbf w)\bigr\}.
\]
We show that
\begin{equation}\label{eq:local-inclusion}
 \pi(\Sigma\cap\mathcal U)\subset\bigcup_{h\ge1}\Psi(\mathcal Q_h).
\end{equation}
Let $(p,\bff,\bfg)\in\Sigma\cap\mathcal U$ and $(\mathbf z,\mathbf w)=\Psi^{-1}(\bff,\bfg)$.
By definition of $\mathcal U$ and since $\Psi$ is bijective, $p\in\mathcal P$ and
$(\mathbf z,\mathbf w)\in\mathcal Z\times\mathcal W$. By definition of $\Sigma$, $p\in Q$,
so $p\in L_h$ for some $h$, and the equations in \eqref{eq:bad-inputs} hold at
$(p,\bff,\bfg)$, which gives $\Gamma(p,\mathbf z,\mathbf w)=0$. By \eqref{eq:Gamma-iff-G}, this
means $\mathbf z=G(p,\mathbf w)$. Hence $(\mathbf z,\mathbf w)\in\mathcal Q_h$ and
$(\bff,\bfg)=\Psi(\mathbf z,\mathbf w)\in\Psi(\mathcal Q_h)$, which proves
\eqref{eq:local-inclusion}.

Let us now show that each $\mathcal Q_h$ is null for $\nu_z\otimes\nu_w$. Compactness of $L_h$
and continuity of $G$ show that $\mathcal Q_h$ is closed in the open set
$\RR^\rho\times\mathcal W$, hence Borel. For fixed $\mathbf w\in\mathcal W$, the section of
$\mathcal Q_h$ is the set $G(L_h,\mathbf w)$. The map $G(\cdot,\mathbf w)$ is $C^1$, hence
locally Lipschitz in coordinates, and finitely many coordinate balls on which it is
Lipschitz cover $L_h$. Since Lipschitz maps do not increase Hausdorff dimension
\cite{mattila1995geometry},
\[
 \dim_HG(L_h,\mathbf w)\le\dim_HL_h\le\dim_HQ<\rho, 
\]
where we used $L_h\subset Q$, the assumption on the Hausdorff dimension of $Q$ and we recall that $\rho=\abs{I}r+\abs{J}k$. Hence $G(L_h,\mathbf w)$ is Lebesgue null in $\RR^\rho$ \cite{mattila1995geometry}, and
$\nu_z\bigl(G(L_h,\mathbf w)\bigr)=0$ because $\nu_z$ has a Lebesgue density. Since $\mathcal Q_h$ is a Borel subset of $\RR^\rho\times\mathcal W$, by Tonelli's
theorem we obtain
\begin{equation}\label{eq:tonelli}
 (\nu_z\otimes\nu_w)(\mathcal Q_h)= \int_{\mathcal W}
    \left(\int_{\RR^\rho}
       \mathbf 1_{\mathcal Q_h}(\mathbf z,\mathbf w)\,d\nu_z(\mathbf z)
    \right)d\nu_w(\mathbf w)
 =\int_{\mathcal W}\nu_z\bigl(G(L_h,\mathbf w)\bigr)\,d\nu_w(\mathbf w)=0.
\end{equation}

Since $\Psi$ is an affine
homeomorphism, $\Psi(\mathcal Q_h)$ is Borel and $\Psi^{-1}(\Psi(\mathcal Q_h))=\mathcal Q_h$.
Since $\Psi$ maps $\nu_z\otimes\nu_w$ to $\gamma_1^{\otimes m}\otimes\gamma_2^{\otimes mk}$, \eqref{eq:tonelli} gives
\begin{equation}\label{eq:tonelli-2}
    \bigl(\gamma_1^{\otimes m}\otimes\gamma_2^{\otimes mk}\bigr)\bigl(\Psi(\mathcal Q_h)\bigr)
 =(\nu_z\otimes\nu_w)(\mathcal Q_h)=0 . 
\end{equation}

Finally, by \eqref{eq:local-inclusion} and \eqref{eq:tonelli-2}, the set
$\pi(\Sigma\cap\mathcal U)$ is contained in the null set $\bigcup_{h\ge1}\Psi(\mathcal Q_h)$, and hence it is null. Therefore, $\mathcal B_Q$ is
contained in a countable union of null sets and so it has
$\gamma_1^{\otimes m}\otimes\gamma_2^{\otimes mk}$ measure zero.
\end{proof}

\begin{proof}[Proof of \cref{thm:main}]
Take $f\in \mathcal{V}$. Choose model parametrizations as in \cref{def:model-class}, and set
\[
 P_{\ell\ell'}=U_\ell\times U_{\ell'},\qquad
 \Phi_{\ell\ell'}(t,u,f)=R_\ell(t,f)-R_{\ell'}(u,f),\qquad (t,u)\in P_{\ell\ell'}.
\]
Each $\Phi_{\ell\ell'}$ is jointly $C^1$. Exhaust each
$P_{\ell\ell'}$ by a countable family of compact sets $\{Q_h^{\ell\ell'}\}_h$, so that
\begin{equation}\label{eq:dimQh}
 \dim_H Q_h^{\ell\ell'}\le n_\ell+n_{\ell'}\le2d.
\end{equation}
Every pair of distinct unknowns $a_1\neq a_2$ has representatives on some
$Q_h^{\ell\ell'}$, namely, $(t,u)\in Q_h^{\ell\ell'}\cap(S_\ell\times S_{\ell'})$ with $a_1=\Psi_\ell(t)$ and $a_2=\Psi_{\ell'}(u)$. For every such $(t,u)$ and every $f\in\calV$, \eqref{eq:collision-rank} gives
\begin{equation}\label{eq:Phillp}
\Phi_{\ell\ell'}(t,u,f)=0\quad\implies\quad \rank D_f\Phi_{\ell\ell'}(t,u,f)\ge r.
\end{equation}

\ref{it:main-full}
Apply \cref{lem:avoidance} on each $Q_h^{\ell\ell'}$ with
$I=\{1,\ldots,m\}$ and $J=\varnothing$.
Its dimension condition holds because $mr>2d$.
The test variables $g_{i,j}$ are unused; by \eqref{eq:Phillp}, the lemma gives that 
\begin{multline*}
\gamma_1^{\otimes m}(\{\bff\in\mathcal{V}^m:\text{there is $(t,u)\in Q_h^{ll'}$ with $\psi_l(t)\neq\psi_{l'}(u)$} \\ \text{and $R_l(t,f_i)=R_{l'}(u,f_i)$ for every $i=1,\dots,m$}\})=0.
\end{multline*}
Taking the countable union over $\ell,\ell',h$ gives that
\[
\{\bff\in\mathcal{V}^m:\text{there are $a_1,a_2\in\mathcal{M}$ with $a_1\neq a_2$ and $R(a_1,f_i)=R(a_2,f_i)$ for every $i=1,\dots,m$}\}
\]
is contained in a Borel null set (since $S_l\subset U_l$). This proves the result.

\ref{it:main-scalar}
For each $I\subset\{1,\ldots,m\}$, put
$J=\{1,\ldots,m\}\setminus I$ and apply \cref{lem:avoidance}
on each $Q_h^{\ell\ell'}$. Indeed, by \eqref{eq:mr}, \eqref{eq:mk} and \eqref{eq:dimQh} we have
\[
 |I|r+|J|k\ge m\min\{r,k\}
 =\min\{mr,mk\}>2d\ge\dim_H Q_h^{\ell\ell'}.
\]
Suppose that two distinct unknowns $a_1,a_2$ give the same scalar data.
Choose representatives $(t,u)\in Q_h^{\ell\ell'}$ and let
\[
 I=\{i:R(a_1,f_i)=R(a_2,f_i)\}.
\]
For $i\in I$, the full responses agree, so \eqref{eq:Phillp} gives
$\rank D_f\Phi_{\ell\ell'}(t,u,f_i)\ge r$. For $i\notin I$, the
response difference is nonzero, yet the scalar data agree. Thus
\[
 \langle\Phi_{\ell\ell'}(t,u,f_i),g_{i,j}\rangle_{H_2}
 =\langle R(a_1,f_i)-R(a_2,f_i),g_{i,j}\rangle_{H_2}=0,
 \qquad j=1,\ldots,k.
\]
Hence $(\bff,\bfg)$ belongs to the Borel null set in
\eqref{eq:bad-inputs} for this compact piece and this choice of $I$.
The union over $\ell,\ell',h$ and all $I\subset\{1,\ldots,m\}$ is still
a Borel null set. Outside this set, any two distinct unknowns in $\calM$
give different values for at least one of the $mk$ scalar measurements.
\end{proof}

\begin{remark}\label[remark]{rem:shared-test-functions}
We now show that all the responses can be tested against the same test functions,
provided that $k>2d$, independently of the number $m$ of experiments, as anticipated in \cref{rem:scalar-count}.

Assume that
$g_{i,j}=g_j$ for $i=1,\dots,m$ and $j=1,\dots,k$, with $g_1,\dots,g_k\sim\gamma_2$
independent of each other and of the inputs $f_1,\dots,f_m$, and that $mr>2d$ and $k>2d$. Then the
conclusion of \cref{thm:main}\ref{it:main-scalar} still holds, namely, almost surely, for
every $a_1,a_2\in\calM$,
\[
 \text{if }\langle R(a_1,f_i),g_j\rangle_{H_2}=\langle R(a_2,f_i),g_j\rangle_{H_2},
 \text{ for }i=1,\dots,m\text{ and }j=1,\dots,k,\text{ then } a_1=a_2 .
\]

To prove this, use the maps $\Phi_{\ell\ell'}$ and compact sets
$Q_h^{\ell\ell'}$ from the proof of \cref{thm:main}.
For each compact piece and each input index $i$, apply
\cref{lem:avoidance} with one input, $I=\varnothing$ and $J=\{1\}$.
The dimension condition is
\[
 \dim_H Q_h^{\ell\ell'}\le2d<k.
\]
Thus the event that there exists $p\in Q_h^{\ell\ell'}$ satisfying
\[
 \Phi_{\ell\ell'}(p,f_i)\ne0,
 \qquad
 \langle\Phi_{\ell\ell'}(p,f_i),g_j\rangle_{H_2}=0
 \quad\text{for every }j
\]
is Borel and null. Indeed, the marginal law of
$(f_i,g_1,\ldots,g_k)$ is precisely the product law required by
the lemma, after conditioning the input on $\calV$.
Taking the countable union over $\ell,\ell',h$ and the finite
union over $i$ excludes all these events simultaneously.

Now let
\[
 \mathcal N=\bigl\{\mathbf f\in\mathcal V^m:\ \text{there are }a_1,a_2\in\calM\text{ with }
 a_1\neq a_2\text{ and }R(a_1,f_i)=R(a_2,f_i)\text{ for }i=1,\dots,m\bigr\}
\]
be the set of inputs for which the full responses fail to distinguish two unknowns. Since
$mr>2d$, \cref{thm:main}\ref{it:main-full} shows that $\mathcal N$ is contained in a
$\gamma_1(\cdot\mid\mathcal V)^{\otimes m}$-null set. For inputs outside $\mathcal N$ and every
distinct pair $a_1,a_2\in\calM$, some input $f_i$ satisfies
\[
 R(a_1,f_i)-R(a_2,f_i)\neq0.
\]
Outside the additional null set just constructed, this difference cannot be annihilated by all
the shared tests $g_j$. Hence the scalar data distinguish every distinct pair.
\end{remark}

The next lemma collects the properties of normalized secants and unit tangents used in the
proof of \cref{thm:stability} and in \cref{sec:fin-dim-sampling}.

\begin{lemma}\label[lemma]{lem:secants}
Let $X,Y$ be real Banach spaces, let $\calM\subset X$ be an embedded $C^1$ manifold of finite
dimension $d$, let $K\subset\calM$ be compact and let $G\colon\calM\to Y$ be of class $C^1$.
Put
\begin{equation}\label{eq:secants-tangents}
\begin{aligned}
 \calS_K(G)&=\Bigl\{\frac{G(a_1)-G(a_2)}{\norm{a_1-a_2}_X}\colon
 a_1,a_2\in K,\ a_1\ne a_2\Bigr\},\\
 \calT_K(G)&=\bigl\{dG_a[v]\colon a\in K,\ v\in T_a\calM,\ \norm{v}_X=1\bigr\}.
\end{aligned}
\end{equation}
Then the following hold.
\begin{enumerate}
\item\label{it:secants-compact} The sets $\overline{\calS_K(G)}$ and $\calT_K(G)$ are
compact, and so is $\overline{\calS_K(G)}\cup\calT_K(G)$.
\item\label{it:secants-closure} $\overline{\calS_K(G)}\subset\calS_K(G)\cup\calT_K(G)$.
\item\label{it:secants-zero} If $G$ is injective on $K$ and $dG_a$ is injective on
$T_a\calM$ for every $a\in K$, then $0\notin\overline{\calS_K(G)}\cup\calT_K(G)$.
\end{enumerate}
\end{lemma}

\begin{proof}
The compactness and nonvanishing statements are
\cite[Lemma~5.2]{alberti2026modelclass}. Its proof also gives
\ref{it:secants-closure}: distinct limiting endpoints give a secant,
whereas coalescing endpoints give a normalized tangent derivative.
\end{proof}

\begin{proof}[Proof of \cref{thm:stability}]
The conclusion is immediate when $K$ has at most one point.
Assume
henceforth that $K$ contains at least two points. For each sample,
write $G\colon\calM\to Y$ for the sampled data map, where
\[
 \begin{aligned}
  Y&=H_2^m,    &G(a)&=\bigl(R(a,f_i)\bigr)_{i=1}^m
     &&\text{in \ref{it:stab-full}},\\
  Y&=\RR^{mk}, &G(a)&=\bigl(\langle R(a,f_i),g_{i,j}\rangle_{H_2}\bigr)_{i,j}
     &&\text{in \ref{it:stab-scalar}}.
 \end{aligned}
\]
Restricting the manifold charts to $K$ makes it a $C^1$ model
class of dimension at most $d$, see \Cref{ex:manifold}. By \eqref{eq:rank-stability-1}, we may apply
\cref{thm:main} with $r=r_s$. In each case, $G$ is therefore injective
on $K$ outside the corresponding Borel null set of samples.

We now show that also the differentials $dG_a$ are injective for every $a\in K$. Take a countable $C^2$ atlas
$\varphi_\ell:O_\ell\subset\RR^d\to\calM$ and define
\[
 \Phi_\ell(t,\omega,f)
 =D_aR(\varphi_\ell(t),f)[d\varphi_{\ell,t}[\omega]],
 \qquad (t,\omega,f)\in O_\ell\times\mathbb S^{d-1}\times\calV.
\]
These maps are jointly $C^1$. Choose compact exhaustions
$(C_{\ell,h})_{h\ge1}$ of $O_\ell$, and put
\[
 P_\ell=O_\ell\times\mathbb S^{d-1},\qquad
 Q_{\ell,h}=(C_{\ell,h}\cap\varphi_\ell^{-1}(K))
             \times\mathbb S^{d-1}.
\]
The sets $Q_{\ell,h}$ are compact and have Hausdorff dimension at most
$2d-1$. Every nonzero tangent vector at a point of $K$ is a nonzero
scalar multiple of some $d\varphi_{\ell,t}[\omega]$ represented in
one of these sets. Moreover, \eqref{eq:rank-stability-2} gives
\[
 \rank D_f\Phi_\ell(t,\omega,f)\ge r_t,
 \qquad (t,\omega)\in Q_{\ell,h},
\]
whenever $\Phi_\ell(t,\omega,f)=0$.
Apply \cref{lem:avoidance} with $P=P_\ell$, $Q=Q_{\ell,h}$ and $r=r_t$.
For \ref{it:stab-full}, take $I=\{1,\ldots,m\}$ and $J=\varnothing$;
the required inequality is $mr_t>2d-1$.
For \ref{it:stab-scalar}, use every partition
$I\cup J=\{1,\ldots,m\}$; since $mk>2d$,
\[
 |I|r_t+|J|k\ge m\min\{r_t,k\}>2d-1
 \ge\dim_H Q_{\ell,h}.
\]

For $p=(t,\omega)\in Q_{\ell,h}$, put $a=\varphi_\ell(t)$ and
$v=d\varphi_{\ell,t}[\omega]$, so that
$\Phi_\ell(p,f_i)=D_aR(a,f_i)[v]$ for every $i$.
In \ref{it:stab-full}, $dG_a[v]=0$ precisely when
$\Phi_\ell(p,f_i)=0$ for every $i$.
In this case take $I=\{1,\ldots,m\}$ and $J=\varnothing$.
In \ref{it:stab-scalar}, $dG_a[v]=0$ precisely when
$\langle\Phi_\ell(p,f_i),g_{i,j}\rangle_{H_2}=0$ for every $i,j$.
Take $I=\{i:\Phi_\ell(p,f_i)=0\}$ and $J=\{1,\ldots,m\}\setminus I$.
For each $i\in J$, the nonzero vector $\Phi_\ell(p,f_i)$ is therefore
orthogonal to $g_{i,1},\ldots,g_{i,k}$.
In both cases, \eqref{eq:rank-stability-2} gives
$\rank D_f\Phi_\ell(p,f_i)\ge r_t$ for every $i\in I$.
Thus $p$ satisfies the conditions in \eqref{eq:bad-inputs}
with $\Phi=\Phi_\ell$, $Q=Q_{\ell,h}$ and $r=r_t$.

The hypotheses $mr_t>2d-1$ and, for the scalar data, $mk>2d$, give
\begin{equation}\label{eq:stability-tangent-count}
 \begin{aligned}
  \dim_H Q_{\ell,h}&\le 2d-1<mr_t &&\text{(full data)},\\
  \dim_H Q_{\ell,h}&\le 2d-1<\min\{mr_t,mk\}\le |I|r_t+|J|k
     &&\text{(scalar data)}.
 \end{aligned}
\end{equation}
By \eqref{eq:stability-tangent-count}, \cref{lem:avoidance} makes the
set in \eqref{eq:bad-inputs} Borel and null for each fixed $\ell,h,I$.
For the full data this set is a cylinder, so its set of input tuples
is also Borel and null. The union over the countably many pairs
$(\ell,h)$ and the finitely many choices of $I$ is still null.
Outside this union the differential is injective at every $a\in K$,
since every nonzero vector in $T_a\calM$ is a scalar multiple of
some $d\varphi_{\ell,t}[\omega]$ with $(t,\omega)\in Q_{\ell,h}$.

%As in the proof of \cref{thm:main}, classify the inputs according to whether $\Phi_\ell(t,\omega,f_i)$ vanishes and take the countable union of the resulting Borel null sets. Outside these sets, no nonzero tangent vector is annihilated by the differential of the relevant sampled data map. Thus these differentials are injective at every point of $K$.

Fix now a sample outside the relevant exceptional sets.
By \cref{lem:secants}, $\overline{\calS_K(G)}$ is nonempty, compact,
and excludes zero. Hence
\[
 c=\min_{z\in\overline{\calS_K(G)}}\norm z>0,
 \qquad
 \norm{a_1-a_2}_X\le c^{-1}\norm{G(a_1)-G(a_2)},
 \quad a_1,a_2\in K.
\]
These are the asserted estimates.
\end{proof}

\subsection{Proofs for the Calder\'on problem}\label{sec:proof-calderon}
In this subsection, solutions, boundary data and test functions may be complex valued: function
spaces denote the complexifications of the real ones, operators their complex-linear extensions,
and duality pairings are bilinear, with complex conjugates written explicitly. Complexification
preserves rank and compactness, and coefficients are always real.

We write $\Lambda_\sigma^{\rm DN},\Lambda_q^{\rm DN}\colon H^{1/2}(\partial\Omega)\to
H^{-1/2}(\partial\Omega)$ for the Dirichlet-to-Neumann maps of $\nabla\cdot(\sigma\nabla u)=0$
and $(-\Delta+q)u=0$, the latter being defined when zero is not a Dirichlet eigenvalue of
$-\Delta+q$. If $\essinf_\Omega\sigma>0$, then $\Lambda_\sigma^{\rm DN}$ induces an isomorphism
$H^{1/2}(\partial\Omega)/\CC\to H^{-1/2}_\diamond(\partial\Omega)$, where $\diamond$ means that
the distribution annihilates constants, and $\Lambda_\sigma^{\rm ND}$ is its inverse; the
measured operator is its restriction to $L^2_\diamond(\partial\Omega)$, with boundary-mean-zero
outputs. Both DN maps are obtained by inverting $-\nabla\cdot(\sigma\nabla\,\cdot\,)$ and
$-\Delta+q\colon H^1_0(\Omega)\to H^{-1}(\Omega)$, which depend affinely on
$\sigma,q\in L^\infty(\Omega)$, so they are analytic in the coefficient on the open subsets of
$L^\infty(\Omega)$ where they are defined; the same holds for $\sigma\mapsto\Lambda^{\rm ND}_\sigma$
\cite{calderon1980inverse,garde2022series}. We denote by $d\Lambda^{\rm DN}_\sigma[v]$,
$d\Lambda^{\rm DN}_q[w]$ and $d\Lambda^{\rm ND}_\sigma[v]$, the latter as an operator on
$L^2_\diamond(\partial\Omega)$, their derivatives in the directions $v,w\in L^\infty(\Omega)$.

We now prove \cref{thm:intro-schrodinger} restated as the following proposition.

\begin{proposition}\label[proposition]{prop:schrodinger-rigidity}
Let $\Omega\subset\RR^n$, $n\ge3$, be a bounded Lipschitz domain.
Let $q_1,q_2,q\in L^\infty(\Omega)$, and suppose zero is not a
Dirichlet eigenvalue of $-\Delta+q_1$, $-\Delta+q_2$ or $-\Delta+q$.
\begin{enumerate}
\item\label{it:schrodinger-secant}
If $q_1\ne q_2$, then $\Lambda_{q_1}^{\rm DN}-\Lambda_{q_2}^{\rm DN}\colon H^{1/2}(\partial\Omega)\to H^{-1/2}(\partial\Omega)$
has infinite rank.
\item\label{it:schrodinger-tangent}
If $0\ne w\in L^\infty(\Omega)$, then $d\Lambda_q^{\rm DN}[w]\colon H^{1/2}(\partial\Omega)\to H^{-1/2}(\partial\Omega)$
has infinite rank.
\end{enumerate}
\end{proposition}
\begin{proof}
We unify the notations in the following way. In \ref{it:schrodinger-secant}, set $h=q_1-q_2$, and
$T=\Lambda_{q_1}^{\rm DN}-\Lambda_{q_2}^{\rm DN}$.
In \ref{it:schrodinger-tangent}, set $q_1=q_2=q$, $h=w$, and
$T=d\Lambda_q^{\rm DN}[w]$.
The Alessandrini identity and its linearization
\cite{alessandrini1988stable} give
\begin{equation}\label{eq:boundary-pairing-T}
 \langle Tu_1|_{\partial\Omega},u_2|_{\partial\Omega}\rangle
 =\int_\Omega hu_1u_2,
 \qquad (-\Delta+q_j)u_j=0.
\end{equation}
Suppose $\rank T=r<\infty$.

Extend $q_j,h$ by zero outside $\Omega$ and fix a ball
$B\supset\overline\Omega$.
For a unit vector $e\in\RR^n$, choose orthonormal
$\theta,\eta\in e^\perp$ and put $\rho=\theta+i\eta$.
For $s,t\in\RR$, define
\[
 \zeta_{1,s}^\tau
 =\tau\rho+ise+\frac{s^2}{4\tau}\overline\rho,
 \qquad
 \zeta_{2,t}^\tau
 =-\tau\rho+ite-\frac{t^2}{4\tau}\overline\rho .
\]
Their complex bilinear squares vanish, and
$\zeta_{1,s}^\tau+\zeta_{2,t}^\tau\to i(s+t)e$.
The standard CGO construction \cite{sylvester1987global}
(see also \cite[Theorem~3.9]{salo2008calderon}) provides solutions in $H^1(\Omega)$
\[
 u_{1,s}^\tau=e^{\zeta_{1,s}^\tau\cdot x}
                 (1+\psi_{1,s}^\tau),
 \qquad
 u_{2,t}^\tau=e^{\zeta_{2,t}^\tau\cdot x}
                 (1+\psi_{2,t}^\tau),
\]
with $\psi_{1,s}^\tau,\psi_{2,t}^\tau\to0$ in $L^2(B)$
for fixed $s,t$ as $\tau\to\infty$.
The product exponential converges uniformly on $\Omega$, so
Cauchy--Schwarz yields
\[
 \int_\Omega h u_{1,s}^\tau u_{2,t}^\tau
 \longrightarrow \widehat h((s+t)e),
 \qquad
 \widehat h(\xi)=\int_\Omega h(x)e^{i\xi\cdot x}\,dx.
\]
Therefore, since we assumed that $\operatorname{rank}T=r$, \eqref{eq:boundary-pairing-T} gives that for every choice $s_i,t_j\in\mathbb R$, $i,j=1,\dots,r+1$, the following holds:
\[
 \det[\widehat h((s_i+t_j)e)]_{i,j=1}^{r+1}=0.
\]
Fix $c\in\RR$, and take $s_i=iR$, $t_j=c-jR$.
As $R\to\infty$, the Riemann--Lebesgue lemma makes this matrix
converge to $\widehat h(ce)I_{r+1}$.
Thus $\widehat h(ce)^{r+1}=0$.
Since $c$ and $e$ are arbitrary, $\widehat h=0$, hence
$h=0$, a contradiction.
\end{proof}

We now show that boundary determination requires much less than equality of the DN maps: it suffices that their difference be compact, and the same holds at the linearised level.

\begin{proposition}\label[proposition]{prop:boundary-trace}
Let $\Omega\subset\RR^n$, $n\ge2$, be a bounded $C^{1,1}$ domain.
Let $\sigma_1,\sigma_2,\sigma\in L^\infty_+(\Omega)\cap W^{2,\infty}(\Omega)$.
\begin{enumerate}
\item\label{it:boundary-secant}
If $\Lambda_{\sigma_1}^{\rm DN}-\Lambda_{\sigma_2}^{\rm DN}\colon
H^{1/2}(\partial\Omega)\to H^{-1/2}(\partial\Omega)$ is compact,
then $\sigma_1=\sigma_2$ on $\partial\Omega$.
\item\label{it:boundary-tangent}
If $v\in W^{2,\infty}(\Omega)$ and
$d\Lambda_\sigma^{\rm DN}[v]\colon H^{1/2}(\partial\Omega)\to
H^{-1/2}(\partial\Omega)$ is compact, then $v=0$ on $\partial\Omega$.
\end{enumerate}
\end{proposition}
\begin{proof}
We use the pointwise boundary determination of \cite{brown2001recovering}, in the form of \cite[Theorem~A.1]{garciaZhang2016}; boundary determination goes back to \cite{kohn1984determining,sylvester1988inverse,alessandrini1990singular}. For almost every $x_0\in\partial\Omega$ with respect to surface measure, there is a sequence $f_N\in H^{1/2}(\partial\Omega)$, depending only on $\Omega$ and $x_0$, such that
\begin{equation}\label{eq:layer-data}
 \sup_N \|f_N\|_{H^{1/2}(\partial\Omega)}<\infty,
 \qquad \|f_N\|_{L^2(\partial\Omega)}=O(N^{-1/2}).
\end{equation}
Given $\alpha\in C(\overline{\Omega})$ with $\alpha>0$ in $C(\overline{\Omega})$, by the same theorem, the solution to
\[
 \nabla\cdot(\alpha\nabla u_N)=0\quad\text{in }\Omega,
 \qquad u_N|_{\partial\Omega}=f_N,
\]
satisfies
\begin{equation}\label{eq:layer-concentration}
 \int_\Omega b|\nabla u_N|^2\longrightarrow b(x_0),
 \quad\text{for } b\in C(\overline\Omega).
\end{equation}

Let us now prove \ref{it:boundary-secant}. Fix $x_0\in\partial\Omega$ such that \eqref{eq:layer-data} and \eqref{eq:layer-concentration} hold; by the aforementioned result, almost every $x_0$ has this property. Sobolev embedding, applied in $W^{2,p}(\Omega)$ with $p>n$,
gives continuous representatives of $\sigma_1,\sigma_2$ on $\overline\Omega$. Denote by $u_N^{(j)}$ the solution with
conductivity $\sigma_j$ and boundary value $f_N$, for $j=1,2$.
The weak definition of the DN map and \eqref{eq:layer-concentration} (see also \cite[Theorem A.2]{garciaZhang2016}) give
\begin{equation*}
 \langle\Lambda_{\sigma_j}^{\rm DN}f_N,\overline{f_N}\rangle
   =\int_\Omega\sigma_j|\nabla u_N^{(j)}|^2
   \longrightarrow\sigma_j(x_0).
\end{equation*}
Taking the difference for $j=1,2$ we get
\begin{equation}\label{eq:aless-diff}
    \langle\bigl(\Lambda_{\sigma_1}^{\rm DN}-\Lambda_{\sigma_2}^{\rm DN}\bigr)f_N,\overline{f_N}\rangle\longrightarrow\sigma_1(x_0)-\sigma_2(x_0).
\end{equation}
The bounds in \eqref{eq:layer-data} imply weak convergence of $f_N$ to 0 in $H^{1/2}(\partial\Omega)$ by the continuity of the embedding of $H^{1/2}(\partial\Omega)$ into $L^2(\partial\Omega)$. Moreover, compactness of $\Lambda_{\sigma_1}^{\rm DN}-\Lambda_{\sigma_2}^{\rm DN}$ implies that $\bigl(\Lambda_{\sigma_1}^{\rm DN}-\Lambda_{\sigma_2}^{\rm DN}\bigr)f_N$ converges strongly to 0 in $H^{-1/2}(\partial\Omega)$. Therefore, the left-hand side in \eqref{eq:aless-diff} goes to 0 as $N\to\infty$ and this gives $\sigma_1(x_0)=\sigma_2(x_0)$. By continuity of $\sigma_1$ and $\sigma_2$, we conclude that $\sigma_1=\sigma_2$ on $\partial\Omega$.

For \ref{it:boundary-tangent}, the classical differentiated energy
identity is
\begin{equation}\label{eq:cond-alessandrini-lin}
 \langle d\Lambda_\sigma^{\rm DN}[v]f,g\rangle
   =\int_\Omega v\nabla u_f\cdot\nabla u_g,
\end{equation}
where $u_f, u_g$ solve $\nabla\cdot(\sigma\nabla u)=0$ with boundary traces $f,g$ respectively. By Sobolev embeddings, we choose again continuous representatives of $\sigma,v$ on $\overline{\Omega}$. Taking $f=f_N$ and $g=\overline{f_N}$ in \eqref{eq:cond-alessandrini-lin}, using \eqref{eq:layer-concentration} with $b=v$, and reasoning as in \ref{it:boundary-secant} we conclude the proof.
\end{proof}

We now collect two auxiliary facts on Schrödinger DN maps and multiplication operators on the boundary, which will be used in the sequel.

\begin{lemma}\label[lemma]{lem:schrodinger-smoothing}
Let $\Omega\subset\RR^n$, $n\ge2$, be a bounded $C^{1,1}$ domain.
\begin{enumerate}
\item\label{it:smoothing} If $q_1,q_2,q,w\in L^\infty(\Omega)$ and zero is
not a Dirichlet eigenvalue of $-\Delta+q_1$, $-\Delta+q_2$ or $-\Delta+q$,
then
\[
 \Lambda_{q_1}^{\rm DN}-\Lambda_{q_2}^{\rm DN},\quad d\Lambda_q^{\rm DN}[w]
 \colon H^{1/2}(\partial\Omega)\to H^{1/2}(\partial\Omega)
\]
are compact.
\item\label{it:multiplier} Let $b\colon\partial\Omega\to\RR$ be Lipschitz,
let $M_b\colon H^{1/2}(\partial\Omega)\to
H^{1/2}(\partial\Omega)$, $M_bf=bf$, and let $R\colon H^{1/2}(\partial\Omega)\to
H^{1/2}(\partial\Omega)$ be compact. If $R-M_b$ has finite rank, then
$b=0$.
\end{enumerate}
\end{lemma}

\begin{proof}
\ref{it:smoothing} For $f\in H^{1/2}(\partial\Omega)$, let $P_qf\in H^1(\Omega)$ solve $(-\Delta+q)u=0$ with
trace $f$. By Rellich's theorem, $P_q\colon H^{1/2}(\partial\Omega)\to
L^2(\Omega)$ is compact. 

For $h\in L^2(\Omega)$, let $S_qh\in H^1_0(\Omega)$
be the weak solution of $(-\Delta+q)S_qh=h$, which exists and is unique
because zero is not a Dirichlet eigenvalue. In particular, $S_q$ defines a bounded operator from $L^2(\Omega)$ into $H^2(\Omega)$ \cite{gilbarg2001elliptic}, and by the trace theorem \cite{mclean2000} $\partial_\nu S_q\colon L^2(\Omega)\to
H^{1/2}(\partial\Omega)$ is bounded.

Finally, the
identities
\[
 (\Lambda_{q_1}^{\rm DN}-\Lambda_{q_2}^{\rm DN})f
   =\partial_\nu S_{q_1}\bigl((q_2-q_1)P_{q_2}f\bigr),
 \qquad d\Lambda_q^{\rm DN}[w]f=-\partial_\nu S_q(wP_qf)
\]
prove compactness.

\ref{it:multiplier} Lipschitz functions are bounded multipliers on
$L^2(\partial\Omega)$ and $H^1(\partial\Omega)$, hence on
$H^{1/2}(\partial\Omega)$ by interpolation \cite{mclean2000}. Thus $R-M_b$
is bounded on $H^{1/2}(\partial\Omega)$ and has finite rank, so it is
compact, and hence so is $M_b=R-(R-M_b)$. 

Suppose $b\ne0$. Choose nonempty
relatively open sets $V,U\subset\partial\Omega$ with $\overline V\subset U$
and $|b|\ge c>0$ on $U$, and a Lipschitz function $\chi$ with compact
support in $U$ and $\chi=1$ on $\overline V$. Then $\chi/b$, extended by
zero, is Lipschitz, and $M_{\chi/b}M_bf=f$ for every $f$ in the closed,
infinite-dimensional subspace of $H^{1/2}(\partial\Omega)$ consisting of the
functions supported in $\overline V$. By compactness of $M_b$, it follows that the identity of this subspace is a compact operator, which is impossible since it is infinite dimensional
\end{proof}

We are now ready to prove the main result of this section: the difference of two ND maps, as well as the Fréchet derivative of the ND map, is either zero or of infinite rank.

\begin{proposition}\label[proposition]{prop:conductivity-rank}
Let $\Omega\subset\RR^n$, $n\ge3$, be a bounded domain with $C^{1,1}$
boundary. Let $\sigma_1,\sigma_2,\sigma\in L^\infty_+(\Omega)\cap
W^{2,\infty}(\Omega)$.
\begin{enumerate}
\item\label{it:conductivity-secant} If $\sigma_1\ne\sigma_2$, then
$\Lambda_{\sigma_1}^{\rm ND}-\Lambda_{\sigma_2}^{\rm ND}\colon
L^2_\diamond(\partial\Omega)\to L^2_\diamond(\partial\Omega)$ has infinite
rank.
\item\label{it:conductivity-tangent} If $0\ne v\in W^{2,\infty}(\Omega)$,
then $d\Lambda_\sigma^{\rm ND}[v]\colon L^2_\diamond(\partial\Omega)\to
L^2_\diamond(\partial\Omega)$ has infinite rank.
\end{enumerate}
\end{proposition}

\begin{proof}
We argue by contradiction and assume that the operator in
\ref{it:conductivity-secant}, respectively \ref{it:conductivity-tangent},
has finite rank.

\emph{Step I: from the ND map to the DN map.}
Recall that, for every $\sigma\in L^\infty_+(\Omega)$, since the Dirichlet-to-Neumann map annihilates constants, it induces an isomorphism from $H^{1/2}(\partial\Omega)/\CC$ to $H^{-1/2}_\diamond(\partial\Omega)$. In this step we regard at it as an operator acting between these spaces. Its inverse is 
\[
    \mathcal N_\sigma\colon
 H^{-1/2}_\diamond(\partial\Omega)\to H^{1/2}(\partial\Omega)/\CC,\qquad \mathcal N_\sigma f=\Lambda_\sigma^{\rm ND}f,\ f\in L^2_\diamond(\partial\Omega),
\]
and its linearization at a direction $v$ obeys
\[
    d\mathcal N_\sigma[v]\colon H^{-1/2}_\diamond(\partial\Omega)\to H^{1/2}(\partial\Omega)/\CC,\qquad d\mathcal N_\sigma[v] f=d\Lambda_\sigma^{\rm ND}[v]f,\ f\in L^2_\diamond(\partial\Omega),
\]
where we are identifying a class in $H^{1/2}(\partial\Omega)/\CC$ with its zero mean representative. Let
\[
N=\mathcal N_{\sigma_1}-\mathcal N_{\sigma_2}
 \quad\text{in \ref{it:conductivity-secant}},\qquad
 N=d\mathcal N_\sigma[v]
 \quad\text{in \ref{it:conductivity-tangent}}.  
\]
Since the identification $H^{1/2}(\partial\Omega)/\CC\to L^2_\diamond(\partial\Omega)$ is injective and $L^2_\diamond(\partial\Omega)$ is dense in $H^{-1/2}_\diamond(\partial\Omega)$, by the contradiction assumptions on the operators in \ref{it:conductivity-secant} and \ref{it:conductivity-tangent}, we have that $\mathcal N_{\sigma_1}-\mathcal N_{\sigma_2}$ and $d\mathcal N_\sigma[v]$ have finite rank.

Let now
\[
 T=\Lambda_{\sigma_1}^{\rm DN}-\Lambda_{\sigma_2}^{\rm DN}
 \quad\text{in \ref{it:conductivity-secant}},\qquad
 T=d\Lambda_\sigma^{\rm DN}[v]
 \quad\text{in \ref{it:conductivity-tangent}}.
\]
We have
\begin{equation}\label{eq:nd-dn}
 N=-\mathcal N_{\sigma_1}T\mathcal N_{\sigma_2},
\end{equation}
with $\sigma_1=\sigma_2=\sigma$ in \ref{it:conductivity-tangent}. In \ref{it:conductivity-secant}, this follows by expanding the right-hand side, in \ref{it:conductivity-tangent} it follows by differentiating the identity $\mathcal N_\sigma \Lambda_\sigma^{\rm DN}=I_{H^{1/2}(\partial\Omega)/\CC}$. Therefore, \eqref{eq:nd-dn} gives that
\[
    T=-\Lambda_{\sigma_1}^{\rm DN}N\Lambda_{\sigma_2}^{\rm DN},
\]
and so that $T$ has finite rank. In particular, it has finite rank also as an operator from $H^{1/2}(\partial\Omega)$ to $H^{-1/2}(\partial\Omega)$.

\emph{Step II: from conductivities to Schr\"odinger potentials.} Recall the
Liouville transform~\cite{nachmanSylvesterUhlmann1988}. For
$\sigma\in L^\infty_+(\Omega)\cap W^{2,\infty}(\Omega)$, the potential
$q_\sigma=\Delta\sqrt\sigma/\sqrt\sigma$ is bounded, zero is not a Dirichlet
eigenvalue of $-\Delta+q_\sigma$, and
\begin{equation}\label{eq:liouville}
 \Lambda_{q_\sigma}^{\rm DN}
   =M_{\sigma^{-1/2}}\Lambda_\sigma^{\rm DN}M_{\sigma^{-1/2}}
       +\tfrac12M_{\sigma^{-1}\partial_\nu\sigma}.
\end{equation}
Since $\partial\Omega$ is $C^{1,1}$, the unit normal $\nu$ is Lipschitz, and
so are the boundary traces of $\psi$ and $\nabla\psi$ for every
$\psi\in W^{2,\infty}(\Omega)$. Hence all the multiplication operators
have Lipschitz coefficients, and they are bounded on
$H^{1/2}(\partial\Omega)$ and, by duality, on $H^{-1/2}(\partial\Omega)$.

In \ref{it:conductivity-secant}, $T$ is compact, being of finite rank, so
$\sigma_1=\sigma_2$ on $\partial\Omega$ by
\cref{prop:boundary-trace}, part \ref{it:boundary-secant}. Write
$q_j=q_{\sigma_j}$ and let
\[
 \alpha=\sigma_1^{-1/2}=\sigma_2^{-1/2},\qquad
 \beta=\sigma_1^{-1}\partial_\nu\sigma_1-\sigma_2^{-1}\partial_\nu\sigma_2
 \qquad\text{on }\partial\Omega.
\]
Subtracting \eqref{eq:liouville} for $\sigma_1$ and $\sigma_2$ gives
\[
 \bigl(\Lambda_{q_1}^{\rm DN}-\Lambda_{q_2}^{\rm DN}\bigr)-\tfrac12M_\beta
   =M_\alpha TM_\alpha .
\]
The right-hand side has finite rank. On the left-hand side,
$\Lambda_{q_1}^{\rm DN}-\Lambda_{q_2}^{\rm DN}$ is compact on
$H^{1/2}(\partial\Omega)$ by
\cref{lem:schrodinger-smoothing}, part \ref{it:smoothing}, and $\beta$ is
Lipschitz. Hence \cref{lem:schrodinger-smoothing}, part \ref{it:multiplier}, gives $\beta=0$, that is,
$\partial_\nu\sigma_1=\partial_\nu\sigma_2$ on $\partial\Omega$. Therefore
$\Lambda_{q_1}^{\rm DN}-\Lambda_{q_2}^{\rm DN}=M_\alpha TM_\alpha$ has
finite rank. As a result, \cref{prop:schrodinger-rigidity}, part \ref{it:schrodinger-secant}, gives $q_1=q_2=:q$, and the Liouville transform and the fact that $\sigma_1=\sigma_2$ on $\partial\Omega$ imply $\sigma_1=\sigma_2$, a contradiction.

In \ref{it:conductivity-tangent}, $T$ is compact, so $v=0$ on
$\partial\Omega$ by \cref{prop:boundary-trace}, part \ref{it:boundary-tangent}.
Write $q=q_\sigma$ and $\dot q=\frac{d}{dt}q_{\sigma+tv}\big|_{t=0}$, which
belongs to $L^\infty(\Omega)$ because $t\mapsto\sqrt{\sigma+tv}$ is smooth
with values in $W^{2,\infty}(\Omega)$ for small $|t|$. Let
\[
    \alpha=\sigma^{-1/2},\qquad \beta=\frac{d}{dt}\Bigl((\sigma+tv)^{-1}\partial_\nu(\sigma+tv)\Bigr)
 \Big|_{t=0}=\sigma^{-1}\partial_\nu v\qquad\text{on }\partial\Omega.
\]
Differentiating \eqref{eq:liouville} for $\sigma+tv$ at $t=0$ gives
\[
 d\Lambda_q^{\rm DN}[\dot q]-\tfrac12M_\beta=M_\alpha TM_\alpha .
\]
As in \ref{it:conductivity-secant}, \cref{lem:schrodinger-smoothing}, part \ref{it:multiplier}, gives
$\beta=0$, that is, $\partial_\nu v=0$ on $\partial\Omega$. Therefore
$d\Lambda_q^{\rm DN}[\dot q]=M_\alpha TM_\alpha$ has finite rank. Consequently, \cref{prop:schrodinger-rigidity}, part \ref{it:schrodinger-tangent}, gives
$\dot q=0$. Differentiating $\Delta\sqrt{\sigma+tv}=q_{\sigma+tv}\sqrt{\sigma+tv}$ at $t=0$, gives
\[
    -\Delta\phi+q\phi=0,
\]
where $\phi=\frac{d}{dt}\sqrt{\sigma+tv}\big|_{t=0}=v/(2\sqrt\sigma)$. Since $\phi=0$ on $\partial\Omega$ we conclude $\phi=0$ in $\Omega$, hence $v=0$ in $\Omega$, a contradiction.
\end{proof}

\begin{proof}[Proof of \cref{thm:calderon}]
Put $R(\sigma,f)=\Lambda^{\rm ND}_\sigma f$. Since $R$ is linear in $f$,
\[
    D_fR(\sigma_1,f)-D_fR(\sigma_2,f)=\Lambda^{\rm ND}_{\sigma_1}-\Lambda^{\rm ND}_{\sigma_2},
\] 
which
has infinite rank for distinct $\sigma_1,\sigma_2\in\calM$ by \cref{prop:conductivity-rank}. Hence
\eqref{eq:collision-rank} holds with $r=2d+1$. \cref{thm:main}, applied with $H_1=H_2=\calV=L^2_\diamond(\partial\Omega)$, so that
$\gamma_1(\cdot\mid\calV)=\gamma_1$, and $m=1$, gives \cref{thm:calderon}.
\end{proof}

\begin{proof}[Proof of \cref{thm:calderon-stability}]
Since $\sigma\mapsto\Lambda^{\rm ND}_\sigma$ is analytic in $L^\infty(\Omega)$
\cite{garde2022series} and
$W^{2,\infty}(\Omega)$ embeds into $L^\infty(\Omega)$ continuously, the map
$(\sigma,f)\mapsto\Lambda^{\rm ND}_\sigma f$ is jointly $C^2$ on $\calM\times L^2_\diamond(\partial\Omega)$, with
\[
    D_f(\Lambda^{\rm ND}_\sigma f)=\Lambda^{\rm ND}_\sigma,\qquad D_f(D_\sigma(\Lambda^{\rm ND}_\sigma f)[v])=d\Lambda^{\rm ND}_\sigma[v].
\]
The continuous embedding $L^2_\diamond(\partial\Omega)\subset H^{-1/2}_\diamond(\partial\Omega)$ and the
map sending a class in $H^{1/2}(\partial\Omega)/\CC$ to its mean-zero representative in
$L^2_\diamond(\partial\Omega)$ are bounded, linear and independent of $\sigma$. Hence the
derivative $d\Lambda^{\rm ND}_\sigma[v]$ of the measured operator is the restriction to
$L^2_\diamond(\partial\Omega)$ of the derivative of $\Lambda^{\rm ND}_\sigma$ on these Sobolev
spaces. Since $T_\sigma\calM\subset W^{2,\infty}(\Omega)$,
\cref{prop:conductivity-rank} show that \eqref{eq:rank-stability-1}
and \eqref{eq:rank-stability-2} hold with $r_s=r_t=2d+1$. \cref{thm:stability}, applied with $H_1=H_2=\calV=L^2_\diamond(\partial\Omega)$, so that $\gamma_1(\cdot\mid\calV)=\gamma_1$, $X=W^{2,\infty}(\Omega)$ and $m=1$, gives \cref{thm:calderon-stability}.
\end{proof}

\subsection{Proofs for the inverse problem with semilinear equation}\label{sec:proof_sl}

Throughout, $\lambda_1>0$ is the first Dirichlet eigenvalue of $-\Delta$ in $\Omega$. We fix
$s>n$ and write $W=W^{2,s}(\Omega)$ and $B=W^{2-1/s,s}(\partial\Omega)$.

A solution of \eqref{eq:sl-pde} with $u=f$ on $\partial\Omega$ is a function
$u\in H^1(\Omega)\cap L^\infty(\Omega)$ with trace $f$ such that
\[
    \int_\Omega\nabla u\cdot\nabla\varphi=\int_\Omega qu^p\varphi,\quad \varphi\in H^1_0(\Omega).
\]

\begin{proof}[Proof of \cref{prop:sl-technical}]
For fixed $q$, small-data well-posedness is known
\cite[Theorem~2.1]{nurminen2023unbounded}; we record a uniform, jointly smooth version.
Choose $\rho>0$ with
\begin{equation}\label{eq:sl-rho}
 pM\rho^{p-1}<\lambda_1/2.
\end{equation}
If $u,v\in H^1(\Omega)\cap L^\infty(\Omega)$ are solutions with the same trace
and $\norm{u}_\infty,\norm{v}_\infty<\rho$, then $w=u-v\in H^1_0(\Omega)$
satisfies $-\Delta w=qcw$, where
\[
  c=\sum_{j=0}^{p-1}u^jv^{p-1-j},\qquad \norm{c}_\infty\le p\rho^{p-1}.
\]
Testing $-\Delta w=qcw$ with $w$ and applying Poincar\'e's inequality gives
\[
    \norm{\nabla w}_2^2\le(pM\rho^{p-1}/\lambda_1)\norm{\nabla w}_2^2,
\]
hence $u=v$.
The polynomial map
\[
 G\colon L^\infty(\Omega)\times B\times W\to L^s(\Omega)\times B,
 \qquad G(q,f,u)=(\Delta u+qu^p,u|_{\partial\Omega}-f)
\]
is smooth, and $D_uG(0,0,0)=(\Delta,\operatorname{Tr})$, where $\operatorname{Tr}$ is the trace operator, is an isomorphism
\cite[Theorem~9.15 and Lemma~9.17]{gilbarg2001elliptic}
\cite[Section~1.5]{grisvard1985}.
The implicit function theorem gives a smooth solution map $S(q,f)\in W$
for $\norm{q}_\infty,\norm{f}_B<r$. Since $S(q,0)=0$, shrinking $r$ so that
$D_fS$ is uniformly bounded gives $\norm{S(q,f)}_W\le C_0\norm{f}_B$.
Set
\[
 \kappa=\max\{1,(M/r)^{1/(p-1)}\},\qquad
 U(q,f)=\kappa^{-1}S(\kappa^{1-p}q,\kappa f).
\]
Scaling the equation shows that $U(q,f)$ solves \eqref{eq:sl-pde} with trace $f$
for all $q\in A_M$ and $\norm{f}_B<r/\kappa$; it is jointly smooth and
$\norm{U(q,f)}_W\le C_0\norm{f}_B$.
The embeddings $H^\alpha(\partial\Omega)\hookrightarrow B$ and
$W\hookrightarrow C^1(\overline\Omega)$ are continuous.
Writing $C_\alpha,C_\infty$ for the norms of $H^\alpha(\partial\Omega)\hookrightarrow B$ and of
$W\hookrightarrow L^\infty(\Omega)$, choose $\delta>0$ such that
\[
    C_\alpha\delta<r/\kappa,\qquad C_\infty C_0C_\alpha\delta<\rho.
\]
Thus $u_{q,f}=U(q,f)$ is the required unique small weak solution.

For $f\in\calV$, write $u=u_{q,f}$ and $h=-qu^{p-1}$.
Then $(-\Delta+h)u=0$ and $\norm{h}_\infty<\lambda_1/2$.
The associated form is coercive on $H^1_0(\Omega)$, so testing with
$u^-\in H^1_0(\Omega)$ gives $u\ge0$.
Now 
\[
    \Delta u-h^+u=-h^-u\le0,
\]
where $h^-=\max\{-h,0\}$ and $h=h^+-h^-$. The strong maximum principle
\cite[Theorem~9.6]{gilbarg2001elliptic} and the positive boundary values imply
$u>0$ on $\overline\Omega$.
Finally, $\calV$ is open because $H^\alpha(\partial\Omega)\hookrightarrow C(\partial\Omega)$,
and $R(q,f)=\partial_\nu U(q,f)|_{\partial\Omega}$ is smooth since the normal
trace $W\to L^2(\partial\Omega)$ is bounded.
\end{proof}

We now compute the derivatives of the forward map \eqref{eq:forward-sl} that enter the rank
conditions, and express them through the Dirichlet-to-Neumann map of the Schr\"odinger
equation with potential $V_{q,f}$ defined in \eqref{eq:Vqf}.

\begin{lemma}\label[lemma]{lem:sl-derivative}
Let $\Omega\subset\RR^n$, $n\ge3$, be a bounded domain with $C^\infty$ boundary. Let $\alpha>(n+3)/2$, $M>0$, $A_M$ as in \eqref{eq:AM} and $\calV$ as in \eqref{eq:calV}. Let $q\in A_M$ and $f\in\calV$, and let $V_{q,f}=-p\,q\,u_{q,f}^{p-1}$. Then
$V_{q,f}\in L^\infty(\Omega)$ and, for every $t\in[0,1]$,
$-\Delta+tV_{q,f}\colon H^1_0(\Omega)\to H^{-1}(\Omega)$ is an isomorphism. Moreover:
\begin{enumerate}
\item\label{it:sld-f} for $g\in H^\alpha(\partial\Omega)$, $D_fR(q,f)g=\restr{\partial_\nu v_g}{\partial\Omega}$, where
$v_g$ is the unique solution in $H^1(\Omega)$ of
\[
 \Delta v_g+pqu_{q,f}^{p-1}v_g=0\ \text{in }\Omega,\qquad v_g=g\ \text{on }\partial\Omega,
\]
and, for every $g,\psi\in H^\alpha(\partial\Omega)$,
\[
 \int_{\partial\Omega}\bigl(D_fR(q,f)g\bigr)\psi=\bigl\langle\Lambda^{\rm DN}_{V_{q,f}}g,\psi\bigr\rangle ;
\]
\item\label{it:sld-q} for $h\in L^\infty(\Omega)$ and $g,\psi\in H^\alpha(\partial\Omega)$,
\[
 \int_{\partial\Omega}\Bigl(D_f\bigl(D_qR(q,f)[h]\bigr)g\Bigr)\psi
 =\bigl\langle d\Lambda^{\rm DN}_{V_{q,f}}\bigl[\dot V\bigr]g,\psi\bigr\rangle,\qquad
 \dot V=-phu_{q,f}^{p-1}-p(p-1)qu_{q,f}^{p-2}\dot u,
\]
where $\dot u=D_qu_{q,f}[h]$ is the unique solution in $H^1_0(\Omega)$ of
$(-\Delta+V_{q,f})\dot u=hu_{q,f}^p$.
\end{enumerate}
Here $\Lambda^{\rm DN}_V\colon H^{1/2}(\partial\Omega)\to H^{-1/2}(\partial\Omega)$ is the
Dirichlet-to-Neumann map of $(-\Delta+V)v=0$, and $d\Lambda^{\rm DN}_V$ is the derivative of
$V\mapsto\Lambda^{\rm DN}_V$.
\end{lemma}

\begin{proof}
These are the standard first-order linearization identities
\cite{isakovSylvester1994,johanssonNurminenSalo2026low}; we include their derivation.
By \eqref{eq:sl-rho}, $\norm{V_{q,f}}_\infty<\lambda_1/2$, so Poincar\'e's
inequality and Lax--Milgram give the stated isomorphisms for $t\in[0,1]$.
Differentiating the smooth solution map $U$ constructed above in $f$ and $q$
gives $v_g=D_fU(q,f)[g]\in W$ and $\dot u=D_qU(q,f)[h]\in W$ solving the
displayed boundary value problems; coercivity gives their uniqueness.
The bounded normal trace commutes with differentiation, and Green's formula
gives \ref{it:sld-f}. Differentiating that identity in $q$, using
$D_qD_fR=D_fD_qR$ and the chain rule for
$q\mapsto\Lambda^{\rm DN}_{-pqU(q,f)^{p-1}}$, gives \ref{it:sld-q}, including
the displayed expression for $\dot V$.
\end{proof}

The next result provides the infinite rank properties required to prove \cref{thm:sl-uniqueness,thm:sl-stability}.

\begin{proposition}\label[proposition]{prop:sl-rank}
Let $\Omega\subset\RR^n$, $n\ge3$, be a bounded domain with $C^\infty$ boundary. Let $\alpha>(n+3)/2$, $M>0$, $A_M$ as in \eqref{eq:AM} and $\calV$ as in \eqref{eq:calV}. Let $f\in\calV$.
\begin{enumerate}
\item\label{it:slr-secant} If $q_1\ne q_2$ in $A_M$, then $D_fR(q_1,f)-D_fR(q_2,f)\colon H^\alpha(\partial\Omega)\to L^2(\partial\Omega)$ has
infinite rank.
\item\label{it:slr-tangent} If $q\in A_M$ and $0\ne h\in L^\infty(\Omega)$, then
$D_f\bigl(D_qR(q,f)[h]\bigr)\colon H^\alpha(\partial\Omega)\to L^2(\partial\Omega)$ has infinite rank.
\end{enumerate}
\end{proposition}

\begin{proof}
Finite ranks are preserved by the complex-linear extensions to which
\cref{prop:schrodinger-rigidity} applies. 

We first transfer finite rank from the measured
operators to the Dirichlet-to-Neumann operators. Let $S\in\calL(H^\alpha(\partial\Omega),L^2(\partial\Omega))$ have finite rank,
and let $T\in\calL(H^{1/2}(\partial\Omega),H^{-1/2}(\partial\Omega))$ satisfy
\begin{equation}\label{eq:id-ST}
    \int_{\partial\Omega}(Sg)\psi=\langle Tg,\psi\rangle,\quad g,\psi\in H^\alpha(\partial\Omega).
\end{equation}
Since $H^\alpha(\partial\Omega)$ is dense in $H^{1/2}(\partial\Omega)$, $Tg=Sg$ for $g\in H^\alpha(\partial\Omega)$, with $L^2(\partial\Omega)$ embedded in
$H^{-1/2}(\partial\Omega)$. So $T(H^\alpha(\partial\Omega))$ is finite dimensional, hence closed. By density
and continuity, $T(H^{1/2}(\partial\Omega))\subset T(H^\alpha(\partial\Omega))$, and $T$ has finite rank.

\ref{it:slr-secant} Let $u_j=u_{q_j,f}$ and $V_j=V_{q_j,f}$, in the
notation of \cref{lem:sl-derivative}. By \cref{lem:sl-derivative}\ref{it:sld-f}, the
pair $S=D_fR(q_1,f)-D_fR(q_2,f)$ and $T=\Lambda^{\rm DN}_{V_1}-\Lambda^{\rm DN}_{V_2}$ satisfies \eqref{eq:id-ST}. If $S$ had finite rank, then so would $T$, and
\cref{prop:schrodinger-rigidity}\ref{it:schrodinger-secant} would give $V_1=V_2=:V$. Since
$q_j\,u_j^p=-\frac1pV\,u_j$, the difference $u_1-u_2\in H^1_0(\Omega)$ satisfies
\[
    (-\Delta+\frac1pV)(u_1-u_2)=0,
\] 
so $u_1=u_2=:u$ by \cref{lem:sl-derivative} with $t=1/p$.
Then 
\[
    (q_1-q_2)u^{p-1}=-\frac1p(V_1-V_2)=0,
\]
and $q_1=q_2$ because $u>0$, a
contradiction.

\ref{it:slr-tangent} By \cref{lem:sl-derivative}\ref{it:sld-q}, the pair
$S=D_f\bigl(D_qR(q,f)[h]\bigr)$ and $T=d\Lambda^{\rm DN}_{V_{q,f}}[\dot V]$ satisfies \eqref{eq:id-ST}. If $S$ had finite rank, then so would $T$, and
\cref{prop:schrodinger-rigidity}\ref{it:schrodinger-tangent} would give $\dot V=0$.
Dividing by $-p\,u_{q,f}^{p-2}\ne0$ gives 
\[
    hu_{q,f}=-(p-1)q\dot u,
\]
so the equation for
$\dot u$ becomes 
\[
    (-\Delta+\frac1pV_{q,f})\dot u=0
\] 
with $\dot u\in H^1_0(\Omega)$. Hence
$\dot u=0$ by \cref{lem:sl-derivative}, then $hu_{q,f}=0$, and $h=0$ because $u_{q,f}>0$, a
contradiction.
\end{proof}

\begin{proof}[Proof of \cref{thm:sl-uniqueness}]
Consider the forward map $R$ in \eqref{eq:forward-sl}, with $A_M$ in \eqref{eq:AM} and
$\calV$ in \eqref{eq:calV}. By \cref{prop:sl-rank}, the operators
$D_fR(q_1,f)-D_fR(q_2,f)$, $q_1\ne q_2$, have infinite rank for every $f\in\calV$, in
particular when $R(q_1,f)=R(q_2,f)$. Hence \eqref{eq:collision-rank} holds with $r=2d+1$. \cref{thm:main}, applied with the
separable Hilbert spaces $H^\alpha(\partial\Omega),L^2(\partial\Omega)$ defined in \cref{sec:semilinear}, the open set $\calV$,
$A=A_M$ and $m=1$, gives \cref{thm:sl-uniqueness}.
\end{proof}

\begin{proof}[Proof of \cref{thm:sl-stability}]
Consider the forward map $R$ in \eqref{eq:forward-sl}, with $A_M$ in \eqref{eq:AM} and
$\calV$ in \eqref{eq:calV}. By \cref{prop:sl-technical}, $R$ is $C^\infty$ on
$A_M\times\calV$; in particular, it is jointly $C^2$ on $\calM\times\calV$. By
\cref{prop:sl-rank}, the operators $D_fR(q_1,f)-D_fR(q_2,f)$, $q_1\ne q_2$, and
$D_f\bigl(D_qR(q,f)[h]\bigr)$, $h\ne0$, have infinite rank for every $f\in\calV$. Hence
\eqref{eq:rank-stability-1} and \eqref{eq:rank-stability-2} hold with $r_s=r_t=2d+1$. \cref{thm:stability}, applied with
$X=L^\infty(\Omega)$, the separable Hilbert spaces $H^\alpha(\partial\Omega),L^2(\partial\Omega)$ defined in
\cref{sec:semilinear}, the open set $\calV$ and $m=1$, gives \cref{thm:sl-stability}.
\end{proof}

\subsection{Proofs for the dynamical problems}\label{sec:proof-dynamic}

We first prove that a nonzero time-invariant operator has infinite rank, and then deduce the
abstract results of \cref{sec:dynamical} from \cref{thm:main,thm:stability}.

\begin{proof}[Proof of \cref{prop:infinite-rank}]
Suppose $\operatorname{ran}(Q)$ were nonzero and finite dimensional.
Commutation makes $\operatorname{ran}(Q)$ invariant under every $S_s$.
Strong continuity of the shifts becomes norm continuity on $\operatorname{ran}(Q)$, so
$S_s|_{\operatorname{ran}(Q)}$ is invertible for all sufficiently small $s>0$.
But $S_s^N=0$ whenever $Ns\ge T$, a contradiction.
\end{proof}

\begin{proof}[Proof of \cref{thm:dyn-uniqueness,thm:dyn-stability}]
Set $R(a,f)=F(a)f$. Differences $F(a_1)-F(a_2)$ commute with
the shifts, as do $dF_a[v]$, by differentiation in operator norm.
Injectivity makes the relevant operators nonzero, hence of infinite
rank by \cref{prop:infinite-rank}. Since
\[
 D_fR(a,f)=F(a),\qquad
 D_f(D_aR(a,f)[v])=dF_a[v],
\]
\cref{thm:main,thm:stability} apply with $\calV=H_1$, $m=1$ and
$r=r_s=r_t=2d+1$, respectively.
\end{proof}

We now turn to the heat equation of \cref{sec:heat-conduction}. To apply
\cref{thm:dyn-uniqueness,thm:dyn-stability}, we need the injectivity of $F$ and of its
derivative; the next lemma reduces both to the corresponding properties of the stationary
Neumann-to-Dirichlet map.

\begin{lemma}\label[lemma]{lem:heat-stationary}
Let $\Omega\subset\RR^n$ be a bounded Lipschitz domain, let $T>0$, and let $F$ be as in
\eqref{eq:heat-forward}. Let $\sigma,\sigma_1,\sigma_2\in L^\infty_+(\Omega)$ and
$v\in L^\infty(\Omega)$.
\begin{enumerate}
 \item If $F(\sigma_1)=F(\sigma_2)$, then $\Lambda^{\rm ND}_{\sigma_1}=\Lambda^{\rm ND}_{\sigma_2}$.
 \item If $dF_\sigma[v]=0$, then $d\Lambda^{\rm ND}_\sigma[v]=0$.
\end{enumerate}
\end{lemma}

\begin{proof}
We follow the heat-to-stationary continuation principle of
\cite[Section~5.1]{kklm2004}, using holomorphic dependence to
justify the linearized assertion.

Let $V=H^1(\Omega)\cap L^2_\diamond(\Omega)$, where $\diamond$ denotes zero volume mean. Complexify these spaces and let
$V^*$ be the antidual of $V$, with $L^2_\diamond(\Omega)$ as pivot space.
Fix $h\in L^2_\diamond(\partial\Omega)$.
For $\sigma_z=\sigma+zv$ on a sufficiently small complex disk, define
\[
 \mathcal A_z\colon V\to V^*,\qquad\langle\mathcal A_z y,\phi\rangle
 =\int_\Omega\sigma_z\nabla y\cdot\overline{\nabla\phi},
\]
and
\[
    \ell_h\in V^*,\qquad \ell_h(\phi)=\int_{\partial\Omega}
 h\,\overline{\restr{\phi}{\partial\Omega}}.
\]
By Poincar\'e's inequality, the forms defining $\mathcal A_z$
are uniformly coercive.

Let $w_z\in V$ be the volume-mean-zero
solution of the stationary Neumann problem
\[
 -\nabla\cdot(\sigma_z\nabla w_z)=0\text{ in }\Omega,\qquad
 \sigma_z\partial_\nu w_z=h\text{ on }\partial\Omega,\qquad
 \int_\Omega w_z=0,
\]
and let $u_z$ solve the heat equation with boundary flux $h$ and zero initial condition
\[
 \partial_tu_z-\nabla\cdot(\sigma_z\nabla u_z)=0\text{ in }\Omega\times(0,\infty),\qquad
 \sigma_z\partial_\nu u_z=h\text{ on }\partial\Omega\times(0,\infty),\qquad
 u_z(\cdot,0)=0\text{ in }\Omega.
\]
Since $h\in L^2_\diamond(\partial\Omega)$, the heat solution also
satisfies $\int_\Omega u_z(t)=0$, and so $u_z(t)\in V$, for every $t\ge0$.

Let $S_z(t)$ denote the semigroup on $V^*$ generated by
$-\mathcal A_z$, viewed as an operator with domain $V$. These solutions admit the representations
\[
 w_z=\mathcal A_z^{-1}\ell_h,
 \qquad
 u_z(t)=w_z-r_z(t),
 \qquad
 r_z(t)=\mathcal A_z^{-1}S_z(t)\ell_h.
\]
By \cite[Theorem~3.1(a)]{vogtVoigt2018}, the map
$z\mapsto S_z(\cdot)\ell_h$ is holomorphic with values in
$C([0,L];V^*)$ for every $L>0$.
Since $\mathcal A_z^{-1}:V^*\to V$ also depends holomorphically
on $z$, the representation above gives holomorphic dependence
of $u_z$ in $C([0,L];V)$.
The boundary trace is bounded from $V$ into $L^2(\partial\Omega)$,
so differentiation with respect to $z$ commutes with taking
the boundary trace.
Moreover $r_z$ is analytic in positive time and decays exponentially
in $V$, uniformly on a smaller parameter disk \cite{arendtMonniaux2016}.
Cauchy's formula gives the same decay for its $z$-derivative.
Thus $u_0$ and $\partial_z u_z|_{z=0}$ are analytic for $t>0$, and for $t\to\infty$,
\[
 u_0(t)\longrightarrow w_0,
 \qquad
 \left.\partial_z u_z(t)\right|_{z=0}
 \longrightarrow\left.\partial_z w_z\right|_{z=0}
 \quad\text{in }V.
\]

For the time-independent boundary flux $f_h(x,t)=h(x)$,
$F(\sigma)f_h$ is the boundary trace of the heat solution $u_0$,
while $dF_\sigma[v]f_h$ is the boundary trace of its coefficient
derivative $\partial_z u_z|_{z=0}$, both restricted to the
observation interval $(0,T)$.

Suppose first that $F(\sigma_1)=F(\sigma_2)$.
Applying the construction to both conductivities with the same
flux $h$, the corresponding boundary temperatures agree almost
everywhere on $(0,T)$.
Continuity and analyticity extend this equality to every $t>0$.
Their stationary limits therefore have equal boundary traces.
Subtracting the boundary means gives
$\Lambda_{\sigma_1}^{\rm ND}h=\Lambda_{\sigma_2}^{\rm ND}h$.

Next suppose that $dF_\sigma[v]=0$.
The boundary trace of $\partial_z u_z|_{z=0}$ vanishes almost
everywhere on $(0,T)$, and hence for every $t>0$ by analyticity.
Passing to its stationary limit gives
$\partial_z w_z|_{z=0}=0$ on $\partial\Omega$.
Since the stationary ND map is the boundary trace of $w_z$
after subtracting its boundary mean, this implies
$d\Lambda_\sigma^{\rm ND}[v]h=0$.
As $h\in L^2_\diamond(\partial\Omega)$ was arbitrary,
both operator implications follow.
\end{proof}

\begin{proof}[Proof of \cref{thm:heat-uniqueness,thm:heat-stability}]
We apply \cref{thm:dyn-uniqueness,thm:dyn-stability} with $X_1=X_2=L^2(\partial\Omega)$, so
that $H_1=H_2=L^2(\Sigma_T)$. Time invariance \eqref{eq:shift-commutation} was shown in
\cref{sec:heat-conduction}. Since $\sigma\mapsto F(\sigma)$ is analytic from
$L^\infty_+(\Omega)$ into $\calL(L^2(\Sigma_T))$ and $X$ embeds continuously in
$L^\infty(\Omega)$, the restriction $F|_\calM$ in \cref{thm:heat-stability} is $C^2$ in
operator norm. By \cref{lem:heat-stationary}, $F(\sigma_1)=F(\sigma_2)$ implies
$\Lambda^{\rm ND}_{\sigma_1}=\Lambda^{\rm ND}_{\sigma_2}$, so $F$ is injective on $\calM$ in
\cref{thm:heat-uniqueness} and on $K$ in \cref{thm:heat-stability}. By the second statement in
\cref{lem:heat-stationary}, $dF_\sigma[v]=0$ implies $d\Lambda^{\rm ND}_\sigma[v]=0$, so
$dF_\sigma$ is injective on $T_\sigma\calM$ for every $\sigma\in K$.
\end{proof}

\bibliographystyle{abbrvnat}
\bibliography{ref}

@article{aeyels1981generic,
  author       = {Aeyels, Dirk},
  title        = {Generic observability of differentiable systems},
  journal      = {SIAM Journal on Control and Optimization},
  volume       = {19},
  number       = {5},
  pages        = {595--603},
  year         = {1981},
  doi          = {10.1137/0319037},
}

@article{alberti2019calderon,
  author       = {Alberti, G. S. and Santacesaria, M.},
  title        = {{Calder{\'o}n}'s inverse problem with a finite number of measurements},
  journal      = {Forum of Mathematics, Sigma},
  volume       = {7},
  pages        = {e35},
  year         = {2019},
  doi          = {10.1017/fms.2019.31},
}

@article{alberti2022calderon,
  author       = {Alberti, Giovanni S. and Santacesaria, Matteo},
  title        = {{Calder{\'o}n}'s inverse problem with a finite number of measurements {II}: independent data},
  journal      = {Applicable Analysis},
  volume       = {101},
  number       = {10},
  pages        = {3636--3654},
  year         = {2022},
  doi          = {10.1080/00036811.2020.1745192},
}

@article{alberti2022infinite,
  author       = {Alberti, G. S. and Santacesaria, M.},
  title        = {Infinite-dimensional inverse problems with finite measurements},
  journal      = {Archive for Rational Mechanics and Analysis},
  volume       = {243},
  number       = {1},
  pages        = {1--31},
  year         = {2022},
  doi          = {10.1007/s00205-021-01718-4},
}

@article{alberti2022inverse,
  author       = {Alberti, G. S. and Arroyo, {\'A}. and Santacesaria, M.},
  title        = {Inverse problems on low-dimensional manifolds},
  journal      = {Nonlinearity},
  volume       = {36},
  number       = {1},
  pages        = {734--808},
  year         = {2023},
  doi          = {10.1088/1361-6544/aca73d},
}

@misc{alberti2026modelclass,
  author       = {Alberti, Giovanni S. and Poletti, Damiano and Sanna, Simone and Santacesaria, Matteo},
  title        = {Analytic inverse problems with finitely many random measurements},
  year         = {2026},
  note         = {arXiv:2608.14324},
  url          = {https://arxiv.org/abs/2608.14324},
}

@article{alessandrini1988stable,
  author       = {Alessandrini, Giovanni},
  title        = {Stable determination of conductivity by boundary measurements},
  journal      = {Applicable Analysis},
  volume       = {27},
  number       = {1--3},
  pages        = {153--172},
  year         = {1988},
  doi          = {10.1080/00036818808839730},
}

@article{alessandrini1990singular,
  author       = {Alessandrini, Giovanni},
  title        = {Singular solutions of elliptic equations and the determination of conductivity by boundary measurements},
  journal      = {Journal of Differential Equations},
  volume       = {84},
  number       = {2},
  pages        = {252--272},
  year         = {1990},
  doi          = {10.1016/0022-0396(90)90078-4},
}

@article{alessandrini2005lipschitz,
  author       = {Alessandrini, Giovanni and Vessella, Sergio},
  title        = {{Lipschitz} stability for the inverse conductivity problem},
  journal      = {Advances in Applied Mathematics},
  volume       = {35},
  number       = {2},
  pages        = {207--241},
  year         = {2005},
  doi          = {10.1016/j.aam.2004.12.002},
}

@article{alessandriniIsakov1996,
  author       = {Alessandrini, G. and Isakov, V.},
  title        = {Analyticity and uniqueness for the inverse conductivity problem},
  journal      = {Rendiconti dell'Istituto di Matematica dell'Universit{\`a} di Trieste},
  volume       = {28},
  pages        = {351--369},
  year         = {1996},
  url          = {https://www.openstarts.units.it/handle/10077/4429},
}

@article{alessandriniIsakovPowell1995,
  author       = {Alessandrini, G. and Isakov, V. and Powell, J.},
  title        = {Local uniqueness in the inverse conductivity problem with one measurement},
  journal      = {Transactions of the American Mathematical Society},
  volume       = {347},
  number       = {8},
  pages        = {3031--3041},
  year         = {1995},
  doi          = {10.1090/S0002-9947-1995-1303113-8},
}

@article{astala2006calderon,
  author       = {Astala, K. and P{\"a}iv{\"a}rinta, L.},
  title        = {{Calder{\'o}n}'s inverse conductivity problem in the plane},
  journal      = {Annals of Mathematics},
  volume       = {163},
  number       = {1},
  pages        = {265--299},
  year         = {2006},
  doi          = {10.4007/annals.2006.163.265},
}

@article{avdonin1995,
  author       = {Avdonin, S. and Seidman, T. I.},
  title        = {Identification of {$q(x)$} in {$u_t=\Delta u-qu$} from boundary observations},
  journal      = {SIAM Journal on Control and Optimization},
  volume       = {33},
  number       = {4},
  pages        = {1247--1255},
  year         = {1995},
  doi          = {10.1137/S0363012993249729},
}

@article{bacchelli2006lipschitz,
  author       = {Bacchelli, Valeria and Vessella, Sergio},
  title        = {{Lipschitz} stability for a stationary {2D} inverse problem with unknown polygonal boundary},
  journal      = {Inverse Problems},
  volume       = {22},
  number       = {5},
  pages        = {1627--1658},
  year         = {2006},
  doi          = {10.1088/0266-5611/22/5/007}
}

@article{baraniuk2009random,
  author       = {Baraniuk, Richard G. and Wakin, Michael B.},
  title        = {Random projections of smooth manifolds},
  journal      = {Foundations of Computational Mathematics},
  volume       = {9},
  number       = {1},
  pages        = {51--77},
  year         = {2009},
  doi          = {10.1007/s10208-007-9011-z},
}

@article{barceloFabesSeo1994,
  author       = {Barcel{\'o}, Bartolom{\'e} and Fabes, Eugene and Seo, Jin Keun},
  title        = {The inverse conductivity problem with one measurement: uniqueness for convex polyhedra},
  journal      = {Proceedings of the American Mathematical Society},
  volume       = {122},
  number       = {1},
  pages        = {183--189},
  year         = {1994},
  doi          = {10.1090/S0002-9939-1994-1195476-6},
}

@article{beretta2011lipschitz,
  author       = {Beretta, Elena and Francini, Elisa},
  title        = {{Lipschitz} stability for the electrical impedance tomography problem: the complex case},
  journal      = {Communications in Partial Differential Equations},
  volume       = {36},
  number       = {10},
  pages        = {1723--1749},
  year         = {2011},
  doi          = {10.1080/03605302.2011.552930},
}

@book{bogachev1998,
  author       = {Bogachev, V. I.},
  title        = {Gaussian Measures},
  series       = {Mathematical Surveys and Monographs},
  volume       = {62},
  publisher    = {American Mathematical Society},
  address      = {Providence, RI},
  year         = {1998},
}

@inproceedings{bora2017compressed,
  author       = {Bora, Ashish and Jalal, Ajil and Price, Eric and Dimakis, Alexandros G.},
  title        = {Compressed sensing using generative models},
  booktitle    = {Proceedings of the 34th International Conference on Machine Learning},
  series       = {Proceedings of Machine Learning Research},
  volume       = {70},
  pages        = {537--546},
  year         = {2017},
}

@article{borcea2002electrical,
  author       = {Borcea, Liliana},
  title        = {Electrical impedance tomography},
  journal      = {Inverse Problems},
  volume       = {18},
  number       = {6},
  pages        = {R99--R136},
  year         = {2002},
  doi          = {10.1088/0266-5611/18/6/201},
}

@article{
boulle2026zero,
author = {Nicolas Boullé  and Diana Halikias  and Samuel E. Otto  and Alex Townsend },
title = {A zero-one law for one-shot system identification},
journal = {Proceedings of the National Academy of Sciences},
volume = {123},
number = {47},
pages = {e2624491123},
year = {2026},
doi = {10.1073/pnas.2624491123},
URL = {https://www.pnas.org/doi/abs/10.1073/pnas.2624491123},
eprint = {https://www.pnas.org/doi/pdf/10.1073/pnas.2624491123}}

@article{boulle2026one,
  title={One-shot identification of analytic systems},
  author={Boull{\'e}, Nicolas and Halikias, Diana and Otto, Samuel E and Townsend, Alex},
  journal={arXiv preprint arXiv:2611.30470},
  year={2026}
}

@article{angella2026infinite,
  title={Infinite dimensional generative sensing},
  author={Angella, Paolo and Pastore, Vito Paolo and Santacesaria, Matteo},
  journal={arXiv preprint arXiv:2603.03196},
  year={2026}
}

@article{brown2001recovering,
  author       = {Brown, Russell M.},
  title        = {Recovering the conductivity at the boundary from the {Dirichlet} to {Neumann} map: a pointwise result},
  journal      = {Journal of Inverse and Ill-Posed Problems},
  volume       = {9},
  number       = {6},
  pages        = {567--574},
  year         = {2001},
  doi          = {10.1515/jiip.2001.9.6.567},
}

@article{bukhgeimKlibanov1981,
  author       = {Bukhgeim, A. L. and Klibanov, M. V.},
  title        = {Global uniqueness of a class of multidimensional inverse problems},
  journal      = {Soviet Mathematics Doklady},
  volume       = {24},
  pages        = {244--247},
  year         = {1981},
}

@incollection{calderon1980inverse,
  author       = {Calder{\'o}n, Alberto P.},
  title        = {On an inverse boundary value problem},
  booktitle    = {Seminar on Numerical Analysis and its Applications to Continuum Physics (Rio de Janeiro, 1980)},
  pages        = {65--73},
  publisher    = {Sociedade Brasileira de Matem{\'a}tica},
  address      = {Rio de Janeiro},
  year         = {1980},
  note         = {Reprinted in \emph{Comput. Appl. Math.} \textbf{25} (2006), no.~2--3, 133--138},
}

@article{caro2016global,
  author       = {Caro, P. and Rogers, K. M.},
  title        = {Global uniqueness for the {Calder{\'o}n} problem with {Lipschitz} conductivities},
  journal      = {Forum of Mathematics, Pi},
  volume       = {4},
  pages        = {e2},
  year         = {2016},
  doi          = {10.1017/fmp.2015.9},
}

@misc{carstea2026h,
  author       = {C{\^a}rstea, C{\u{a}}t{\u{a}}lin I.},
  title        = {H{\"o}lder stability from exact uniqueness for finite-dimensional analytic inverse problems},
  year         = {2026},
  note         = {arXiv:2605.06354},
  url          = {https://arxiv.org/abs/2605.06354},
}

@misc{chen2026determining,
  author       = {Chen, Lu and Jiang, Yan and Liu, Hongyu and Tao, Longyue},
  title        = {Determining {$W^{1,n}$} conductivities in {Calder{\'o}n}'s problem for $n\geq4$},
  year         = {2026},
  note         = {arXiv:2610.01529},
  url          = {https://arxiv.org/abs/2610.01529},
}

@article{chengYamamoto2002,
  author       = {Cheng, J. and Yamamoto, M.},
  title        = {Identification of convection term in a parabolic equation with a single measurement},
  journal      = {Nonlinear Analysis},
  volume       = {50},
  number       = {2},
  pages        = {163--171},
  year         = {2002},
  doi          = {10.1016/S0362-546X(01)00742-8},
}

@book{da2006introduction,
  author       = {Da Prato, Giuseppe},
  title        = {An Introduction to Infinite-Dimensional Analysis},
  series       = {Universitext},
  publisher    = {Springer},
  address      = {Berlin},
  year         = {2006},
  doi          = {10.1007/3-540-29021-4},
}

@article{diaoFeiLiuWang2025,
  author       = {Diao, Huaian and Fei, Xiaoxu and Liu, Hongyu and Wang, Li},
  title        = {Determining anomalies in a semilinear elliptic equation by a minimal number of measurements},
  journal      = {Inverse Problems},
  volume       = {41},
  number       = {5},
  year         = {2025},
  doi          = {10.1088/1361-6420/adc82a},
  pages        = {055004},
}

@article{dirksen2016dimensionality,
  author       = {Dirksen, Sjoerd},
  title        = {Dimensionality reduction with subgaussian matrices: a unified theory},
  journal      = {Foundations of Computational Mathematics},
  volume       = {16},
  number       = {5},
  pages        = {1367--1396},
  year         = {2016},
  doi          = {10.1007/s10208-015-9280-x},
}

@article{feizmohammadi2020semilinear,
  author       = {Feizmohammadi, Ali and Oksanen, Lauri},
  title        = {An inverse problem for a semi-linear elliptic equation in {Riemannian} geometries},
  journal      = {Journal of Differential Equations},
  volume       = {269},
  number       = {6},
  pages        = {4683--4719},
  year         = {2020},
  doi          = {10.1016/j.jde.2020.03.037},
}

@book{Foucart2013-od,
  author       = {Foucart, Simon and Rauhut, Holger},
  title        = {A Mathematical Introduction to Compressive Sensing},
  series       = {Applied and Numerical Harmonic Analysis},
  publisher    = {Birkh{\"a}user},
  address      = {New York},
  year         = {2013},
}

@article{friedmanIsakov1989,
  author       = {Friedman, Avner and Isakov, Victor},
  title        = {On the uniqueness in the inverse conductivity problem with one measurement},
  journal      = {Indiana University Mathematics Journal},
  volume       = {38},
  number       = {3},
  pages        = {563--579},
  year         = {1989},
}

@article{garciaZhang2016,
  author       = {Garc{\'i}a, Andoni and Zhang, Guo},
  title        = {Reconstruction from boundary measurements for less regular conductivities},
  journal      = {Inverse Problems},
  volume       = {32},
  number       = {11},
  pages        = {115015},
  year         = {2016},
  note         = {With an appendix by R. M. Brown, A. Garc{\'i}a and G. Zhang},
  doi          = {10.1088/0266-5611/32/11/115015},
}

@book{gilbarg2001elliptic,
  author       = {Gilbarg, David and Trudinger, Neil S.},
  title        = {Elliptic Partial Differential Equations of Second Order},
  series       = {Classics in Mathematics},
  publisher    = {Springer},
  address      = {Berlin},
  year         = {2001},
  note         = {Reprint of the 1998 edition},
  doi          = {10.1007/978-3-642-61798-0},
}

@book{grisvard1985,
  author       = {Grisvard, Pierre},
  title        = {Elliptic Problems in Nonsmooth Domains},
  series       = {Monographs and Studies in Mathematics},
  volume       = {24},
  publisher    = {Pitman},
  address      = {Boston, MA},
  year         = {1985},
}

@article{haberman2013uniqueness,
  author       = {Haberman, Boaz and Tataru, Daniel},
  title        = {Uniqueness in {Calder{\'o}n}'s problem with {Lipschitz} conductivities},
  journal      = {Duke Mathematical Journal},
  volume       = {162},
  number       = {3},
  pages        = {497--516},
  year         = {2013},
  doi          = {10.1215/00127094-2019591},
}

@article{haberman2015uniqueness,
  author       = {Haberman, Boaz},
  title        = {Uniqueness in {Calder{\'o}n}'s problem for conductivities with unbounded gradient},
  journal      = {Communications in Mathematical Physics},
  volume       = {340},
  number       = {2},
  pages        = {639--659},
  year         = {2015},
  doi          = {10.1007/s00220-015-2460-3},
}

@article{hanke2024lipschitz,
  author       = {Hanke, Martin},
  title        = {{Lipschitz} stability of an inverse conductivity problem with two {Cauchy} data pairs},
  journal      = {Inverse Problems},
  volume       = {40},
  number       = {10},
  pages        = {105015},
  year         = {2024},
  doi          = {10.1088/1361-6420/ad76d4},
}

@article{harrach2019uniqueness,
  author       = {Harrach, Bastian},
  title        = {Uniqueness and {Lipschitz} stability in electrical impedance tomography with finitely many electrodes},
  journal      = {Inverse Problems},
  volume       = {35},
  number       = {2},
  pages        = {024005},
  year         = {2019},
  doi          = {10.1088/1361-6420/aaf6fc},
}

@article{helin2020single,
  author       = {Helin, T. and Lassas, M. and Ylinen, L. and Zhang, Z.},
  title        = {Inverse problems for heat equation and space--time fractional diffusion equation with one measurement},
  journal      = {Journal of Differential Equations},
  volume       = {269},
  number       = {9},
  pages        = {7498--7528},
  year         = {2020},
  doi          = {10.1016/j.jde.2020.05.022},
}

@incollection{hellmuth2026data,
  author       = {Hellmuth, Kathrin and Jin, Ruhui and Li, Qin and Wright, Stephen J.},
  editor       = {Hauptmann, Andreas and Hinterm{\"u}ller, Michael and Jin, Bangti and Sch{\"o}nlieb, Carola-Bibiane},
  title        = {Data selection: at the interface of {PDE}-based inverse problem and randomized linear algebra},
  booktitle    = {Machine Learning Solutions for Inverse Problems: {Part B}},
  series       = {Handbook of Numerical Analysis},
  volume       = {27},
  publisher    = {Elsevier},
  address      = {Amsterdam},
  year         = {2026},
  doi          = {10.1016/bs.hna.2026.03.005},
}

@article{imanuvilovYamamoto1998,
  author       = {Imanuvilov, Oleg Yu. and Yamamoto, Masahiro},
  title        = {{Lipschitz} stability in inverse parabolic problems by the {Carleman} estimate},
  journal      = {Inverse Problems},
  volume       = {14},
  number       = {5},
  pages        = {1229--1245},
  year         = {1998},
  doi          = {10.1088/0266-5611/14/5/009}
}

@article{isakovNachman1995,
  author       = {Isakov, Victor and Nachman, Adrian I.},
  title        = {Global uniqueness for a two-dimensional semilinear elliptic inverse problem},
  journal      = {Transactions of the American Mathematical Society},
  volume       = {347},
  number       = {9},
  pages        = {3375--3390},
  year         = {1995},
  doi          = {10.1090/S0002-9947-1995-1311909-1},
}

@article{isakovSylvester1994,
  author       = {Isakov, Victor and Sylvester, John},
  title        = {Global uniqueness for a semilinear elliptic inverse problem},
  journal      = {Communications on Pure and Applied Mathematics},
  volume       = {47},
  number       = {10},
  pages        = {1403--1410},
  year         = {1994},
  doi          = {10.1002/cpa.3160471005},
}

@article{johanssonNurminenSalo2023,
  author       = {Johansson, David and Nurminen, Janne and Salo, Mikko},
  title        = {Inverse problems for semilinear elliptic {PDE} with a general nonlinearity $a(x,u)$},
  journal      = {Transactions of the London Mathematical Society},
  volume       = {13},
  number       = {1},
  pages        = {e70033},
  year         = {2026},
  doi          = {10.1112/tlm3.70033},
}

@article{kang1999inverse,
  author       = {Kang, Hyeonbae and Seo, Jin Keun},
  title        = {Inverse conductivity problem with one measurement: uniqueness of balls in {$\mathbb{R}^3$}},
  journal      = {SIAM Journal on Applied Mathematics},
  volume       = {59},
  number       = {5},
  pages        = {1533--1539},
  year         = {1999},
  doi          = {10.1137/S0036139997324595},
}

@article{kian2021single,
  author       = {Kian, Y. and Li, Z. and Liu, Y. and Yamamoto, M.},
  title        = {The uniqueness of inverse problems for a fractional equation with a single measurement},
  journal      = {Mathematische Annalen},
  volume       = {380},
  number       = {3--4},
  pages        = {1465--1495},
  year         = {2021},
  doi          = {10.1007/s00208-020-02027-z},
}

@article{kklm2004,
  author       = {Katchalov, Alexander and Kurylev, Yaroslav and Lassas, Matti and Mandache, Niculae},
  title        = {Equivalence of time-domain inverse problems and boundary spectral problems},
  journal      = {Inverse Problems},
  volume       = {20},
  number       = {2},
  pages        = {419--436},
  year         = {2004},
  doi          = {10.1088/0266-5611/20/2/007},
}

@article{klibanov1992,
  author       = {Klibanov, M. V.},
  title        = {Inverse problems and {Carleman} estimates},
  journal      = {Inverse Problems},
  volume       = {8},
  number       = {4},
  pages        = {575--596},
  year         = {1992},
  doi          = {10.1088/0266-5611/8/4/009},
}

@article{kohn1984determining,
  author       = {Kohn, Robert and Vogelius, Michael},
  title        = {Determining conductivity by boundary measurements},
  journal      = {Communications on Pure and Applied Mathematics},
  volume       = {37},
  number       = {3},
  pages        = {289--298},
  year         = {1984},
  doi          = {10.1002/cpa.3160370302},
}

@article{kravarisSeinfeld1986,
  author       = {Kravaris, C. and Seinfeld, J. H.},
  title        = {Identifiability of spatially-varying conductivity from point observation as an inverse {Sturm--Liouville} problem},
  journal      = {SIAM Journal on Control and Optimization},
  volume       = {24},
  number       = {3},
  pages        = {522--542},
  year         = {1986},
  doi          = {10.1137/0324030},
}

@article{lassas2021power,
  author       = {Lassas, Matti and Liimatainen, Tony and Lin, Yi-Hsuan and Salo, Mikko},
  title        = {Inverse problems for elliptic equations with power type nonlinearities},
  journal      = {Journal de Math{\'e}matiques Pures et Appliqu{\'e}es},
  volume       = {145},
  pages        = {44--82},
  year         = {2021},
  doi          = {10.1016/j.matpur.2020.11.006},
}

@book{lions1961,
  author       = {Lions, J.-L.},
  title        = {{\'E}quations diff{\'e}rentielles op{\'e}rationnelles et probl{\`e}mes aux limites},
  series       = {Grundlehren der mathematischen Wissenschaften},
  volume       = {111},
  publisher    = {Springer},
  address      = {Berlin, Heidelberg},
  year         = {1961},
  doi          = {10.1007/978-3-662-25839-2},
}

@book{ljung1999,
  author       = {Ljung, Lennart},
  title        = {System Identification: Theory for the User},
  edition      = {2nd},
  publisher    = {Prentice Hall},
  address      = {Upper Saddle River, NJ},
  year         = {1999},
}

@article{mandache2001exponential,
  author       = {Mandache, Niculae},
  title        = {Exponential instability in an inverse problem for the {Schr{\"o}dinger} equation},
  journal      = {Inverse Problems},
  volume       = {17},
  number       = {5},
  pages        = {1435--1444},
  year         = {2001},
  doi          = {10.1088/0266-5611/17/5/313},
}

@book{mattila1995geometry,
  author       = {Mattila, Pertti},
  title        = {Geometry of Sets and Measures in {Euclidean} Spaces: Fractals and Rectifiability},
  series       = {Cambridge Studies in Advanced Mathematics},
  volume       = {44},
  publisher    = {Cambridge University Press},
  address      = {Cambridge},
  year         = {1995},
}

@book{mclean2000,
  author       = {McLean, William},
  title        = {Strongly Elliptic Systems and Boundary Integral Equations},
  publisher    = {Cambridge University Press},
  address      = {Cambridge},
  year         = {2000},
}

@inproceedings{montufar2014number,
  author       = {Mont{\'u}far, Guido and Pascanu, Razvan and Cho, Kyunghyun and Bengio, Yoshua},
  title        = {On the number of linear regions of deep neural networks},
  booktitle    = {Advances in Neural Information Processing Systems},
  volume       = {27},
  pages        = {2924--2932},
  year         = {2014},
}

@article{nachman1988reconstructions,
  author       = {Nachman, Adrian I.},
  title        = {Reconstructions from boundary measurements},
  journal      = {Annals of Mathematics},
  volume       = {128},
  number       = {3},
  pages        = {531--576},
  year         = {1988},
  doi          = {10.2307/1971435},
}

@article{nachman1996global,
  author       = {Nachman, Adrian I.},
  title        = {Global uniqueness for a two-dimensional inverse boundary value problem},
  journal      = {Annals of Mathematics},
  volume       = {143},
  number       = {1},
  pages        = {71--96},
  year         = {1996},
  doi          = {10.2307/2118653},
}

@article{nachmanSylvesterUhlmann1988,
  author       = {Nachman, Adrian and Sylvester, John and Uhlmann, Gunther},
  title        = {An $n$-dimensional {B}org--{L}evinson theorem},
  journal      = {Communications in Mathematical Physics},
  volume       = {115},
  number       = {4},
  pages        = {595--605},
  year         = {1988},
  doi          = {10.1007/BF01224129},
}

@article{nurminen2023unbounded,
  author       = {Nurminen, Janne},
  title        = {Determining an unbounded potential for an elliptic equation with a power type nonlinearity},
  journal      = {Journal of Mathematical Analysis and Applications},
  volume       = {523},
  number       = {1},
  pages        = {126962},
  year         = {2023},
  doi          = {10.1016/j.jmaa.2022.126962},
}

@misc{OAI:Nonuniqueness-for-Bounded-Measurable-Scalar-Conductivities-in-Three-Dimensions-September-23-2026,
  author       = {{OpenAI}},
  title        = {Nonuniqueness for bounded measurable scalar conductivities in three dimensions},
  howpublished = {OpenAI Math Release preprint},
  year         = {2026},
  url          = {https://github.com/openai/math/blob/main/preprints/Nonuniqueness-for-Bounded-Measurable-Scalar-Conductivities-in-Three-Dimensions-September-23-2026/paper.pdf},
}

@article{pierce1979,
  author       = {Pierce, A.},
  title        = {Unique identification of eigenvalues and coefficients in a parabolic problem},
  journal      = {SIAM Journal on Control and Optimization},
  volume       = {17},
  number       = {4},
  pages        = {494--499},
  year         = {1979},
  doi          = {10.1137/0317035},
}

@article{ramm2001inverse,
  author       = {Ramm, A. G.},
  title        = {An inverse problem for the heat equation},
  journal      = {Journal of Mathematical Analysis and Applications},
  volume       = {264},
  number       = {2},
  pages        = {691--697},
  year         = {2001},
  doi          = {10.1006/jmaa.2001.7781}
}

@article{rondi2006remark,
  author       = {Rondi, Luca},
  title        = {A remark on a paper by {Alessandrini} and {Vessella}},
  journal      = {Advances in Applied Mathematics},
  volume       = {36},
  number       = {1},
  pages        = {67--69},
  year         = {2006},
  doi          = {10.1016/j.aam.2004.12.003},
}

@misc{salo2008calderon,
  author       = {Salo, Mikko},
  title        = {{Calder{\'o}n} problem},
  howpublished = {Lecture notes, University of Helsinki},
  year         = {2008},
  url          = {https://users.jyu.fi/~salomi/lecturenotes/calderon_lectures.pdf},
}

@article{saloTzou2023,
  author       = {Salo, Mikko and Tzou, Leo},
  title        = {Inverse problems for semilinear elliptic {PDE} with measurements at a single point},
  journal      = {Proceedings of the American Mathematical Society},
  volume       = {151},
  number       = {5},
  pages        = {2023--2030},
  year         = {2023},
  doi          = {10.1090/proc/16255},
}

@article{sauer1991embedology,
  author       = {Sauer, Tim and Yorke, James A. and Casdagli, Martin},
  title        = {Embedology},
  journal      = {Journal of Statistical Physics},
  volume       = {65},
  number       = {3--4},
  pages        = {579--616},
  year         = {1991},
  doi          = {10.1007/BF01053745},
}

@article{seo1995uniqueness,
  author       = {Seo, Jin Keun},
  title        = {On the uniqueness in the inverse conductivity problem},
  journal      = {Journal of Fourier Analysis and Applications},
  volume       = {2},
  number       = {3},
  pages        = {227--235},
  year         = {1995},
  doi          = {10.1007/s00041-001-4030-7},
}

@article{sontag2002experiments,
  author       = {Sontag, E. D.},
  title        = {For differential equations with {$r$} parameters, {$2r+1$} experiments are enough for identification},
  journal      = {Journal of Nonlinear Science},
  volume       = {12},
  number       = {6},
  pages        = {553--583},
  year         = {2002},
  doi          = {10.1007/s00332-002-0506-0},
}

@article{sussmann1979single,
  author       = {Sussmann, H{\'e}ctor J.},
  title        = {Single-input observability of continuous-time systems},
  journal      = {Mathematical Systems Theory},
  volume       = {12},
  pages        = {371--393},
  year         = {1979},
  doi          = {10.1007/BF01776584},
}

@article{sylvester1987global,
  author       = {Sylvester, J. and Uhlmann, G.},
  title        = {A global uniqueness theorem for an inverse boundary value problem},
  journal      = {Annals of Mathematics},
  volume       = {125},
  number       = {1},
  pages        = {153--169},
  year         = {1987},
  doi          = {10.2307/1971291},
}

@article{sylvester1988inverse,
  author       = {Sylvester, John and Uhlmann, Gunther},
  title        = {Inverse boundary value problems at the boundary---continuous dependence},
  journal      = {Communications on Pure and Applied Mathematics},
  volume       = {41},
  number       = {2},
  pages        = {197--219},
  year         = {1988},
  doi          = {10.1002/cpa.3160410205},
}

@article{whitney1936,
  author       = {Whitney, Hassler},
  title        = {Differentiable manifolds},
  journal      = {Annals of Mathematics},
  volume       = {37},
  number       = {3},
  pages        = {645--680},
  year         = {1936},
  doi          = {10.2307/1968482},
}

@article{harrachPohjolaSalo2019,
  author       = {Harrach, Bastian and Pohjola, Valter and Salo, Mikko},
  title        = {Monotonicity and local uniqueness for the {Helmholtz} equation},
  journal      = {Analysis \& PDE},
  volume       = {12},
  number       = {7},
  pages        = {1741--1771},
  year         = {2019},
  doi          = {10.2140/apde.2019.12.1741},
}

@article{somersaloCheneyIsaacson1992,
  author       = {Somersalo, Erkki and Cheney, Margaret and Isaacson, David},
  title        = {Existence and uniqueness for electrode models for electric current computed tomography},
  journal      = {SIAM Journal on Applied Mathematics},
  volume       = {52},
  number       = {4},
  pages        = {1023--1040},
  year         = {1992},
  doi          = {10.1137/0152060},
}

@article{garde2022series,
  author       = {Garde, Henrik and Hyv{\"o}nen, Nuutti},
  title        = {Series reversion in {Calder{\'o}n}'s problem},
  journal      = {Mathematics of Computation},
  volume       = {91},
  year         = {2022},
  doi          = {10.1090/mcom/3729},
}

@article{ramm1993propertyc,
  author  = {Ramm, A. G.},
  title   = {Property {C} with Constraints and Inverse Spectral Problems with Incomplete Data},
  journal = {Journal of Mathematical Analysis and Applications},
  volume  = {180},
  number  = {1},
  pages   = {239--244},
  year    = {1993},
  doi     = {10.1006/jmaa.1993.1399},
}

@incollection{ramm1997multidimensional,
  author    = {Ramm, A. G.},
  title     = {Multidimensional Inverse Scattering with Fixed-Energy Data},
  booktitle = {Inverse and Algebraic Quantum Scattering Theory},
  series    = {Lecture Notes in Physics},
  volume    = {488},
  pages     = {373--384},
  publisher = {Springer},
  year      = {1997},
  doi       = {10.1007/BFb0104948},
  url       = {https://math.k-state.edu/~ramm/papers/365j.pdf},
}

@article{johanssonNurminenSalo2026low,
  author  = {Johansson, David and Nurminen, Janne and Salo, Mikko},
  title   = {Inverse problems for semilinear elliptic equations with low regularity},
  journal = {Mathematica Scandinavica},
  volume  = {132},
  number  = {1},
  pages   = {49--71},
  year    = {2026},
  doi     = {10.2140/mscand.2026.132.49},
  eprint  = {2505.05278},
  archivePrefix = {arXiv},
  primaryClass = {math.AP},
}

@article{vogtVoigt2018,
  author  = {Vogt, Hendrik and Voigt, J{\"u}rgen},
  title   = {Holomorphic families of forms, operators and {$C_0$}-semigroups},
  journal = {Monatshefte f{\"u}r Mathematik},
  volume  = {187},
  number  = {2},
  pages   = {375--380},
  year    = {2018},
  doi     = {10.1007/s00605-017-1132-0},
}

@article{arendtMonniaux2016,
  author  = {Arendt, Wolfgang and Monniaux, Sylvie},
  title   = {Maximal regularity for non-autonomous {Robin}
             boundary conditions},
  journal = {Mathematische Nachrichten},
  volume  = {289},
  number  = {11--12},
  pages   = {1325--1340},
  year    = {2016},
  doi     = {10.1002/mana.201400319}
}

@BOOK{Isakov2017-bh,
  title     = "Inverse problems for partial differential equations",
  author    = "Isakov, Victor",
  publisher = "Springer International Publishing",
  series    = "Applied Mathematical Sciences",
  edition   =  3,
  month     =  mar,
  year      =  2017,
  address   = "Cham, Switzerland",
  language  = "en"
}

@INCOLLECTION{Kirsch2021-dj,
  title     = "Regularization by Discretization",
  booktitle = "An Introduction to the Mathematical Theory of Inverse Problems",
  author    = "Kirsch, Andreas",
  publisher = "Springer International Publishing",
  pages     = "63--118",
  series    = "Applied Mathematical Sciences",
  year      =  2021,
  address   = "Cham"
}

@misc{harrach2026piecewise,
  author        = {Harrach, Bastian},
  title         = {Identifying piecewise polynomial conductivities with a single boundary measurement},
  year          = {2026},
  eprint        = {2612.09272},
  archivePrefix = {arXiv},
  primaryClass  = {math.AP},
  doi           = {10.48550/arXiv.2612.09272}
}

\appendix
\section{Finite-dimensional sampling}\label[appendix]{sec:fin-dim-sampling}

In this appendix we prove that the conclusions of \cref{thm:stability} remain valid
when only finitely many components of the inputs are prescribed and only finitely many
components of the responses are measured, as announced at the end of \cref{sec:framework}.

\subsection{The abstract result}

We first introduce the finite-dimensional
spaces, then we prove an abstract result, \cref{thm:devices}, and finally we
apply it to the inverse problems considered throughout the paper. We recall that $H_1,H_2$ are separable real Hilbert spaces. For $j=1,2$, let $P_N^j\in\calL(H_j)$, $N\in\NN$, be
finite-rank operators converging strongly to the identity, that is, 
\[
   P_N^jh\to h,\quad h\in H_j.
\]
Consider the finite-dimensional spaces 
\[
    H_{j,N}=P_N^jH_j
\] 
endowed with the inner product of $H_j$ and with the Lebesgue measure defined through any basis; absolute continuity does not depend on the basis. The inputs are taken in $H_{1,N}$, the responses are observed through $P_N^2$, and the test functions are taken in $H_{2,N}$.

\Cref{thm:stability} requires the rank bounds \eqref{eq:rank-stability-1} and
\eqref{eq:rank-stability-2} only at collisions. The next
theorem requires them for every pair of unknowns and every tangent direction, but only at a
fixed reference input $f_*$. The collisions of the truncated responses cannot be located in
advance, so we need ranks that hold everywhere near $f_*$. Then the Lipschitz bounds of
\cref{thm:stability}, and hence uniqueness on $K$, hold for inputs in $H_{1,N}$ near $f_*$,
responses observed through $P_N^2$ and test functions in $H_{2,N}$, for $N$ large.

\begin{theorem}[Finite-dimensional sampling]\label[theorem]{thm:devices}
Let $H_1,H_2$ be separable real Hilbert spaces, $\calV\subset H_1$ nonempty and open, $X$ a real Banach space, $\calM\subset X$ an embedded second-countable $C^2$ manifold
of dimension $d$, $K\subset\calM$ compact and $R\colon\calM\times\calV\to H_2$ jointly $C^2$.
Fix $f_*\in\calV$ and put $F_*(a)=D_fR(a,f_*)$. Let $r\ge1$ be an integer such that, for
every $a_1,a_2\in K$, $a_1\ne a_2$, we have
\begin{equation}\label{eq:device-rank-1}
 \rank\bigl(F_*(a_1)-F_*(a_2)\bigr)\ge r,
\end{equation}
and, for every $a\in K$, $0\ne v\in T_a\calM$, we have
\begin{equation}\label{eq:device-rank-2}
 \rank\bigl(dF_{*,a}[v]\bigr)\ge r.
\end{equation}
For $j=1,2$, let $P_N^j$ be finite-rank operators on $H_j$ converging strongly to the
identity, and $H_{j,N}=P_N^jH_j$. Then there are $\delta>0$ with
$B_{H_1}(f_*,\delta)\subset\calV$ and $N_0\in\NN$ such that, for $N\ge N_0$, the set
$\calV_N=H_{1,N}\cap B_{H_1}(f_*,\delta)$ is nonempty. Let $N\ge N_0$, let $m$ be a positive
integer with $mr>2d$, and draw $(f_1,\dots,f_m)$ from a law on $\calV_N^m$ that is absolutely
continuous with respect to the Lebesgue measure.
\begin{enumerate}
\item\label{it:dev-full} Almost surely, there is $C_{1,N}>0$ such that, for every $a_1,a_2\in K$,
\[
 \norm{a_1-a_2}_X\le C_{1,N}\Bigl(\sum_{i=1}^m\norm{P_N^2(R(a_1,f_i)-R(a_2,f_i))}_{H_2}^2\Bigr)^{1/2} .
\]
\item\label{it:dev-scalar} Let $k$ be a positive integer with $mk>2d$, and draw
$g_{i,j}\in H_{2,N}$, for $i=1,\dots,m$ and $j=1,\dots,k$, so that the law of
$\bigl(f_1,\dots,f_m,(g_{i,j})_{i\le m,\,j\le k}\bigr)$ on $\calV_N^m\times H_{2,N}^{mk}$ is
absolutely continuous with respect to the Lebesgue measure. Then almost surely, there is
$C_{2,N}>0$ such that, for every $a_1,a_2\in K$,
\[
 \norm{a_1-a_2}_X\le C_{2,N}\Bigl(\sum_{i=1}^m\sum_{j=1}^k\bigl|\langle P_N^2(R(a_1,f_i)-R(a_2,f_i)),g_{i,j}\rangle_{H_2}\bigr|^2\Bigr)^{1/2} .
\]
\end{enumerate}
\end{theorem}

We split the proof of \cref{thm:devices} into two lemmas. The first one concerns operators
only: a rank bound on a compact family of operators survives truncation and small
perturbations. The second one collects what we need about the normalized secants and unit
tangents of the linearized response: at $f_*$ they form a compact family of operators of
rank at least $r$, and at nearby inputs they stay close to this family. The proof of
\cref{thm:devices} then combines the two lemmas with \cref{thm:stability}.

\begin{lemma}\label[lemma]{lem:rank-truncation}
Let $H_1,H_2$ be separable real Hilbert spaces, and let $P_N^j$ and $H_{j,N}$, $j=1,2$, be as
in the statement of \cref{thm:devices}. For $S\in\calL(H_1,H_2)$ and $N\in\NN$, put
\begin{equation}\label{eq:restricted-device-operator}
 S_N=\restr{P_N^2S}{H_{1,N}}\colon H_{1,N}\to H_{2,N}.
\end{equation}
Let $r\ge1$ be an integer and let $\mathcal C\subset\calL(H_1,H_2)$ be compact, with
$\rank S\ge r$ for every $S\in\mathcal C$. Then there are $\varepsilon>0$ and $N_0\in\NN$
such that
\begin{equation}\label{eq:uniform-truncated-rank}
 \rank S_N\ge r,\qquad S\in\calL(H_1,H_2),\ \dist(S,\mathcal C)<\varepsilon,\ N\ge N_0 .
\end{equation}
\end{lemma}

\begin{proof}
This is the finite-rank analogue of the compactness argument in
\cite{alberti2022infinite,alberti2022inverse}.
If the assertion failed, there would be $N_\nu\to\infty$ and
$S_\nu$ with $\dist(S_\nu,\mathcal C)\to0$ but
$\rank(S_\nu)_{N_\nu}<r$. By compactness, after passage to a
subsequence $S_\nu\to T\in\mathcal C$ in operator norm.
Choose $x_1,\ldots,x_r$ so that $Tx_1,\ldots,Tx_r$ are independent,
and put $y_\alpha=Tx_\alpha$. Strong convergence and uniform
boundedness of $P_N^j$ give
\[
 P_{N_\nu}^2S_\nu P_{N_\nu}^1x_\beta\longrightarrow Tx_\beta.
\]
Consequently
\[
 0=\det[\langle P_{N_\nu}^2S_\nu P_{N_\nu}^1x_\beta,
                    y_\alpha\rangle]_{\alpha,\beta=1}^r
 \longrightarrow
 \det[\langle Tx_\beta,Tx_\alpha\rangle]_{\alpha,\beta=1}^r>0,
\]
a contradiction.
\end{proof}

\begin{lemma}\label[lemma]{lem:nearby-inputs}
Under the assumptions of \cref{thm:devices}, assume that $K$ has at least two points, and
write
\[
 F_f(a)=D_fR(a,f)\in\calL(H_1,H_2),\qquad(a,f)\in\calM\times\calV,
\]
so that $F_*=F_{f_*}$. For $f\in\calV$, let $\calS_K(F_f)$ and $\calT_K(F_f)$ be the sets
defined in \eqref{eq:secants-tangents} for $F_f\colon\calM\to\calL(H_1,H_2)$, and put
\[
 \mathcal C=\overline{\calS_K(F_*)}\cup\calT_K(F_*).
\]
Then $\mathcal C$ is compact and nonempty, $\rank S\ge r$ for every $S\in\mathcal C$, and
\begin{equation}\label{eq:nearby-inputs}
 \sup\bigl\{\dist(S,\mathcal C)\colon S\in\calS_K(F_f)\cup\calT_K(F_f)\bigr\}
 \longrightarrow0\qquad\text{as }f\to f_* .
\end{equation}
\end{lemma}

\begin{proof}
Joint $C^2$ regularity of $R$ makes $(a,f)\mapsto F_f(a)$ jointly
$C^1$ in operator norm. Compactness of $\mathcal C$ and the rank
bound follow from \cref{lem:secants} and
\eqref{eq:device-rank-1}--\eqref{eq:device-rank-2}.

Let $f_\nu\to f_*$ and choose
$S_\nu\in\calS_K(F_{f_\nu})\cup\calT_K(F_{f_\nu})$.
Passing to a subsequence, consider tangents or secants separately.
For tangents, compactness of the unit tangent bundle over $K$ and
continuity of $dF_f$ give a limit in $\calT_K(F_*)$.
For secants, pass to limits of both endpoints in $K$.
Distinct limiting endpoints give a limit in $\calS_K(F_*)$.
If both endpoints converge to $a=\varphi(t)$, use a convex chart,
write them as $\varphi(t_\nu),\varphi(u_\nu)$, and pass to a
subsequence for which
$(t_\nu-u_\nu)/|t_\nu-u_\nu|\to\omega\in\mathbb S^{d-1}$.
The fundamental theorem of calculus and joint continuity of
$d(F_f\circ\varphi)$ give
\[
 S_\nu\longrightarrow
 dF_{*,a}\left[\frac{d\varphi_t[\omega]}
                       {\norm{d\varphi_t[\omega]}_X}\right]
 \in\calT_K(F_*),
\]
exactly as in the proof of \cite[Lemma~5.2]{alberti2026modelclass}.
Thus every such sequence has a subsequence converging to $\mathcal C$,
which proves \eqref{eq:nearby-inputs} by contradiction.
\end{proof}

\begin{proof}[Proof of \cref{thm:devices}]
If $K$ has at most one point, the estimates are immediate, and strong
convergence gives nonempty $\calV_N$ for large $N$.
Otherwise, \cref{lem:nearby-inputs,lem:rank-truncation} give
$\delta>0$ and $N_0$ such that $B(f_*,\delta)\subset\calV$ and
the truncation of every member of
$\calS_K(F_f)\cup\calT_K(F_f)$ has rank at least $r$ whenever
$\norm{f-f_*}<\delta$ and $N\ge N_0$.
Increase $N_0$ so that $P_N^1f_*\in B(f_*,\delta)$; then
$\calV_N=H_{1,N}\cap B(f_*,\delta)$ is nonempty and relatively open.

The $C^2$ response $R_N(a,f)=P_N^2R(a,f)$ on
$\calM\times\calV_N$ satisfies
\[
 D_fR_N(a,f)=(F_f(a))_N,\qquad
 D_f(D_aR_N(a,f)[v])=(dF_{f,a}[v])_N.
\]
Multiplying normalized secants and tangents by their nonzero normalizing factors gives both
rank conditions of \cref{thm:stability}, with $r_s=r_t=r$. We apply that theorem to $R_N$ on
$\mathcal M\times\mathcal V_N$, with $H_{1,N},H_{2,N}$ in place of $H_1,H_2$ and with
nondegenerate Gaussian measures $\gamma_1,\gamma_2$ on these spaces. Its exceptional set is
contained in a Borel set that is null for
$\gamma_1(\cdot\mid\mathcal V_N)^{\otimes m}\otimes\gamma_2^{\otimes mk}$. Since $H_{1,N}$ and
$H_{2,N}$ are finite dimensional, this product measure has a positive density with respect to
the Lebesgue measure on $\mathcal V_N^m\times H_{2,N}^{mk}$. Hence the Borel set is Lebesgue
null, and every absolutely continuous law of the inputs and test functions, independent or not,
gives it probability zero. This gives both conclusions.
\end{proof}
\subsection{Applications}

We now apply \cref{thm:devices} to the three inverse problems of the paper. In all of them, the
relevant operators have infinite rank at every input, so \eqref{eq:device-rank-1} and
\eqref{eq:device-rank-2} hold for every $r$, and a single input suffices.

\emph{The Calder\'on problem.} We use the notation of \cref{sec:calderon}. The map
$f\mapsto\Lambda^{\rm ND}_\sigma f$ is linear, so no reference current is needed: we apply
\cref{thm:devices} with $f_*=0$, and since the data scale with the current, the current may be
drawn from any absolutely continuous law on the whole space $H_{1,N}$. This works because the
differences $\Lambda^{\rm ND}_{\sigma_1}-\Lambda^{\rm ND}_{\sigma_2}$ and the derivatives
$d\Lambda^{\rm ND}_\sigma[v]$ have infinite rank
(\cref{prop:conductivity-rank}), so a rank bound $2d+1$ survives
truncation for $N$ large.

\begin{theorem}[Finite-dimensional sampling for the Calder\'on problem]\label[theorem]{thm:calderon-finite}
Let $\Omega\subset\RR^n$, $n\ge3$, be a bounded domain with $C^{1,1}$ boundary, let
$\calM\subset L^\infty_+(\Omega)\cap W^{2,\infty}(\Omega)$ be an embedded second-countable
$C^2$ manifold of dimension $d$ in $W^{2,\infty}(\Omega)$ and $K\subset\calM$ compact. For
$j=1,2$, let $P_N^j$ be finite-rank operators on $L^2_\diamond(\partial\Omega)$ converging
strongly to the identity, and $H_{j,N}=P_N^jL^2_\diamond(\partial\Omega)$. Then there is
$N_0\in\NN$ such that, for $N\ge N_0$, the following holds. Draw $f$ from a law on $H_{1,N}$
that is absolutely continuous with respect to the Lebesgue measure.
\begin{enumerate}
\item\label{it:calfin-full} Almost surely, there is $C_{1,N}>0$ such that, for every
$\sigma_1,\sigma_2\in K$,
\[
 \norm{\sigma_1-\sigma_2}_{W^{2,\infty}(\Omega)}\le C_{1,N}\norm{P_N^2(\Lambda^{\rm ND}_{\sigma_1}-\Lambda^{\rm ND}_{\sigma_2})f}_{L^2(\partial\Omega)} .
\]
\item\label{it:calfin-scalar} Let $k$ be a positive integer with $k>2d$, and draw
$g_1,\dots,g_k\in H_{2,N}$ so that the law of $(f,g_1,\dots,g_k)$ on
$H_{1,N}\times H_{2,N}^k$ is absolutely continuous with respect to the Lebesgue measure. Then
almost surely, there is $C_{2,N}>0$ such that, for every $\sigma_1,\sigma_2\in K$,
\[
 \norm{\sigma_1-\sigma_2}_{W^{2,\infty}(\Omega)}\le C_{2,N}\Bigl(\sum_{j=1}^k\bigl|\langle P_N^2(\Lambda^{\rm ND}_{\sigma_1}-\Lambda^{\rm ND}_{\sigma_2})f,g_j\rangle_{L^2(\partial\Omega)}\bigr|^2\Bigr)^{1/2} .
\]
\end{enumerate}
\end{theorem}

\begin{proof}[Proof of \cref{thm:calderon-finite}]
Put $R(\sigma,f)=\Lambda^{\rm ND}_\sigma f$ for $\sigma\in\calM$ and
$f\in L^2_\diamond(\partial\Omega)$. As in the proof of \cref{thm:calderon-stability},
$\sigma\mapsto\Lambda^{\rm ND}_\sigma$ is $C^2$ on $\calM$ in operator norm, so $R$ is jointly
$C^2$. Since $R$ is linear in $f$, $D_fR(\sigma,f)=\Lambda^{\rm ND}_\sigma$ for every $f$.
Hence \cref{prop:conductivity-rank} show that
\eqref{eq:device-rank-1} and \eqref{eq:device-rank-2} hold with $r=2d+1$. \Cref{thm:devices},
applied with $H_1=H_2=\calV=L^2_\diamond(\partial\Omega)$, $X=W^{2,\infty}(\Omega)$, $f_*=0$
and $m=1$, gives
$\delta>0$ and $N_0\in\NN$ such that, for $N\ge N_0$, \ref{it:calfin-full} and
\ref{it:calfin-scalar} hold for inputs drawn from absolutely continuous laws on
$\calV_N=H_{1,N}\cap B_{H_1}(0,\delta)$.

It remains to remove the restriction $\norm{f}_{H_1}<\delta$. Fix $N\ge N_0$. In
\ref{it:calfin-full}, let $\mathcal E_N\subset H_{1,N}$ be the set of inputs $f$ for which the
conclusion fails, and put $L_tf=tf$. In \ref{it:calfin-scalar}, let
$\mathcal E_N\subset H_{1,N}\times H_{2,N}^k$ be the set of $(f,g_1,\dots,g_k)$ for which the
conclusion fails, and put $L_t(f,g_1,\dots,g_k)=(tf,g_1,\dots,g_k)$. Replacing $f$ by $tf$, with $t\ne0$, multiplies the right-hand side of the inequality in
\ref{it:calfin-full}, respectively \ref{it:calfin-scalar}, by $\abs t$. Hence $\mathcal E_N$ is
invariant under the linear maps $L_t$, $t\ne0$. The standard Gaussian law conditioned on
$\calV_N$, respectively on $\calV_N\times H_{2,N}^k$, has a positive density there, so the
elements of $\mathcal E_N$ with input in $\calV_N$ form a subset of a Lebesgue null set
$\mathcal Z$. If an element of $\mathcal E_N$ has input $f$ and $j>\norm{f}_{H_1}/\delta$, its
image under $L_{1/j}$ belongs to $\mathcal E_N$ and has input in $\calV_N$. Hence
\[
    \mathcal E_N\subset\bigcup_{j\ge1}L_j(\mathcal Z),
\]
which is Lebesgue null, and every
absolutely continuous law assigns probability zero to it.
\end{proof}

\emph{The Calder\'on-type problem for semilinear equations.} We use the notation of
\cref{sec:semilinear}. The
forward map is nonlinear in $f$, so we fix a reference input $f_*\in\calV$ and draw the
inputs near $f_*$. This works because the rank conditions at $f_*$ follow from
\cref{prop:sl-rank}, which gives infinite rank at every input.

\begin{theorem}[Finite-dimensional sampling for the semilinear equation]\label[theorem]{thm:sl-finite}
Let $\Omega\subset\RR^n$, $n\ge3$, be a bounded domain with $C^\infty$ boundary. Let $\alpha>(n+3)/2$, $M>0$, $A_M$ as in \eqref{eq:AM} and $\calV$ as in \eqref{eq:calV}. Let $\calM\subset A_M$ be an embedded second-countable $C^2$ manifold of dimension $d$
in $L^\infty(\Omega)$, let $K\subset\calM$ be compact and let $f_*\in\calV$. Let $P_N^1,P_N^2$ be finite-rank operators on $H^\alpha(\partial\Omega), L^2(\partial\Omega)$ respectively converging strongly to the identity, and
$H_{1,N}=P_N^1H^\alpha(\partial\Omega)$, $H_{2,N}=P_N^2L^2(\partial\Omega)$. Then there are $\eta>0$ and $N_0\in\NN$ such that, for $N\ge N_0$, the set
\[
    \calV_N=\{f\in H_{1,N}:\norm{f-f_*}_{H^\alpha(\partial\Omega)}<\eta\}
\]
is nonempty and contained in $\calV$. Let $N\ge N_0$ and draw $f$ from a law on $\calV_N$ that
is absolutely continuous with respect to the Lebesgue measure.
\begin{enumerate}
\item\label{it:slfin-full} Almost surely, there is $C_{1,N}>0$ such that, for every
$q_1,q_2\in K$,
\[
 \norm{q_1-q_2}_{L^\infty(\Omega)}\le C_{1,N}\norm{P_N^2(\Lambda^{\rm NL}_{q_1}f-\Lambda^{\rm NL}_{q_2}f)}_{L^2(\partial\Omega)} .
\]
\item\label{it:slfin-scalar} Let $k$ be a positive integer with $k>2d$, and draw
$g_1,\dots,g_k\in H_{2,N}$ so that the law of $(f,g_1,\dots,g_k)$ on
$\calV_N\times H_{2,N}^k$ is absolutely continuous with respect to the Lebesgue measure.
Then almost surely, there is $C_{2,N}>0$ such that, for every $q_1,q_2\in K$,
\[
 \norm{q_1-q_2}_{L^\infty(\Omega)}\le C_{2,N}\Bigl(\sum_{j=1}^k\bigl|\langle P_N^2(\Lambda^{\rm NL}_{q_1}f-\Lambda^{\rm NL}_{q_2}f),g_j\rangle_{L^2(\partial\Omega)}\bigr|^2\Bigr)^{1/2} .
\]
\end{enumerate}
\end{theorem}

\begin{proof}[Proof of \cref{thm:sl-finite}]
Consider the forward map $R$ in \eqref{eq:forward-sl}, restricted to $\calM\times\calV$. By
\cref{prop:sl-technical}, $R$ is $C^\infty$ on $A_M\times\calV$, hence jointly $C^2$ on
$\calM\times\calV$. Let $F_*(q)=D_fR(q,f_*)$. By \cref{prop:sl-rank}\ref{it:slr-secant},
$F_*(q_1)-F_*(q_2)$ has infinite rank for distinct $q_1,q_2\in K$, so
\eqref{eq:device-rank-1} holds with $r=2d+1$. By the symmetry of second derivatives,
\[
 dF_{*,q}[h]=D_q\bigl(D_fR(q,f_*)\bigr)[h]=D_f\bigl(D_qR(q,f_*)[h]\bigr),
\]
which has infinite rank for $q\in K$ and $0\ne h\in T_q\calM$ by
\cref{prop:sl-rank}\ref{it:slr-tangent}, so \eqref{eq:device-rank-2} holds with $r=2d+1$.
\Cref{thm:devices}, applied with the separable Hilbert spaces $H_1=H^\alpha(\partial\Omega),H_2=L^2(\partial\Omega)$, the open set
$\calV$, $X=L^\infty(\Omega)$, the reference input $f_*$ and $m=1$, gives $\delta>0$ with
$B_{H_1}(f_*,\delta)\subset\calV$ and $N_0\in\NN$ such that, for $N\ge N_0$, the set
$H_{1,N}\cap B_{H_1}(f_*,\delta)$ is nonempty, and the conclusions \ref{it:dev-full} and
\ref{it:dev-scalar} of \cref{thm:devices} hold for inputs drawn from absolutely continuous
laws on this set. With $\eta=\delta$, this set is the set $\calV_N$ of \cref{thm:sl-finite},
which is therefore nonempty and contained in $\calV$, and these conclusions are
\ref{it:slfin-full} and \ref{it:slfin-scalar}.
\end{proof}

\emph{Time-invariant problems.} Finally, we consider a forward map
$F\colon A\to\calL(H_1,H_2)$ satisfying \eqref{eq:shift-commutation}, as in
\cref{sec:dynamical}. It is linear in the input, so, as for the Calder\'on problem, no
reference input is needed. This works because, by
\cref{prop:infinite-rank}, injectivity of $F$ and of $dF_a$ upgrades to infinite rank, so a
rank bound $2d+1$ survives truncation for $N$ large.

\begin{theorem}[Finite-dimensional sampling for time-invariant problems]\label[theorem]{thm:dyn-finite}
Let $T>0$, $X_1,X_2$ separable real Hilbert spaces, $H_1,H_2$ as in \eqref{eq:Hj}, $A$ a
set, and let $F\colon A\to\calL(H_1,H_2)$ satisfy \eqref{eq:shift-commutation}. Let $X$ be a
real Banach space, $\calM\subset A\cap X$ an embedded second-countable $C^2$ manifold of
dimension $d$ in $X$ and $K\subset\calM$ compact. Assume that $F|_\calM$ is $C^2$ in operator
norm and injective on $K$, and that $dF_a$ is injective on $T_a\calM$ for $a\in K$. For
$j=1,2$, let $P_N^j$ be finite-rank operators on $H_j$ converging strongly to the identity,
and $H_{j,N}=P_N^jH_j$. Then there is $N_0\in\NN$ such that, for $N\ge N_0$, the following
holds. Draw $f$ from a law on $H_{1,N}$ that is absolutely continuous with respect to the
Lebesgue measure.
\begin{enumerate}
\item\label{it:dynfin-full} Almost surely, there is $C_{1,N}>0$ such that, for every
$a_1,a_2\in K$,
\[
 \norm{a_1-a_2}_X\le C_{1,N}\norm{P_N^2(F(a_1)-F(a_2))f}_{H_2} .
\]
\item\label{it:dynfin-scalar} Let $k$ be a positive integer with $k>2d$, and draw
$g_1,\dots,g_k\in H_{2,N}$ so that the law of $(f,g_1,\dots,g_k)$ on
$H_{1,N}\times H_{2,N}^k$ is absolutely continuous with respect to the Lebesgue measure. Then
almost surely, there is $C_{2,N}>0$ such that, for every $a_1,a_2\in K$,
\[
 \norm{a_1-a_2}_X\le C_{2,N}\Bigl(\sum_{j=1}^k\bigl|\langle P_N^2(F(a_1)-F(a_2))f,g_j\rangle_{H_2}\bigr|^2\Bigr)^{1/2} .
\]
\end{enumerate}
\end{theorem}

\begin{proof}[Proof of \cref{thm:dyn-finite}]
Put $R(a,f)=F(a)f$ for $a\in\calM$ and $f\in H_1$. Since $F|_\calM$ is $C^2$ in operator
norm, $R$ is jointly $C^2$. Since $R$ is linear in $f$, $D_fR(a,f)=F(a)$ for every $f$; in
particular, for the reference input $f_*=0$, we have $F_*=F$. As in the proofs of
\cref{thm:dyn-uniqueness,thm:dyn-stability}, \eqref{eq:shift-commutation} passes to the
differences $F(a_1)-F(a_2)$ and to the derivatives $dF_a[v]$, which are nonzero for distinct
$a_1,a_2\in K$ and for $a\in K$, $0\ne v\in T_a\calM$, by the injectivity assumptions. Hence
they have infinite rank by \cref{prop:infinite-rank}, and \eqref{eq:device-rank-1} and
\eqref{eq:device-rank-2} hold with $r=2d+1$. \Cref{thm:devices}, applied with $\calV=H_1$,
$f_*=0$ and $m=1$, gives $\delta>0$ and $N_0\in\NN$ such that, for $N\ge N_0$, \ref{it:dynfin-full}
and \ref{it:dynfin-scalar} hold for inputs drawn from absolutely continuous laws on
$H_{1,N}\cap B_{H_1}(0,\delta)$. Since the data are linear in $f$, the scaling argument in
the proof of \cref{thm:calderon-finite} removes the restriction $\norm{f}_{H_1}<\delta$.
\end{proof}
\end{document}